\documentclass[UTF-8,reqno]{amsart}
\usepackage{enumerate}
\usepackage{mhequ}
\usepackage[margin=1.2in]{geometry}
\usepackage{amssymb,url,color, booktabs,nccmath}
\usepackage{mathrsfs}
\usepackage{enumitem}
\usepackage{graphicx}
\usepackage{tikz}
\usepackage{amsthm}
\usepackage{bbm}
\usepackage{soul}
\usepackage{color}
\usepackage[colorlinks=true]{hyperref}
\hypersetup{
    linkcolor=blue,          
    citecolor=red,        
    filecolor=blue,      
    urlcolor=cyan
}

\numberwithin{equation}{section}

\newcommand{\be}{\begin{eqnarray}}
\newcommand{\ee}{\end{eqnarray}}
\newcommand{\ce}{\begin{eqnarray*}}
\newcommand{\de}{\end{eqnarray*}}
\newtheorem{theorem}{Theorem}[section]
\newtheorem{lemma}[theorem]{Lemma}
\newtheorem{remark}[theorem]{Remark}
\newtheorem{definition}[theorem]{Definition}
\newtheorem{proposition}[theorem]{Proposition}
\newtheorem{Examples}[theorem]{Example}
\newtheorem{corollary}[theorem]{Corollary}
\newtheorem{assumption}{Assumption}[section]
\newtheorem*{theorem*}{Theorem}
\newtheorem*{remark*}{Remark}

\def\[{{\Big[}}
\def\]{{\Big]}}
\def\<{{\langle}}
\def\>{{\rangle}}
\def\({{\Big(}}
\def\){{\Big)}}

\def\bx{{\mathbf{x}}}

\def\sgn{\mbox{\rm sgn}}

\def\dif{{\mathord{{\rm d}}}}

\def\min{{\mathord{{\rm min}}}}

\def\={&\!\!=\!\!&}

\def\bB{{\mathbf B}}

\def\cR{{\mathcal R}}

\def\mN{{\mathbb N}}

\def\mR{{\mathbb R}}

\def\bB{{\mathbf B}}

\def\1{{\mathbf{1}}}

\def\geq{\geqslant}
\def\leq{\leqslant}
\def\ge{\geqslant}
\def\le{\leqslant}

\def\[{{\Big[}}
\def\]{{\Big]}}
\def\<{{\langle}}
\def\>{{\rangle}}
\def\({{\Big(}}
\def\){{\Big)}}

\def\bx{{\mathbf{x}}}

\def\sgn{\mbox{\rm sgn}}

\def\dif{{\mathord{{\rm d}}}}

\def\min{{\mathord{{\rm min}}}}

\def\={&\!\!=\!\!&}
\def\bt{\begin{theorem}}
\def\et{\end{theorem}}
\def\bl{\begin{lemma}}
\def\el{\end{lemma}}
\def\br{\begin{remark}}
\def\er{\end{remark}}
\def\bx{\begin{Examples}}
\def\ex{\end{Examples}}
\def\bd{\begin{definition}}
\def\ed{\end{definition}}
\def\bp{\begin{proposition}}
\def\ep{\end{proposition}}
\def\bc{\begin{corollary}}
\def\ec{\end{corollary}}

\def\geq{\geqslant}
\def\leq{\leqslant}
\def\ge{\geqslant}
\def\le{\leqslant}

\def\<{\langle} \def\>{\rangle}

\allowdisplaybreaks

\begin{document}

\title[Kinetic Equation Driven by H\"older Paths]{\large A Pathwise Solution Theory and Quenched Regularity for Kinetic Equations Driven by Rough Signals} 

\author{\large Xiaofang Lin}
\address[X. Lin]{School of Mathematical Sciences, University of Science and Technology of China, Hefei, Anhui, 230026, P. R. China}
\email{linxf@ustc.edu.cn}

\author{\large Shyam Popat}
\address[S. Popat]{Department of Statistics, University of Warwick, Coventry, CV4 7AL, United Kingdom}
\email{shyam.a.popat@warwick.ac.uk}

\author[Zhengyan Wu]{\large Zhengyan Wu}
\address[Z. Wu]{Department of Mathematics, Technische Universit\"at M\"unchen, Boltzmannstr. 3, 85748 Garching, Germany}
\email{wuzh@cit.tum.de}

\begin{abstract}
We develop a pathwise solution theory and pathwise (quenched) regularity for kinetic equations driven by H\"older continuous signals. 
The model is motivated by nonequilibrium statistical mechanics and
arises formally as a mean-field limit of particle systems subject to
common environmental forcing.
The driving signal may be deterministic or random.
For random signals, no information about their probability law is
required beyond almost-sure H\"older continuity of their sample paths.
Using purely PDE methods, we establish existence, uniqueness, and
$L^1$-contraction of pathwise kinetic solutions for nonnegative
$L^1\cap L^2$ initial data.
We further obtain anisotropic Besov regularity estimates, which hold
in the quenched sense for random signals, and quantify how the
H\"older exponent $\beta$ of the driving path affects the regularity
of the solution.
The exponent $\beta=\tfrac12$ separates two regimes: above this
threshold, the regularity range obtained from our estimates is
governed by the $L^1$ initial data term, whereas below it the
rough signal term becomes dominant.
In particular, every positive H\"older exponent, however small,
yields positive anisotropic Besov regularity in both position and
velocity. The theory applies to Brownian motion and to fractional Brownian motion with any Hurst parameter $H\in(0,1)$ in a pathwise sense.
As an application, we prove that the corresponding solution maps
generate random dynamical systems.
\end{abstract}


\date{\today}

\maketitle

\setcounter{tocdepth}{1}


\section{Introduction}
Kinetic theory offers a statistical description of many particle dynamics
in terms of phase-space distributions, encompassing the Boltzmann equation as well as simpler models such as the Kolmogorov equation. In this paper we establish a pathwise solution theory and quenched Besov regularity for the kinetic Kolmogorov equation driven by H\"older continuous signals 
\begin{equation}\label{SPDE-0-intro}
df=(\Delta_vf-v\cdot\nabla_x f)dt-\sum_{i=1}^d\partial_{v_i}A^i(f)\circ dz^i. 	
\end{equation}
Here, $f:\mathbb{R}^d\times\mathbb{R}^d\times[0,T]\to\mathbb{R}$ is the unknown function, with $(x,v)$ denoting the position and velocity variables respectively, and $A=(A^1,\ldots,A^d)\in C^2(\mathbb{R};\mathbb{R}^d)$.

The driving signal $z:[0,T]\to\mathbb R^d$, with $z_0=0$, may be
deterministic or random.  For random signals, we impose no adaptedness
or distributional assumptions, while requiring only that their
sample paths are H\"older continuous almost surely. The precise condition on $z$ is given in Assumption~\ref{ass:holder-path},  
and the symbol $\circ\,dz$ in \eqref{SPDE-0-intro} is understood through smooth approximation of the fixed path $z$. For Brownian signals, smooth regularization in time leads to Stratonovich integration (see, for instance, Wong--Zakai type results), so we use the notation $\circ$. The definition of a solution to \eqref{SPDE-0-intro} is independent of the choice of admissible approximations of $z$.

Equation~\eqref{SPDE-0-intro} has two motivations from nonequilibrium statistical mechanics.
On the one hand, it arises as a formal mean-field limit of second-order Brownian particles interacting through a common environmental noise.
On the other hand, it is a variant of the kinetic fluctuating hydrodynamics considered by Hao, the third author and Zimmer \cite{HWJ25}, with coefficients independent of position and velocity, regular density dependence, and a more general temporal signal.
See Subsection~\ref{sec:statistical-background} for the derivation and discussion.
Such models naturally involve rough signals: for $z\in C^\beta$, $0<\beta<1$,
its distributional derivative has regularity $\beta-1$ in the Besov sense.
The product $\partial_{v_i}A(f)\dot z^i$ is therefore not automatically
defined by the energy estimates. Classical stochastic integration is a natural approach, but relies on
semimartingale structure, which excludes fractional Brownian motion with Hurst parameter $H\ne1/2$. The resulting solution theory is formulated up to null sets, and regularity estimates obtained through martingale inequalities are often
averaged over the noise. Such estimates do not directly give bounds for a fixed realization. 

Our aim is to use purely PDE methods to obtain both well-posedness and
regularity for each admissible path, even when the signal is random.
The key observation is to first apply the kinetic formulation of
Lions--Perthame--Tadmor \cite{lions1994kinetic} to \eqref{SPDE-0-intro}.
This turns the nonlinear conservative noise into linear transport noise
acting on the renormalized kinetic function; see \eqref{eq: kinetic equation}.
We then use characteristics to absorb the rough transport into
path-dependent translations of the position and velocity variables,
as in \eqref{transform}.
The resulting kinetic formulation gives a definition of solution that
does not involve integrating against the rough signal; see
Definition~\ref{def:pathwise-kinetic-solution}.
This kinetic and characteristic approach has been developed for scalar
conservation laws and degenerate parabolic--hyperbolic equations by
Lions--Perthame--Souganidis
\cite{LionsPerthameSouganidis2013,LionsPerthameSouganidis2014}
and Gess--Souganidis \cite{GessSouganidis2015,GS17-SPA}. Compared with these works, the new challenges in \eqref{SPDE-0-intro}
come from the hypoelliptic structure of $\Delta_v-v\cdot\nabla_x$.
There are two main issues.
First, the standard energy estimate controls derivatives only in the
velocity variable, while regularity in the position variable must be
recovered through the coupling induced by $v\cdot\nabla_x$.
We therefore use the smoothing properties of the kinetic semigroup to
obtain anisotropic regularity in both variables.
Second, the coefficient $v$ in the transport operator is not constant.
The velocity translation that removes the rough transport also changes
this coefficient, producing an additional path-dependent transport term
in the position variable.
Removing this term requires a further spatial translation, given by the
time integral of the velocity shift; see \eqref{transform}.
This coupling between the two translations is absent from the
spatially homogeneous flux setting of Gess--Souganidis \cite{GS17-SPA} and is a distinctive
feature of the kinetic equation considered here.

Based on the above discussion, well-posedness (see Theorem~\ref{thm:pathwise-wellposedness}) and regularity (see Theorem~\ref{thm:intro-besov-regularity}) are established for each fixed admissible driving signal.
As an application of this pathwise solution theory, \eqref{SPDE-0-intro} generates a random dynamical system when driven by Brownian or fractional Brownian motion (see Theorem~\ref{thm:intro-random-dynamical-system}).

\subsection{Main results}
In this paper we work under the following assumptions on the diffusion coefficient $A$ and driving path $z$. 
\begin{assumption}\label{ass:A}
We assume that
\begin{align*}
A=(A^1,\ldots,A^d)\in C^2(\mathbb{R};\mathbb{R}^d),\qquad
A'\in L^\infty(\mathbb{R};\mathbb{R}^d),\qquad
A''\in L^\infty(\mathbb R;\mathbb R^d).
\end{align*}
\end{assumption}
\begin{assumption}\label{ass:holder-path}
Throughout the paper, the driving signal is a fixed path
\begin{equation*}
 z\in C^\beta([0,T];\mathbb R^d),
 \qquad z_0=0,
 \qquad \beta\in(0,1).
\end{equation*}
\end{assumption}

The first main result is the pathwise well-posedness of equation \eqref{SPDE-0-intro}.

\begin{theorem}[Well-posedness]\label{thm:pathwise-wellposedness}
Let Assumptions~\ref{ass:A} and \ref{ass:holder-path} hold.
For every nonnegative $f_0\in L^1(\mathbb R^{2d})\cap L^2(\mathbb R^{2d})$,
there exists a unique pathwise kinetic solution $f$ of \eqref{SPDE-0-intro}
in the sense of Definition~\ref{def:pathwise-kinetic-solution}, with initial datum $f_0$.
Furthermore, let $f^1,f^2$ be two pathwise kinetic solutions of \eqref{SPDE-0-intro} in the sense of Definition \ref{def:pathwise-kinetic-solution}, driven by the same rough signal and with initial data $f^1_0,f^2_0$ respectively.
Then for every $0\leq s\leq t\leq T$ it holds that
\begin{equation}\label{eq: L1 contraction in uniqueness statement}
    \|f^1(t)-f^2(t)\|_{L^1(\mathbb R^{2d})}\leq \|f^1(s)-f^2(s)\|_{L^1(\mathbb R^{2d})}.
\end{equation}
\end{theorem}

The solution has the following additional regularity, which is a
conclusion of the theory and is not part of the solution definition.
\begin{theorem}[Besov regularity]\label{thm:intro-besov-regularity}
Let Assumptions~\ref{ass:A} and \ref{ass:holder-path} hold, and let
$f_0\in L^1(\mathbb R^{2d})\cap L^2(\mathbb R^{2d})$ be nonnegative.
For every
\begin{equation*}
 1\leq p<\frac{4d+2}{4d+\max\{1-2\beta,0\}},
 \qquad
 0<\kappa<\frac2p-4d\left(1-\frac1p\right)-\max\{1-2\beta,0\},
\end{equation*}
the unique pathwise kinetic solution satisfies
\begin{equation*}
 f\in L^p\bigl(0,T;\mathbf B^\kappa_{p;\theta}(\mathbb R^{2d})\bigr),
 \qquad \theta=(3,1),
\end{equation*}
and
\begin{equation*}
 \|f\|_{L^p(0,T;\mathbf B^\kappa_{p;\theta}(\mathbb R^{2d}))}
 \leq C_{d,p,\kappa,\beta,T}
 \left(\|f_0\|_{L^1(\mathbb R^{2d})}
 +\|z\|_{C^\beta([0,T];\mathbb R^d)}\|A''\|_{L^\infty(\mathbb R)}\|f_0\|_{L^2(\mathbb R^{2d})}^2\right).
\end{equation*}
In particular, $f\in L^1(0,T;\mathbf B^\kappa_{1;\theta}(\mathbb R^{2d}))$
for every $0<\kappa<\min\{2,1+2\beta\}$.
\end{theorem}

In the special case of Brownian and fractional Brownian signals, Theorem \ref{thm:intro-besov-regularity} provides the following regularity for solutions of \eqref{SPDE-0-intro}. 
\begin{remark}[Brownian and fractional Brownian signals]\label{rem:brownian-quenched-regularity}
If $z$ is a Brownian driving signal, then on a set  $\Omega$ of full probability its paths belong to $C^\beta([0,T];\mathbb R^d)$ and start at zero
for every $0<\beta<1/2$.  Thus, for all $\omega\in\Omega$,
\begin{equation*}
 f(\omega)\in L^p\bigl(0,T;\mathbf B^\kappa_{p;\theta}(\mathbb R^{2d})\bigr)
 \quad\text{whenever}\quad
 1\leq p<1+\frac1{2d},\qquad
 0<\kappa<\frac2p-4d\left(1-\frac1p\right).
\end{equation*}
Indeed, for each such $p,\kappa$ one can choose $\beta<1/2$
sufficiently close to $1/2$ in Theorem~\ref{thm:intro-besov-regularity}.
In particular,
\begin{equation*}
 f(\omega)\in L^1\bigl(0,T;\mathbf B^\kappa_{1;\theta}(\mathbb R^{2d})\bigr)
 \qquad\text{for every }0<\kappa<2.
\end{equation*}
The same applies to fractional Brownian motion  (see Definition~\ref{def:two-sided-fractional-brownian-motion}), with Hurst parameter $H\in(0,1)$:
its paths are $\beta$-H\"older continuous for every $\beta<H$ on a set $\Omega_H$ of full
probability. Thus, for all $\omega\in\Omega_H$,
\begin{equation*}
 f(\omega)\in L^p(0,T;\mathbf B^\kappa_{p;\theta}(\mathbb R^{2d}))
 \quad\text{for}\quad
 1\leq p<\frac{4d+2}{4d+\max\{1-2H,0\}},
\end{equation*}
with $0<\kappa<2/p-4d(1-1/p)-\max\{1-2H,0\}$.
In particular, $f(\omega)\in L^1(0,T;\mathbf B^\kappa_{1;\theta}(\mathbb R^{2d}))$
for every $0<\kappa<\min\{2,1+2H\}$.
These are pathwise, or quenched, statements: the driving
trajectory is fixed, and the estimate depends on it through $\|z(\omega)\|_{C^\beta([0,T];\mathbb R^d)}$.
We emphasize that no expectation over the driving
noise is taken, and no bound uniform in $\omega$ is asserted.
\end{remark}
Finally, for Brownian and fractional Brownian signals we obtain a random dynamical system.

\begin{theorem}[Generation of a random dynamical system]
\label{thm:intro-random-dynamical-system}
Let Assumption~\ref{ass:A} and \ref{ass:holder-path} hold.  Then \eqref{SPDE-0-intro}
generates a random dynamical system over the Wiener shift, both for Brownian and for fractional Brownian driving signals.
\end{theorem}
The precise statement of Theorem \ref{thm:intro-random-dynamical-system} is given in Theorem~\ref{thm:brownian-RDS-generation}
and Corollary~\ref{cor:fractional-brownian-RDS}.

\subsection{Key ideas and technical comments}
In light of the challenges posed by \eqref{SPDE-0-intro} and the strategy
outlined above, we highlight the main technical novelties of our approach
and explain how they enter the proofs.

\noindent\textbf{Pathwise solutions.}
We first explain how we define a pathwise solution to \eqref{SPDE-0-intro}.
The kinetic formulation of \eqref{SPDE-0-intro} is the following equation
formally satisfied by $\chi:=\mathbf 1_{\{0<\xi<f(x,v,t)\}}-\mathbf 1_{\{f(x,v,t)<\xi<0\}}$:
\begin{equation*}
 \partial_t\chi
 =\Delta_v\chi-v\cdot\nabla_x\chi+\partial_\xi q
 -\sum_{i=1}^d A^{i\,\prime}(\xi)\partial_{v_i}\chi\,\dot z_t^i,\qquad q\geq \delta_{\xi=f}|\nabla_v f|^2;
\end{equation*}
see \eqref{eq: kinetic equation} for its derivation.
The noise is linear transport of the kinetic function.
For a smooth driving path $z$, we remove this transport by introducing
the characteristic shifts
\begin{equation}\label{eq:intro-characteristic-shifts}
 c_t^\xi:=\left(A^{1\,\prime}(\xi)z_t^1,\ldots,
 A^{d\,\prime}(\xi)z_t^d\right),\qquad
 C_t^\xi:=\int_0^t c_r^\xi\,dr,
\end{equation}
and translate both position and velocity:
\begin{equation}\label{transform}
 \Gamma_t^\xi(x,v):=(x+C_t^\xi,v+c_t^\xi,\xi,t),\qquad
 \bar\chi(x,v,\xi,t):=\chi(\Gamma_t^\xi(x,v)).
\end{equation}
The transformed kinetic equation reads
\begin{equation}\label{eq:intro-transformed-kinetic}
 \partial_t\bar\chi
 =\Delta_v\bar\chi-v\cdot\nabla_x\bar\chi
 -\mathcal D_\xi^{\Gamma,*}\bar q.
\end{equation}
Here $\bar q$ denotes the translated kinetic measure defined in
\eqref{eq:translated-kinetic-measure}, and $\mathcal D_\xi^{\Gamma,*}$ is the distributional adjoint of
\begin{equation}\label{eq: definition of D xi Gamma}
 \mathcal D_\xi^\Gamma
 :=\partial_\xi
 -(\partial_\xi C_t^\xi)\cdot\nabla_x
 -(\partial_\xi c_t^\xi)\cdot\nabla_v.
\end{equation}
We define solutions through the weak form of
\eqref{eq:intro-transformed-kinetic}.
By a change of variables, the characteristic shifts are transferred to
the test function, as in Definition~\ref{def:pathwise-kinetic-solution}.
This avoids the singular integral against the rough signal in
\eqref{SPDE-0-intro}, as the formulation involves only the explicitly
defined shifts $c_t^\xi$ and $C_t^\xi$, which remain meaningful for
H\"older continuous $z$.
For random driving signals, we therefore define the solution pathwise
by evaluating these shifts for each admissible sample path.

\noindent\textbf{Regularity and compactness.} Our existence proof relies on adding spatial viscosity and smoothly
approximating the rough driving signal, as in \eqref{eq-approx}.
To simplify notation and make the argument easier to follow, we present
the formal a priori regularity estimates directly for
\eqref{SPDE-0-intro}, without writing out the regularised equation here.
The same approach applies to the approximating solutions of
\eqref{eq-approx}, with estimates uniform in $\varepsilon$ and $\delta$.

Applying Duhamel's formula to \eqref{eq:intro-transformed-kinetic}
and changing variables back to the original coordinates, a series of
chain-rule calculations yields the formal representation
\begin{align}\label{eq:intro-solution-representation}
 f(x,v,t)
 &=\int_{\mathbb R}(\Gamma_t p_t)\ast
   \bigl(\Gamma_t T_{0,t}^\xi\chi_0(\xi)\bigr)(x,v)\,d\xi\notag\\
 &\quad+\int_{\mathbb R}\int_0^t
   \Bigl[\partial_\xi\bigl(C_t^\xi-C_s^\xi-(t-s)c_s^\xi\bigr)
   \cdot\nabla_x(\Gamma_{t-s}p_{t-s})\Bigr]\ast
   \bigl(\Gamma_{t-s}T_{s,t}^\xi q(s,\xi)\bigr)(x,v)\,ds\,d\xi\notag\\
 &\quad+\int_{\mathbb R}\int_0^t
   \Bigl[\partial_\xi\bigl(c_t^\xi-c_s^\xi\bigr)
   \cdot\nabla_v(\Gamma_{t-s}p_{t-s})\Bigr]\ast
   \bigl(\Gamma_{t-s}T_{s,t}^\xi q(s,\xi)\bigr)(x,v)\,ds\,d\xi.
\end{align}
Here $\Gamma_t$ and $p_t$ are, respectively, the translation operator
and the kernel used to define the kinetic semigroup; see
Subsection~\ref{sec: kinetic semigroup} for their precise definitions.
The additional translation is given explicitly by
\begin{equation*}
 (T_{s,t}^\xi h)(x,v)
 :=h\bigl(x-C_t^\xi+C_s^\xi+(t-s)c_t^\xi,
          v-c_t^\xi+c_s^\xi\bigr).
\end{equation*}
Thus all path dependence is expressed through the characteristic shifts
defined in \eqref{eq:intro-characteristic-shifts}.
The convolutions are taken in $(x,v)$, and the kinetic-measure terms
are understood by duality; the detailed calculation for the
regularised equation is given in \eqref{barrho-ep}.

For the approximation \eqref{eq-approx}, the kinetic measure has the
explicit expression \eqref{eq:canonical-q-eps-delta}, including the
spatial-viscosity contribution
$\varepsilon|\nabla_x f_{\varepsilon,\delta}|^2$.
For the present formal discussion, we suppress the regularisation
parameters and the artificial spatial viscosity, and write $q=\delta_{\xi=f}|\nabla_v f|^2$. 
This notation does not assert equality for the limiting kinetic
measure, for which we only require
$q\geq\delta_{\xi=f}|\nabla_v f|^2$.
The rigorous estimates are carried out using the full explicit measure
of the approximation. The $\xi$-dependence of the characteristic shifts and their derivatives
in \eqref{eq:intro-solution-representation} comes through the flux
function $A$, more precisely through $A'$ and $A''$.
When the Dirac mass $\delta_{\xi=f}$ acts on a test function, it simply
evaluates that function at $\xi=f(x,v,t)$.
The smoothness and uniform bounds in Assumption~\ref{ass:A} therefore
control these coefficients uniformly in $\xi$, so that integration in
the kinetic variable introduces less additional integrability difficulty. Furthermore, the $L^2$-energy estimate controls $\nabla_v f$ in
$L^2((0,T)\times\mathbb R^{2d})$ and thus, suppressing the integration in $\xi$, the term
$\Gamma_{t-s}T_{s,t}^\xi q(s,\xi)$ plays the role of an $L^1$ force
in the convolution estimates.

The influence of the temporal regularity of $z$ can now be seen
directly in the two kernel terms of
\eqref{eq:intro-solution-representation}.
For $z\in C^\beta([0,T];\mathbb R^d)$, the characteristic shifts satisfy
\begin{align*}
 \partial_\xi\bigl(C_t^\xi-C_s^\xi-(t-s)c_s^\xi\bigr)\sim(t-s)^{1+\beta},\qquad \partial_\xi(c_t^\xi-c_s^\xi)\sim(t-s)^\beta.
\end{align*}
On the other hand, the kinetic scaling gives for a constant $c\in(0,\infty)$ independent of $s,t$, that
\begin{equation*}
 \|\nabla_x(\Gamma_{t-s}p_{t-s})\|_{L^1(\mathbb R^{2d})}
 \leq c(t-s)^{-3/2},\qquad
 \|\nabla_v(\Gamma_{t-s}p_{t-s})\|_{L^1(\mathbb R^{2d})}
 \leq c(t-s)^{-1/2}.
\end{equation*}
Thus the extra time integral in the spatial shift compensates for the
stronger singularity of the spatial derivative: both combinations
have the same time singularity,
\begin{align*}
 &
 \Big\|\partial_\xi\bigl(C_t^\xi-C_s^\xi-(t-s)c_s^\xi\bigr)
 \cdot\nabla_x(\Gamma_{t-s}p_{t-s})\Big\|_{L^1(\mathbb R^{2d})}
 \leq c(t-s)^{1+\beta}(t-s)^{-3/2}
 =(t-s)^{\beta-1/2},\\
 &
 \Big\|\partial_\xi(c_t^\xi-c_s^\xi)
 \cdot\nabla_v(\Gamma_{t-s}p_{t-s})\Big\|_{L^1(\mathbb R^{2d})}
 \leq c(t-s)^\beta(t-s)^{-1/2}
 =(t-s)^{\beta-1/2}.
\end{align*}
The constants above depend on $A''(\xi)$ and
$\|z\|_{C^\beta}$.

To see how this determines the Besov regularity, at small times, estimating the kernels in
$\mathbf B^\kappa_{1;\theta}$ introduces an additional factor
$(t-s)^{-\kappa/2}$.
Using the $L^1$ bound on the initial datum and the energy bound on the
kinetic measure, the time singularities of the initial-data and
kinetic-measure terms are therefore controlled, respectively, by
\begin{equation*}
 \int_0^T t^{-\kappa/2}\,dt,
 \qquad
 \int_0^T\int_s^T
 (t-s)^{\beta-(1+\kappa)/2}\,dt\,\|\nabla_v f(s)\|_{L^2(\mathbb R^{2d})}^2\,ds.
\end{equation*}
The first integral is finite when $\kappa<2$, while the inner time
integral in the second expression is uniformly bounded in $s$ when
$\kappa<1+2\beta$; see Lemma~\ref{lem-besov} for details. 

Thus $\beta=\tfrac12$ is the critical threshold for these estimates.
If $\beta>\tfrac12$, the kinetic-measure term is less singular than
the initial-data term, so the latter determines the regularity range.
If $\beta<\tfrac12$, the kinetic-measure term is more singular and
imposes the stricter restriction, with a loss of $1-2\beta$ in the
Besov exponent. At $\beta=\tfrac12$, the two terms have the same
time singularity. This formally gives
\begin{equation*}
 f\in L^1\bigl([0,T];\mathbf B^\kappa_{1;\theta}(\mathbb R^{2d})\bigr),
 \qquad
 \begin{cases}
  0<\kappa<2, & \beta\geq\tfrac12,\\
  0<\kappa<1+2\beta, & 0<\beta<\tfrac12.
 \end{cases}
\end{equation*}
The full $L^p$ estimates are proved in Lemma~\ref{lem-besov}.
In particular, any positive H\"older exponent $\beta$, however small,
is sufficient to obtain positive anisotropic Besov regularity in
position and velocity.
For random signals with almost surely H\"older continuous paths,
these estimates hold in the quenched sense, for almost every fixed
realisation, without using probabilistic properties of the signal.
This includes Brownian motion and fractional Brownian motion with any
Hurst parameter $H\in(0,1)$, in particular the rougher signals with
$H<\tfrac12$; see Remark~\ref{rem:brownian-quenched-regularity}.

Combined with fractional time regularity, these bounds yield strong local
$L^1$ compactness by the Aubin--Lions--Simon theorem.
Passing to the limit in the pathwise kinetic formulation then yields
existence; see Theorem~\ref{thm:pathwise-existence}.

\noindent\textbf{Uniqueness.}
The uniqueness proof extends the pathwise kinetic approach of
Lions--Perthame--Souganidis
\cite{LionsPerthameSouganidis2013,LionsPerthameSouganidis2014}
and Gess--Souganidis \cite{GessSouganidis2015,GS17-SPA}
to the hypoelliptic setting.
The essential difference is that the Vlasov transport couples position
and velocity, requiring a characteristic translation in both variables
rather than a purely spatial shift. We explain the new difficulties due to this transform.

For two solutions driven by the same signal, the measure-preserving
characteristic translation gives
\begin{align*}
 \|f^1(t)-f^2(t)\|_{L^1(\mathbb R^{2d})}
 &=\int_{\mathbb R}\int_{\mathbb R^{2d}}
 |\chi^1(x,v,\xi,t)-\chi^2(x,v,\xi,t)|^2\,dx\,dv\,d\xi\\
 &=\int_{\mathbb R}\int_{\mathbb R^{2d}}
 \bigl(|\chi^1|+|\chi^2|-2\chi^1\chi^2\bigr)(x,v,\xi,t)\,dx\,dv\,d\xi\\
 &=\int_{\mathbb R}\int_{\mathbb R^{2d}}
 \bigl(|\bar\chi^1|+|\bar\chi^2|-2\bar\chi^1\bar\chi^2\bigr)(x,v,\xi,t)\,dx\,dv\,d\xi,
\end{align*}
which is \eqref{eq: equation for L1 norm difference for f}.
To understand the mixed term, we formally compute
\begin{align*}
 -2\partial_t&\int_{\mathbb R}\int_{\mathbb R^{2d}}
 \bar\chi^1\bar\chi^2\,dx\,dv\,d\xi=-2\int_{\mathbb R}\int_{\mathbb R^{2d}}
 \bigl((\partial_t\bar\chi^1)\bar\chi^2
       +\bar\chi^1\partial_t\bar\chi^2\bigr)\,dx\,dv\,d\xi\\
=&-2\int_{\mathbb R}\int_{\mathbb R^{2d}}
 \Bigl[\bigl(\Delta_v\bar\chi^1-v\cdot\nabla_x\bar\chi^1
       -\mathcal D_\xi^{\Gamma,*}\bar q^1\bigr)\bar\chi^2
       +\bar\chi^1\bigl(\Delta_v\bar\chi^2-v\cdot\nabla_x\bar\chi^2
       -\mathcal D_\xi^{\Gamma,*}\bar q^2\bigr)\Bigr]\,dx\,dv\,d\xi.
\end{align*}
Integrating the measure terms by parts transfers the full operator
$\mathcal D_\xi^\Gamma$ to the other kinetic function.
Since this operator contains derivatives in both position and velocity,
this produces several terms involving the two characteristic shifts.
The key cancellation is
\begin{equation*}
 \mathcal D_\xi^\Gamma\bar\chi^i
 =\partial_\xi\bar\chi^i
  -\partial_\xi C_t^\xi\cdot\nabla_x\bar\chi^i
  -\partial_\xi c_t^\xi\cdot\nabla_v\bar\chi^i
 =(\partial_\xi\chi^i)\circ\Gamma_t^\xi,
 \qquad i=1,2.
\end{equation*}
Thus the derivatives generated by the joint translation cancel,
recovering the original kinetic-measure pairing and its dissipative
structure. Compared with a purely spatial characteristic shift, this
cancellation also involves velocity derivatives and must be reconciled
with the velocity diffusion and the Vlasov transport.
Our commutator and localisation estimates preserve these cancellations
under regularisation, yielding the pathwise $L^1$-contraction principle;
see Section~\ref{sec:uniqueness} for the rigorous argument.

\textbf{Dynamical Systems.}
As an application, our pathwise solution theory yields a random
dynamical system for Brownian and fractional Brownian driving signals.
A standard difficulty in constructing random dynamical systems from
stochastic PDEs is the choice of compatible solution versions.
In stochastic solution theories, such as the stochastic renormalized
kinetic framework of Hao, the third author and Zimmer \cite{HWJ25}, the exceptional null sets in almost-sure well-posedness statements may depend on the initial
datum and the restarting time.
These statements alone do not ensure that the cocycle identity holds
simultaneously for all initial data and times on a common invariant
set of full measure, leading to a version-selection and perfection
problem.

Our pathwise theory avoids this difficulty: the admissible set of
driving paths is fixed independently of the initial datum and the
restarting time.
Together with joint measurability, deterministic restarting and
uniqueness then give a random dynamical system without a separate
perfection argument; see
Remark~\ref{rem:pathwise-versus-stochastic-RDS} for details.

\subsection{Background of nonequilibrium statistical mechanics}\label{sec:statistical-background}
Kinetic theory statistically describes large particle systems through
their phase-space density $f(t,x,v)$, leading to models such as the
Boltzmann and kinetic Fokker--Planck equations.
The latter couple transport in position with diffusion acting only in
velocity.
The additional conservative rough forcing in \eqref{SPDE-0-intro} is
motivated by common environmental noise acting on the underlying
microscopic particles, or by generalisations of fluctuation corrections
in kinetic fluctuating hydrodynamics.
We discuss these two connections below.

\noindent\textbf{Mean-field particle systems with common rough noise.}
The first connection is the formal mean-field limit of the following second order interacting particle system.  Each particle's position is the time integral of its velocity, while its velocity is driven by an
individual Brownian motion and the common rough signal $z$:
\begin{align}\label{SDE-0-intro}
	dX^i &= V^i\, dt, \notag\\
	dV^i &=   \sigma_{N}\left(\frac{1}{N} \sum_{k=1}^N \delta_{(X^k, V^k)}\right)(X^i,V^i) \circ dz + \sqrt{2}dB_i, \quad i = 1, \dots, N,
\end{align}
where $X^i$, $V^i$, and $z$ take values in $\mathbb R^d$, and
$(B_i)_{i=1,\dots,N}$ is a family of independent standard
$d$-dimensional Brownian motions.
The regular coefficient maps
$\sigma_N:\mathcal{M}(\mathbb{R}^{2d})\rightarrow C(\mathbb{R}^{2d};\mathbb R)$,
$N\geq1$, take values in scalar valued functions, so the evaluated
coefficient in \eqref{SDE-0-intro} multiplies the vector increment $dz$.
Here $\mathcal{M}(\mathbb{R}^{2d})$ denotes the space of all locally finite measures on $\mathbb{R}^{2d}$. The signal $z$ represents environmental fluctuations shared by the
whole particle system and therefore carries no particle label $i$, in
contrast to the independent Brownian motions $B_i$.
The response amplitude may nevertheless vary between particles through
the coefficient $\sigma_N(\mu_t^N)(X^i,V^i)$.
Related common environmental forcing appears in Kraichnan-type models
of particle transport by random velocity fields
\cite{CoghiFlandoli2016} and in stochastic Cucker--Smale models of
collective motion \cite{ChoiSalem2019}.
These models involve different interaction and noise coefficients, but
share the mechanism of environmental driving common to all particles.

Supposing that for every $(x,v)\in\mathbb{R}^{2d}$ and $t\in[0,T]$,
\begin{equation*}
    \mu^N_t\rightharpoonup f_t(x,v)\,dx\,dv\quad  \text{and} \quad\sigma_N(\mu^N_t)(x,v)\to\sigma(f_t(x,v))
\end{equation*}
as $N\to\infty$ for some functions $f:\mathbb{R}^d\times\mathbb{R}^d\times[0,T]\to\mathbb{R}$ and $\sigma:\mathbb{R}\to\mathbb{R}$. 
At the formal level, applying It\^o's formula to the empirical measure $\mu^N = \frac{1}{N} \sum_{i=1}^N \delta_{(X^i, V^i)}$ associated with the particles \eqref{SDE-0-intro} and then passing to the mean-field limit yields 
\begin{equation*}
    df=\left(\Delta_v f-v\cdot\nabla_x f\right)\,dt-\nabla_v\cdot(f\sigma(f)\circ dz_t). 
\end{equation*}
This corresponds precisely to \eqref{SPDE-0-intro} for the choice $A(\xi) = (\sigma(\xi)\, \xi,...,\sigma(\xi)\, \xi)$. As a generalization, we consider a vector field with different components $A(u)=(A^1(u),...,A^d(u))$ in \eqref{SPDE-0-intro}. 

\noindent\textbf{Connection with fluctuating hydrodynamics.}
The second connection is the formal similarity with kinetic fluctuating hydrodynamics, with noise coefficients independent of position and velocity, regularized density dependence, and a temporal driving signal generalized to H\"older continuous paths. Precisely, consider independent particles satisfying
\begin{equation}\label{eq:intro-independent-kinetic-particles}
 dX_i=V_i\,dt,\qquad dV_i=dB_i,\qquad i=1,\ldots,N,
\end{equation}
where the $B_i$ are independent standard $d$-dimensional Brownian
motions and the initial states are independent and identically
distributed, independently of the Brownian motions.
Their empirical measures converge, as $N\to\infty$, to a deterministic
phase-space density governed by the kinetic equation. To account also for finite-particle fluctuations, one may consider the
regularised Stratonovich Dean--Kawasaki-type model
\begin{equation}\label{eq:intro-mollified-kinetic-DK}
 df^N=\bigl(\tfrac12\Delta_v f^N-v\cdot\nabla_x f^N\bigr)\,dt
 -\frac1{\sqrt N}\sum_{k=1}^{K(N)}
 \nabla_v\cdot\bigl(\sqrt{f^N}\,e_k(x,v)\bigr)\circ dW_t^k,
\end{equation}
where $(e_k)_{k\geq1}$ is a smooth vector-valued spectral basis of
$L^2(\mathbb R^{2d};\mathbb R^d)$, ordered from low to high spectral
frequencies, and the $W^k$ are independent standard real-valued
Brownian motions.
The finite-mode truncation at $K$ is an \emph{ultraviolet cutoff}. The factor $N^{-1/2}$ represents the fluctuation scale, while the
square-root coefficient reflects the density-dependent variance of
the particle noise.

Because the square-root coefficient is irregular at zero, it is often
replaced by smooth approximations $\sigma_{n(N)}(r)\to\sqrt r$ for $r\geq0$.
The specific conservative square-root noise is chosen to encode the
fluctuation statistics of the underlying particle system.
More precisely, one seeks a joint scaling
\begin{equation*}
 \bigl(N,K(N),n(N)\bigr)\longrightarrow(\infty,\infty,\infty)
\end{equation*}
under which the regularised version of
\eqref{eq:intro-mollified-kinetic-DK} and the empirical measures of
\eqref{eq:intro-independent-kinetic-particles} have the same dynamical
large-deviation rate function.
Fehrman--Gess \cite{FG23} establish this correspondence for classical
diffusive Dean--Kawasaki-type equations under suitable joint scalings\footnote{The large-deviation results of \cite{FG23} apply directly to the singular square-root coefficient, addressing the additional difficulty caused by its non-Lipschitz behaviour at zero. For smooth approximations of the square root, see an earlier arXiv version of that work for large deviations, and Djurdjevac--Kremp--Perkowski \cite{djurdjevac2022weak} for quantitative weak-error estimates relative to the particle system.};
here it serves as a modelling principle for the kinetic setting.
Such a correspondence connects mesoscopic continuum models with the
probabilities of rare nonequilibrium trajectories.
This viewpoint goes back to the Onsager--Machlup theory of
near-equilibrium path fluctuations
\cite{OnsagerMachlup1953,MachlupOnsager1953} and is developed for
diffusive systems away from equilibrium in macroscopic fluctuation
theory by Bertini et~al.\ \cite{BDGJL}.

Rigorous results on the dynamical and long-time behaviour of
Dean--Kawasaki-type equations remain relatively limited.
Even in the parabolic setting, the only works on random dynamical
systems and ergodicity for Dean--Kawasaki models that we are aware of
are those of Fehrman--Gess--Gvalani \cite{fehrman2022ergodicity} and
the second author and the third author \cite{PopatWu2025}.
The former construct random dynamical systems and establish ergodicity
for It\^o equations on the torus with sufficiently regular noise
coefficients, including smooth approximations of the square root,
whereas the latter prove ergodicity for square-root-type coefficients
under suitable Dirichlet boundary conditions.
To the best of our knowledge, corresponding results on random
dynamical systems and ergodicity for kinetic Dean--Kawasaki equations
are not yet available.
For kinetic models related to \eqref{eq:intro-mollified-kinetic-DK},
the stochastic renormalized kinetic theory of Hao, the third author and Zimmer \cite{HWJ25} provides a
solution framework, but stochastic well-posedness alone does not
automatically yield a random dynamical system. One motivation of the present work is therefore to develop a pathwise
solution theory for the related class \eqref{SPDE-0-intro} that directly
supports the construction of random dynamical systems, opening the way to the use of dynamical system methods in the study of these
nonequilibrium statistical mechanical models.

Equation~\eqref{SPDE-0-intro} retains this conservative forcing structure,
but uses smooth density dependent fluxes in place of the square-root coefficient and a driving field independent of position and velocity.
The Brownian temporal forcing in \eqref{eq:intro-mollified-kinetic-DK}
is generalised to arbitrary admissible H\"older signals, interpreted through the pathwise formulation.

\subsection{Comments on the literature}
\

\textbf{Conservation laws with rough flux.}
Building on the kinetic formulation of Lions--Perthame--Tadmor \cite{lions1994kinetic}, Lions--Perthame--Souganidis introduced pathwise
entropy solutions for conservation laws with rough fluxes, using transported test functions to obtain uniqueness and $L^1$-contraction
\cite{LionsPerthameSouganidis2013,LionsPerthameSouganidis2014}.
Extensions to multiple rough fluxes, rough path stability and semi-discretization schemes were developed by Gess--Souganidis, Friz--Gess and Gess--Perthame--Souganidis respectively
\cite{GessSouganidis2015,FG16,GessPerthameSouganidis2016}.
Related theories for degenerate parabolic--hyperbolic equations and
nonlinear diffusion with conservative or gradient noise can be found in Gess--Souganidis, Fehrman--Gess and Dareiotis--Gess
\cite{GS17-SPA,FG19,DG20}.
An alternative approach based on rough drivers and energy estimates,
rather than characteristic transformations, was developed by Deya--Gubinelli--Hofmanov\'a--Tindel and Hocquet--Hofmanov\'a
\cite{DeyaGubinelliHofmanovaTindel2019,HocquetHofmanova2018}.

For It\^o stochastic forcing, kinetic solution theories and their
approximations were developed by Debussche--Vovelle, Hofmanov\'a,
Debussche--Hofmanov\'a--Vovelle and Gess--Hofmanov\'a
\cite{DV10,hofmanova2013degenerate,Hofmanova2015BGK,DebusscheHofmanovaVovelle2016,GessHofmanova2018}.
Hofmanov\'a also treated conservation laws combining rough fluxes with
It\^o forcing \cite{Hofmanova2016}.
Regularizing effects were investigated through stochastic averaging by Lions--Perthame--Souganidis and Gess--Souganidis
\cite{LionsPerthameSouganidis2012Averaging,GS17}; notably,
Chouk--Gess obtained path-by-path regularization, including for fractional
Brownian signals, using quantitative path irregularity and flux
nondegeneracy \cite{ChoukGess2019}.

In contrast, our equation is posed on physical position--velocity space,
where the Vlasov transport couples rough velocity forcing with
velocity-only diffusion.
This requires characteristic shifts in both variables and new
cancellations in the contraction argument.
Our regularity estimates exploit hypoelliptic smoothing and require only
positive H\"older regularity of the signal, without flux nondegeneracy.

\textbf{Kinetic equations and kinetic semigroup estimates.}
The transfer of velocity regularity to position regularity through kinetic transport is a classical hypoelliptic phenomenon, see Kolmogoroff or Bouchut \cite{Ko34,Bouchut2002}.
Using heat kernel bounds and anisotropic Littlewood--Paley methods,
Hao--Wu--Zhang established Schauder estimates for nonlocal kinetic
equations \cite{HaoWuZhang2020}; related nonlocal hypoelliptic estimates
were obtained by Hao--Peng--Zhang \cite{HaoPengZhang2021}.
Anisotropic Besov estimates and paracontrolled methods have also been recently developed for singular kinetic equations and kinetic mean-field systems by Hao et~al., Hao--R\"ockner--Zhang and Chen--Hao--Zhang
\cite{HaoZhangZhuZhu2024,HaoRocknerZhang2026,ChenHaoZhang2026}, with further applications to propagation of chaos and quantitative
approximation given by Hao et~al.\ and Hao--L\^e--Ling \cite{HaoJabirMenozziRocknerZhang2026,HaoLeLing2024}.
More recently, Hao, the third author and Zhang as well as Hao, the third author and Zimmer combined
kinetic semigroup estimates with renormalized kinetic formulations to
study kinetic Fokker--Planck equations with nonlinear diffusion and
Vlasov--Fokker--Planck--Dean--Kawasaki equations with correlated
conservative noise, respectively \cite{HaoWuZhang2026,HWJ25}.
Here we adapt these semigroup methods to rough driving signals,
exploiting their H\"older increments rather than time derivatives to
obtain anisotropic Besov estimates uniform under smooth approximation.

\textbf{Random dynamical systems.}
Random dynamical systems describe stochastic evolution through solution cocycles over a measure preserving flow on the noise space; The framework allows one to study the long-time behaviour of solutions to stochastic equations using objects such as random attractors and invariant measures; see Arnold's monograph \cite{Arnold1998}.
For SPDEs, classical cocycle constructions and further long-time dynamics include the works of Crauel--Flandoli and Mohammed--Zhang--Zhao
\cite{CrauelFlandoli1994,MohammedZhangZhao2008}.  Random attractors and invariant measures for degenerate SPDEs and
stochastic conservation laws were investigated by Gess and Souganidis in
\cite{Gess2013,GS17,GS17-SPA}.

A central difficulty {of cocycle constructions} is to choose solution versions for which the
cocycle identity holds on a common invariant set of full probability;
abstract perfection results address this issue, see Kager--Scheutzow \cite{KagerScheutzow1997}.
Pathwise constructions for evolution equations driven by fractional
Brownian motion were developed by Garrido-Atienza--Lu--Schmalfuss
\cite{GarridoAtienzaLuSchmalfuss2010,GarridoAtienzaLuSchmalfuss2016}. 
For conservation laws and nonlinear diffusion, Friz--Gess and
Fehrman--Gess used pathwise theories to construct random dynamical
systems in the presence of rough fluxes and nonlinear conservative
noise, respectively \cite{FG16,FG19}.
A complementary probabilistic construction, together with ergodicity results, was obtained by Fehrman--Gess--Gvalani for conservative SPDEs with regular noise coefficients \cite{fehrman2022ergodicity}.

Our pathwise theory yields solution cocycles for the kinetic equation
driven by Brownian or fractional Brownian signals on a common invariant
sample space, without initial data dependent exceptional sets; see
Remark~\ref{rem:pathwise-versus-stochastic-RDS} for a comparison with
stochastic kinetic solution theories.
This construction provides a foundation for investigating long-time
dynamics in the hypoelliptic setting.

\subsection{Structure of the paper} 
Section~\ref{sec:preliminaries} introduces the anisotropic Besov spaces and
H\"older driving signals, derives the kinetic formulation and characteristic
transformation, and defines pathwise kinetic solutions and the kinetic semigroup.
Section~\ref{sec:uniqueness} proves the pathwise contraction and uniqueness
by a regularized doubling-of-variables argument.
Section~\ref{sec:existence} constructs solutions through uniform estimates
and compactness and establishes their Besov regularity.
Section~\ref{sec:applications} discusses Brownian driving signals and proves
joint measurability of the solution map and the cocycle property, yielding
a random dynamical system.
\section{Preliminaries}\label{sec:preliminaries}
We first fix the notation used below.
In Section \ref{sec: Besov spaces}, we define the anisotropic Besov spaces used in the existence and regularity estimates.
The H\"older driving paths of \eqref{SPDE-0-intro} are introduced in Section \ref{subsec:holder-driving-paths}, and the kinetic formulation is derived in Section \ref{subsec:transformed-kinetic-derivation}.
We then recall the kinetic semigroup in Section \ref{sec: kinetic semigroup}.

\noindent\textbf{Notation.}
Differential expressions enclosed in parentheses are evaluated as a
whole at the indicated point. In particular, for $a,b\in\mathbb R^d$,
\begin{equation*}
 (v\cdot\nabla_x f)(x+a,v+b)
 :=(v+b)\cdot(\nabla_x f)(x+a,v+b). 
\end{equation*}

We begin with the spaces used to measure the regularity of solutions.
\subsection{Anisotropic Besov spaces}\label{sec: Besov spaces}
The position and velocity variables have different roles in the kinetic
operator $\partial_t+v\cdot\nabla_x-\Delta_v$.
Under the dilation
\begin{equation*}
 (t,x,v)\mapsto(\lambda^2t,\lambda^3x,\lambda v),
 \qquad \lambda>0,
\end{equation*}
all three terms scale with the same degree.
We therefore measure regularity using a frequency decomposition with
weight $3$ in position and weight $1$ in velocity.
We first give the construction for general weights and then take the
kinetic weights.

Write $\mathbb R^N=\mathbb R^{m_1}\times\cdots\times\mathbb R^{m_n}$,
where $m_i\geq1$ and $\sum_{i=1}^n m_i=N$, and fix
$\theta=(\theta_1,\ldots,\theta_n)\in[1,\infty)^n$.
The corresponding dilations and distance are
\begin{equation*}
 \lambda^\theta x:=(\lambda^{\theta_1}x_1,\ldots,
 \lambda^{\theta_n}x_n),\qquad
 |x-y|_\theta:=\sum_{i=1}^n|x_i-y_i|^{1/\theta_i}.
\end{equation*}
Thus $|\lambda^\theta x|_\theta=\lambda|x|_\theta$.
We write
\begin{equation*}
 B_r^\theta(y):=\{x:|x-y|_\theta\leq r\},\qquad
 B_r^\theta:=B_r^\theta(0),\qquad
 \theta\cdot m:=\sum_{i=1}^n\theta_i m_i.
\end{equation*}
The last quantity is the exponent in the volume scaling
$|B_r^\theta|=r^{\theta\cdot m}|B_1^\theta|$.

To separate frequencies at successive scales, choose an even cutoff
$\chi^\theta\in C_c^\infty(\mathbb R^N)$, with $0\leq\chi^\theta\leq1$,
equal to one on $B_1^\theta$ and zero outside $B_{4/3}^\theta$.
We use this cutoff for the low frequencies and differences of its
dilates for the other frequencies,
\begin{equation*}
 \phi_{-1}^\theta:=\chi^\theta,\qquad
 \phi_j^\theta(\xi):=
 \chi^\theta(2^{-\theta(j+1)}\xi)
 -\chi^\theta(2^{-\theta j}\xi),\qquad j\geq0.
\end{equation*}
Here the dilation acts on the frequency blocks in the same way as on
the coordinates above. For $j\geq0$,
\begin{equation*}
 \phi_j^\theta(\xi)=\phi_0^\theta(2^{-\theta j}\xi),\qquad
 \operatorname{supp}\phi_j^\theta
 \subset\{\xi:2^j\leq|\xi|_\theta\leq 2^{j+3}/3\}.
\end{equation*}
Using the telescoping identity
\begin{equation*}
 \sum_{j=-1}^{J}\phi_j^\theta(\xi)
 =\chi^\theta(2^{-\theta(J+1)}\xi)\longrightarrow1
 \qquad\text{as }J\to\infty
\end{equation*}
we see that these multipliers form a partition of unity.

Let $\mathcal S(\mathbb R^N)$ and $\mathcal S'(\mathbb R^N)$ denote
the Schwartz functions and tempered distributions, respectively.
For $f\in\mathcal S'(\mathbb R^N)$, its dyadic blocks are
\begin{equation*}
 \mathcal R_j^\theta f:=
 \mathcal F^{-1}\bigl(\phi_j^\theta\widehat f\bigr),
 \qquad j\geq-1,
\end{equation*}
where $\widehat f=\mathcal Ff$; we also write $\check f=\mathcal F^{-1}f$.
The Fourier transform is extended from $\mathcal S$ to $\mathcal S'$
by duality. The block with $j=-1$ contains the low frequencies, while
the others localise $f$ to anisotropic annuli of radius comparable to $2^j$.
Taking the evenness of the multipliers into account, we have
\begin{equation*}
 \langle\mathcal R_j^\theta f,g\rangle
 =\langle f,\mathcal R_j^\theta g\rangle,
 \qquad f\in\mathcal S'(\mathbb R^N),\quad
 g\in\mathcal S(\mathbb R^N).
\end{equation*}
For background on the Littlewood--Paley construction, see \cite{BC11}.

\begin{definition}\label{def-ani-besov}
Let $s\in\mathbb R$ and $1\leq p\leq\infty$.
The inhomogeneous anisotropic Besov space
$\mathbf B^s_{p;\theta}(\mathbb R^N)$ consists of those
$f\in\mathcal S'(\mathbb R^N)$ for which
\begin{equation*}
 \|f\|_{\mathbf B^s_{p;\theta}(\mathbb R^N)}
 :=\sup_{j\geq-1}2^{sj}
 \|\mathcal R_j^\theta f\|_{L^p(\mathbb R^N)}<\infty.
\end{equation*}
The summability index of the dyadic blocks is thus $\infty$ and is
suppressed in our notation.
\end{definition}

For isotropic weights $\theta=(1,\ldots,1)$, we omit $\theta$ and use
$\mathbf B^s_p$, $\mathcal R_j$, and $\phi_j$.
For functions of position and velocity, the parameters are
\begin{equation}\label{parameters}
 N=2d,\qquad n=2,\qquad m_1=m_2=d,\qquad\theta=(3,1).
\end{equation}
In particular, $|(x,v)|_\theta=|x|^{1/3}+|v|$ and
$\theta\cdot m=4d$.

\subsection{H\"older driving paths}\label{subsec:holder-driving-paths}

For $\beta\in(0,1)$ and $z:[0,T]\to\mathbb R^d$, set
\begin{equation*}
 \|z\|_{C^\beta([0,T];\mathbb R^d)}
 :=\sup_{t\in[0,T]}|z_t|
   +\sup_{0\leq s<t\leq T}\frac{|z_t-z_s|}{|t-s|^\beta}.
\end{equation*}
Throughout the paper, the driving signal $z$ is a fixed H\"older-continuous path satisfying Assumption \ref{ass:holder-path}. For every such path, there exist smooth paths
$z_\delta\in C^\infty([0,T];\mathbb R^d)$, $z_\delta(0)=0$, such that
\begin{equation}\label{eq:smooth-approx-z-delta}
 \begin{gathered}
 \|z_\delta-z\|_{C^{\beta'}([0,T];\mathbb R^d)}\longrightarrow0
 \quad\text{as }\delta\to0,\qquad 0<\beta'<\beta,\\
 \sup_{0<\delta<1}\|z_\delta\|_{C^\beta([0,T];\mathbb R^d)}
 \leq2\|z\|_{C^\beta([0,T];\mathbb R^d)}.
 \end{gathered}
\end{equation}
To construct such approximation paths, one can extend $z$ constantly outside
$[0,T]$, mollify in time, and subtract its value at zero.
We fix this approximating family $(z_\delta)_{0<\delta<1}$ throughout the paper.
All constants depending on the driving signal may depend on $T$, $\beta$,
and $\|z\|_{C^\beta([0,T];\mathbb R^d)}$, but are independent of $\delta$.

\subsection{Derivation of the kinetic equation for the transformed test function}\label{subsec:transformed-kinetic-derivation}
We first derive the kinetic formulation and change of variables for a smooth path $z\in C^1([0,T];\mathbb R^d)$ with $z_0=0$.  This formal calculation gives a formulation that extends to H\"older paths by smooth approximation.

Let
\begin{equation*}
    \chi(x,v,\xi,t)
    :=\mathbf 1_{\{0<\xi<f(x,v,t)\}}-\mathbf 1_{\{f(x,v,t)<\xi<0\}}.
\end{equation*}
For every smooth $S:\mathbb R\to\mathbb R$, we have
\begin{equation*}
    S(f)=S(0)+\int_{\mathbb R}S'(\xi)\chi(x,v,\xi,t)\,d\xi .
\end{equation*}
Applying the chain rule to $S(f)$ in the smooth-path version of \eqref{SPDE-0-intro} and integrating against a test function, we use the preceding identity to obtain
\begin{equation}\label{eq: kinetic equation}
    \partial_t\chi
    =\Delta_v\chi+\partial_\xi q-v\cdot\nabla_x\chi
    -\sum_{i=1}^d A^{i\,\prime}(\xi)\partial_{v_i}\chi\,\dot z_t^i .
\end{equation}
Here $q$ is a nonnegative kinetic measure satisfying
\begin{equation*}
    q\geq \delta_{\xi=f}|\nabla_v f|^2
\end{equation*}
in the sense of measures.  The parabolic part follows from the identities
\begin{equation}\label{eq: distributional equalities for the kinetic function}
    \nabla_v\chi=\delta_{\xi=f}\nabla_vf,
    \qquad
    \nabla_x\chi=\delta_{\xi=f}\nabla_xf,
    \qquad
    \partial_\xi\chi=\delta_{\xi=0}-\delta_{\xi=f},
\end{equation}
and the term at $\xi=0$ is absorbed by the constant contribution $S(0)$ in the kinetic identity above.  In weak form, \eqref{eq: kinetic equation} reads
\begin{multline}\label{eq: final normal kinetic function for full equation}
    \int_{\mathbb R^{2d+1}}\chi(t)\psi(t)
    =
    \int_{\mathbb R^{2d+1}}\chi_0\psi(0)
    +\int_0^t\int_{\mathbb R^{2d+1}}
    \chi\left(\partial_s\psi+\Delta_v\psi+v\cdot\nabla_x\psi\right)\,dx\,dv\,d\xi\,ds\\
    -\int_0^t\int_{\mathbb R^{2d+1}}\partial_\xi\psi\,dq
    +\int_0^t\int_{\mathbb R^{2d+1}}
    \chi\sum_{i=1}^d A^{i\,\prime}(\xi)\partial_{v_i}\psi\,\dot z_s^i\,dx\,dv\,d\xi\,ds ,
\end{multline}
for smooth compactly supported test functions $\psi=\psi(x,v,\xi,s)$.

We now derive the weak formulation associated with the characteristic
translation introduced in the introduction.
Recall that $c_t^\xi,C_t^\xi$ are defined in
\eqref{eq:intro-characteristic-shifts}, $\bar\chi=\chi\circ\Gamma_t^\xi$
in \eqref{transform}.
The corresponding translated kinetic measure is defined by
\begin{equation}\label{eq:translated-kinetic-measure}
 \int_{\mathbb R^{2d+1}\times[0,T]}\Phi\,d\bar q
 :=\int_{\mathbb R^{2d+1}\times[0,T]}
 \Phi(x-C_t^\xi,v-c_t^\xi,\xi,t)\,dq(x,v,\xi,t).
\end{equation}
For smooth $z$, the chain rule gives
\begin{align*}
 \partial_t\bar\chi
 &=(\partial_t\chi)(\Gamma_t^\xi(x,v))
 +(\nabla_x\chi)(\Gamma_t^\xi(x,v))\cdot c_t^\xi+(\nabla_v\chi)(\Gamma_t^\xi(x,v))\cdot\dot c_t^\xi.
\end{align*}
Since $\dot C_t^\xi=c_t^\xi$ and
$\dot c_t^\xi=(A^{1\,\prime}(\xi)\dot z_t^1,\ldots,
A^{d\,\prime}(\xi)\dot z_t^d)$, substituting
\eqref{eq: kinetic equation} cancels the rough velocity transport and
the additional spatial transport generated by the velocity shift.
Since the translation depends on $\xi$, we define its action on the kinetic
measure by duality, using the operator
$\mathcal D_\xi^\Gamma$ defined in \eqref{eq: definition of D xi Gamma}.
It follows that the transformed equation formally reads
\begin{equation}\label{eq: equation for bar chi}
    \partial_t\bar\chi
    =\Delta_v\bar\chi-v\cdot\nabla_x\bar\chi-\mathcal D_\xi^{\Gamma,*}\bar q ,
\end{equation}
where $\mathcal D_\xi^{\Gamma,*}$ denotes the distributional adjoint acting on the measure $\bar q$.

Equivalently, for every $\Phi\in C_c^\infty(\mathbb R^{2d}\times\mathbb R\times[0,T))$,
\begin{multline}\label{eq:smooth-transformed-weak-form}
    \int_{\mathbb R^{2d+1}}\chi_0(x,v,\xi)\Phi(x,v,\xi,0)\,dx\,dv\,d\xi\\
    +\int_0^T\int_{\mathbb R^{2d+1}}
    \bar\chi
    \left(\partial_t\Phi+\Delta_v\Phi+v\cdot\nabla_x\Phi\right)\,dx\,dv\,d\xi\,dt
    =
    \int_0^T\int_{\mathbb R^{2d+1}}
    \left(
    \partial_\xi\Phi
    -\nabla_x\Phi\cdot\partial_\xi C_t^\xi
    -\nabla_v\Phi\cdot\partial_\xi c_t^\xi
    \right)\,d\bar q .
\end{multline}
To compute the measure term in \eqref{eq:smooth-transformed-weak-form}, in the weak formulation
\eqref{eq: final normal kinetic function for full equation}, take
\begin{equation*}
    \psi(x,v,\xi,t)=\Phi(x-C_t^\xi,v-c_t^\xi,\xi,t).
\end{equation*}
Since the shifts depend on $\xi$, differentiating with respect to $\xi$ gives
\begin{align*}
    \partial_\xi\psi(x,v,\xi,t)
    &=
    \partial_\xi\Phi(x-C_t^\xi,v-c_t^\xi,\xi,t)\\
    &\quad
    -\nabla_x\Phi(x-C_t^\xi,v-c_t^\xi,\xi,t)\cdot\partial_\xi C_t^\xi
    -\nabla_v\Phi(x-C_t^\xi,v-c_t^\xi,\xi,t)\cdot\partial_\xi c_t^\xi .
\end{align*}
We thus obtain the kinetic-measure contribution
\begin{align*}
    \int_0^T\int_{\mathbb R^{2d+1}}\partial_\xi\psi\,dq
    &=
    \int_0^T\int_{\mathbb R^{2d+1}}
    \Big(
    \partial_\xi\Phi
    -\nabla_x\Phi\cdot\partial_\xi C_t^\xi
    -\nabla_v\Phi\cdot\partial_\xi c_t^\xi
    \Big)(x-C_t^\xi,v-c_t^\xi,\xi,t)\,dq(x,v,\xi,t)\\
    &=
    \int_0^T\int_{\mathbb R^{2d+1}}
    \Big(
    \partial_\xi\Phi
    -\nabla_x\Phi\cdot\partial_\xi C_t^\xi
    -\nabla_v\Phi\cdot\partial_\xi c_t^\xi
    \Big)(x,v,\xi,t)\,d\bar q(x,v,\xi,t).
\end{align*}
The right-hand side of \eqref{eq:smooth-transformed-weak-form} therefore contains the terms with
$\partial_\xi C_t^\xi$ and $\partial_\xi c_t^\xi$, which vanish for translations independent of $\xi$.
We can also see this cancellation through the test function.  Taking
\begin{equation}\label{eq: transformed test function}
    \psi(x,v,\xi,t)
    =\Phi(x-C_t^\xi,v-c_t^\xi,\xi,t)
\end{equation}
in \eqref{eq: final normal kinetic function for full equation}, we see that the term with $\dot z$ cancels with the time derivative of the translated test, while $\partial_\xi\psi$ gives the three terms on the right-hand side of \eqref{eq:smooth-transformed-weak-form}.

We now fix the H\"older path from Assumption~\ref{ass:holder-path}.  Because the coefficient of each component of $z$ is independent of the translated state variable, the velocity shift is defined directly by
\begin{equation}\label{eq:c-holder-shift}
    c_t^\xi
    :=\big(A^{1\,\prime}(\xi)z_t^1,\ldots,
            A^{d\,\prime}(\xi)z_t^d\big),
    \qquad c_0^\xi=0.
\end{equation}
We then set
\begin{equation}\label{eq:C-shift}
    C_t^\xi:=\int_0^t c_r^\xi\,dr .
\end{equation}
It follows from \eqref{eq:smooth-approx-z-delta} that the smooth shifts converge uniformly in time and locally uniformly in $\xi$.
Under Assumption~\ref{ass:A}, the derivatives with respect to $\xi$ are well defined and satisfy
\begin{equation*}
    \partial_\xi c_t^\xi=(A^{1\,\prime\prime}(\xi)z_t^1,\ldots,A^{d\,\prime\prime}(\xi)z_t^d),
    \qquad
    \partial_\xi C_t^\xi=\int_0^t\partial_\xi c_r^\xi\,dr .
\end{equation*}
For each $t$ and $\xi$, the map $(x,v)\mapsto(x+C_t^\xi,v+c_t^\xi)$ preserves Lebesgue measure on $\mathbb R^{2d}$.  We can therefore transfer the transformation to the test function in the weak formulation.  This form is stable under H\"older approximation and leads to the following definition.

\begin{definition}\label{def:pathwise-kinetic-solution}
Let Assumption~\ref{ass:holder-path} hold, let $c^\xi$, $C^\xi$, and $\Gamma_t^\xi$ be defined by \eqref{eq:c-holder-shift}, \eqref{eq:C-shift}, and \eqref{transform}, and let $f_0\in L^1(\mathbb{R}^{2d})\cap L^2(\mathbb{R}^{2d})$.  An $L^1(\mathbb R^{2d})$-valued map $f$ is called a pathwise kinetic solution of \eqref{SPDE-0-intro} driven by $z$ with initial datum $f_0$ if the following properties hold.

First,
\begin{equation}\label{eq: regularity of solution in definition of kinetic solution}
    f\geq0\quad\text{a.e.},\qquad
    f\in { C([0,T];L^1(\mathbb R^{2d}))}\cap L^2([0,T];L^2(\mathbb R_x^d;H^1(\mathbb R_v^d))),
\end{equation}
{
with $f(0)=f_0$ in $L^1(\mathbb R^{2d})$,
}
and its kinetic function
\begin{equation*}
    \chi(x,v,\xi,t):=\mathbf 1_{\{0<\xi<f(x,v,t)\}}-\mathbf 1_{\{f(x,v,t)<\xi<0\}}
\end{equation*}
is regarded as a distribution on $\mathbb R^{2d}\times\mathbb R\times[0,T]$.

Second, there exists a bounded, nonnegative Radon measure $q$ on $\mathbb R^{2d}\times\mathbb R\times[0,T]$ such that
\begin{equation}\label{eq: inequality for kinetic measure}
    q\geq \delta_{\xi=f}|\nabla_v f|^2
\end{equation}
in the sense of measures.
{
We also require that $q$ have no atoms in time,
\begin{equation*}
    q(\mathbb R^{2d}\times\mathbb R\times\{t\})=0,
    \qquad t\in[0,T].
\end{equation*}
}
For a test function $\Phi\in C_c^\infty(\mathbb R^{2d}\times\mathbb R\times[0,T))$, we write
\begin{equation*}
    \Phi^\Gamma(x,v,\xi,t):=\Phi(x-C_t^\xi,v-c_t^\xi,\xi,t).
\end{equation*}
Finally, for every transformed test function associated with $\Phi\in C_c^\infty(\mathbb R^{2d}\times\mathbb R\times[0,T))$, we have
\begin{multline}\label{eq:pathwise-kinetic-weak-definition}
    \int_{\mathbb R^{2d+1}}\chi(x,v,\xi,0)\Phi^\Gamma(x,v,\xi,0)\,dx\,dv\,d\xi\\
    +\int_0^T\int_{\mathbb R^{2d+1}}
    \chi(x,v,\xi,t)
    \left(\partial_t\Phi+\Delta_v\Phi\right)
    (x-C_t^\xi,v-c_t^\xi,\xi,t)\,dx\,dv\,d\xi\,dt\\
    +\int_0^T\int_{\mathbb R^{2d+1}}
    \chi(x,v,\xi,t)(v-c_t^\xi)\cdot\nabla_x\Phi
    (x-C_t^\xi,v-c_t^\xi,\xi,t)\,dx\,dv\,d\xi\,dt\\
    =
    \int_0^T\int_{\mathbb R^{2d+1}}
    \left(
    \partial_\xi\Phi
    -\nabla_x\Phi\cdot\partial_\xi C_t^\xi
    -\nabla_v\Phi\cdot\partial_\xi c_t^\xi
    \right)(x-C_t^\xi,v-c_t^\xi,\xi,t)\,dq(x,v,\xi,t).
\end{multline}
Here $\chi(x,v,\xi,0)=\mathbf 1_{\{0<\xi<f_0(x,v)\}}-\mathbf 1_{\{f_0(x,v)<\xi<0\}}$, and we have used $c_0^\xi=C_0^\xi=0$ in the initial term.
\end{definition}

\begin{remark}
For a fixed H\"older path $z$, this definition is deterministic.  For Brownian paths, it is applied for almost every sample paths.  The transformation $\Gamma_t^\xi$ absorbs the path-dependent velocity transport into the test functions.  In \eqref{eq:pathwise-kinetic-weak-definition}, all dependence on $z$ is thus contained in $\Phi^\Gamma$, and a separate integral against the nonsmooth path is not needed.
\end{remark}

\subsection{The kinetic semigroup} \label{sec: kinetic semigroup}
We recall the semigroup of the kinetic operator (\eqref{SPDE-0-intro} with $A^i=0$ for every $i=1,\hdots,d$), which will be useful in the existence proof.
It was first obtained by Kolmogoroff \cite{Ko34}.

Let $(\bar{\Omega},\bar{\mathcal{F}},\bar{\mathbb{P}})$ be another probability space. Let $B(t)$ denote a $d$-dimensional Brownian motion on it, and define the stochastic processes
$$
(X(t), V(t)) := \left(-\sqrt{2} \int_0^t B(s)\,ds, \sqrt{2} B(t)\right).
$$
This is the solution of the particle system \eqref{SDE-0-intro} without the H\"older driving common noise ($\sigma_N=0$).
The kinetic semigroup $(P^{kine}_t)_{t \geq 0}$ associated with this process is defined by
\begin{align}\label{k-semigroup}
(P^{kine}_t f)(x,v) = \bar{\mathbb{E}} f(x-tv+X_t, v+V_t) = (\Gamma_t p_t) \ast (\Gamma_t f)(x,v),
\end{align}
where the translation operator $\Gamma_t$ is given by
\begin{align}\label{t-semigroup}
(\Gamma_t f)(x,v) = f(x-tv, v).
\end{align}
This translation is deterministic, whereas $\Gamma_t^\xi$ in Subsection~\ref{subsec:transformed-kinetic-derivation} depends on the driving path.

In \eqref{k-semigroup}, $\ast$ denotes convolution in $x$ and $v$.  Using the definition of $\Gamma_t$ and the change of variables $z=y-tw$, we see that
\begin{multline*}
    (\Gamma_t p_t) \ast (\Gamma_t f)(x,v)=\int_{\mathbb{R}^{2d}}(\Gamma_t p_t)(x-y,v-w)(\Gamma_t f)(y,w)\,dy\,dw\\
    =\int_{\mathbb{R}^{2d}} p_t(x-y-t(v-w),v-w) f(y-tw,w)\,dy\,dw=\int_{\mathbb{R}^{2d}} p_t(x-z-tv,v-w) f(z,w)\,dz\,dw.
\end{multline*}

The transition density $p_t$ was computed in \cite{Ko34} and is given by
\begin{align}\label{density}
p_t(x,v) = \left(\frac{\sqrt{3}}{2\pi t^2}\right)^d \exp\left\{ -\frac{3|x|^2 + |3x + 2tv|^2}{4t^3} \right\}.
\end{align}

\section{Uniqueness}\label{sec:uniqueness}

In this section we prove the uniqueness and contraction parts of Theorem~\ref{thm:pathwise-wellposedness}.
We begin in Section \ref{sec: main ideas and informal proof of uniqueness} with an informal proof which illustrates the key ideas. 
The rigorous proof is given in Section \ref{sec: rigorous proof of uniqueness}.
The remaining technical estimates are proved in Section \ref{sec: technical estimates for uniqueness}.

\subsection{Main ideas and informal proof of uniqueness}\label{sec: main ideas and informal proof of uniqueness}
The uniqueness proof follows the doubling of variables strategy of \cite{LionsPerthameSouganidis2013,LionsPerthameSouganidis2014, GS17-SPA}.
The characteristic transformation from Section \ref{sec:preliminaries} removes the rough transport.
The transformed kinetic function then satisfies a deterministic kinetic Fokker--Planck equation, with the nonlinearity contained in the transformed kinetic measure.

As in the statement of the theorem,  let $(f^1,\chi^1,q^1),\, (f^2,\chi^2,q^2)$ 
be two pathwise kinetic solutions in the sense of Definition \ref{def:pathwise-kinetic-solution}, driven by the same rough signal.
For $i=1,2$, we recall from Section \ref{subsec:transformed-kinetic-derivation} that the characteristic translation of the kinetic function $\bar\chi^i=\chi^i\circ \Gamma^\xi_t$ satisfies the deterministic equation \eqref{eq: equation for bar chi}:
\begin{equation*}
    \partial_t\bar\chi^i
    =\Delta_v\bar\chi^i-v\cdot\nabla_x\bar\chi^i-\mathcal D_\xi^{\Gamma,*}\bar q^i .
\end{equation*}

Using the indicator function identities, we have
\begin{multline}\label{eq: writting difference of solutions in terms of kinetic function}
    \|f^1(t)-f^2(t)\|_{L^1(\mathbb{R}^{2d})}=\int_{\mathbb{R}}\int_{\mathbb{R}^{2d}}|\chi^1(x,v,\xi,t)-\chi^2(x,v,\xi,t)|^2\,dx\,dv\,d\xi\\
    =\int_{\mathbb{R}}\int_{\mathbb{R}^{2d}}\left(|\chi^1(x,v,\xi,t)|+|\chi^2(x,v,\xi,t)|-2\chi^1(x,v,\xi,t)\chi^2(x,v,\xi,t)\right)\,dx\,dv\,d\xi.
\end{multline}

Since $(x,v)\mapsto \Gamma^\xi_t(x,v)$ preserves measure and the two solutions have the same driver, we can replace $\chi$ by $\bar\chi$ to obtain
\begin{equation}\label{eq: equation for L1 norm difference for f}
    \|f^1(t)-f^2(t)\|_{L^1(\mathbb{R}^{2d})}=\int_{\mathbb{R}}\int_{\mathbb{R}^{2d}}\left(|\bar\chi^1(x,v,\xi,t)|+|\bar\chi^2(x,v,\xi,t)|-2\bar\chi^1(x,v,\xi,t)\bar\chi^2(x,v,\xi,t)\right)\,dx\,dv\,d\xi,
\end{equation}
whose right-hand side is well defined for nonsmooth $z$.

To control the $L^1(\mathbb R^{2d})$ distance in time, we estimate
\begin{equation*}
    \partial_t\int_{\mathbb{R}}\int_{\mathbb{R}^{2d}}\left(|\bar\chi^1(x,v,\xi,t)|+|\bar\chi^2(x,v,\xi,t)|-2\bar\chi^1(x,v,\xi,t)\bar\chi^2(x,v,\xi,t)\right)\,dx\,dv\,d\xi.
\end{equation*}

We first consider the product term.
Using the product rule, we have that
\begin{multline*}
    -2\partial_t\int_{\mathbb{R}}\int_{\mathbb{R}^{2d}}\bar\chi^1(x,v,\xi,t)\bar\chi^2(x,v,\xi,t)\,dx\,dv\,d\xi\\
    =-2\int_{\mathbb{R}}\int_{\mathbb{R}^{2d}}\left(\partial_t\bar\chi^1(x,v,\xi,t)\bar\chi^2(x,v,\xi,t)+\bar\chi^1(x,v,\xi,t)\partial_t\bar\chi^2(x,v,\xi,t)\right)\,dx\,dv\,d\xi\\
    =-2\int_{\mathbb{R}}\int_{\mathbb{R}^{2d}}\left[\left(\Delta_v\bar\chi^1-v\cdot\nabla_x\bar\chi^1-\mathcal D_\xi^{\Gamma,*}\bar q^1\right)\bar\chi^2+\bar\chi^1\left(\Delta_v\bar\chi^2-v\cdot\nabla_x\bar\chi^2-\mathcal D_\xi^{\Gamma,*}\bar q^2\right)\right]\,dx\,dv\,d\xi.
\end{multline*}
We include the first two terms in each bracket in the parabolic term below and first treat the kinetic-measure terms.
The operator $\mathcal D_\xi^{\Gamma,*}$ cancels the $\xi$-dependence of the characteristic shift in $\bar\chi$.
By the chain rule, we have
\begin{equation*}
\begin{cases}
\partial_\xi\bar\chi^2=(\partial_\xi\chi^2)\circ\Gamma_t^\xi+(\nabla_x\chi^2)\circ\Gamma_t^\xi\cdot\partial_\xi C_t^\xi+ \nabla_v\chi^2)\circ\Gamma_t^\xi\cdot\partial_\xi c_t^\xi,\\
 \nabla_x\bar\chi^2=(\nabla_x\chi^2)\circ\Gamma_t^\xi,\\ \nabla_v\bar\chi^2=(\nabla_v\chi^2)\circ\Gamma_t^\xi,
\end{cases}
\end{equation*}
it follows that $ \mathcal D_\xi^\Gamma\bar\chi^2=(\partial_\xi\chi^2)\circ\Gamma_t^\xi$.
Using the pullback of $q$, denoted by $\bar{q}$, we return to the original variables.
This gives
\begin{multline}\label{eq: kinetic measure term in formal proof}
    \int_{\mathbb{R}}\int_{\mathbb{R}^{2d}} \left(\bar\chi^2 \mathcal D_\xi^{\Gamma,*}\,d\bar{q}^1(x,v,\xi,t)+\bar\chi^1 \mathcal D_\xi^{\Gamma,*}\,d\bar{q}^2(x,v,\xi,t)\right)\\
    =\int_{\mathbb{R}}\int_{\mathbb{R}^{2d}} \left((\partial_\xi\chi^2)\circ\Gamma_t^\xi\,d\bar q^1(x,v,\xi,t)+(\partial_\xi\chi^1)\circ\Gamma_t^\xi\,d\bar q^2(x,v,\xi,t)\right)\\
    = \int_{\mathbb{R}}\int_{\mathbb{R}^{2d}}
    \left(\partial_\xi\chi^2\,d q^1(x,v,\xi,t)+\partial_\xi\chi^1\,d q^2(x,v,\xi,t)\right).
\end{multline}

Taking \eqref{eq: distributional equalities for the kinetic function}, $\partial_\xi\chi=\delta_{\xi=0}-\delta_{\xi=f}$, into account, we obtain
\begin{multline*}
    2\int_{\mathbb{R}}\int_{\mathbb{R}^{2d}}\left(\partial_\xi \chi^2\,dq^1+\partial_\xi\chi^1\,dq^2\right)\\
    =2\int_{\mathbb{R}^{2d}}\left(dq^1(x,v,0,t)+dq^2(x,v,0,t)\right)-2 \int_{\mathbb{R}}\int_{\mathbb{R}^{2d}}\delta_0(\xi-f^2)\,dq^1-2 \int_{\mathbb{R}}\int_{\mathbb{R}^{2d}}\delta_0(\xi-f^1)\,dq^2.
\end{multline*}

Combining these identities, we obtain the decomposition
\begin{equation*}
    -2\partial_t\int_{\mathbb{R}}\int_{\mathbb{R}^{2d}}\bar\chi^1(x,v,\xi,t)\bar\chi^2(x,v,\xi,t)\,dx\,dv\,d\xi=I_t^{par}+I_t^{hyp},
\end{equation*}
with the parabolic term
\begin{multline}\label{eq: parabolic term in uniqueness proof}
    I_t^{par}:=-2\int_{\mathbb{R}}\int_{\mathbb{R}^{2d}}\left[\left(\Delta_v\bar\chi^1-v\cdot\nabla_x\bar\chi^1\right)\bar\chi^2+\bar\chi^1\left(\Delta_v\bar\chi^2-v\cdot\nabla_x\bar\chi^2\right)\right]\,dx\,dv\,d\xi\\
    -2 \int_{\mathbb{R}}\int_{\mathbb{R}^{2d}}\delta_0(\xi-f^2)\,dq^1-2 \int_{\mathbb{R}}\int_{\mathbb{R}^{2d}}\delta_0(\xi-f^1)\,dq^2,
\end{multline}
and the hyperbolic term 
\begin{equation}
    I_t^{hyp}:=2\int_{\mathbb{R}^{2d}}\left(dq^1(x,v,0,t)+dq^2(x,v,0,t)\right).
\end{equation}

\textbf{The hyperbolic term}
Multiplying \eqref{eq: equation for bar chi} by $\sgn(\xi)$, we integrate by parts for $i=1,2$.
Using \eqref{eq:smooth-transformed-weak-form}, the independence of $\sgn(\xi)$ from $(x,v)$, and $\partial_\xi\sgn=2\delta_0$, we obtain
\begin{align*}
    \partial_t\int_{\mathbb{R}}\int_{\mathbb{R}^{2d}}|\bar\chi^i(x,v,\xi,t)|\,dx\,dv\,d\xi&=\partial_t\int_{\mathbb{R}}\int_{\mathbb{R}^{2d}}\sgn(\xi)\bar\chi^i(x,v,\xi,t)\,dx\,dv\,d\xi\\
    &=\int_{\mathbb{R}}\int_{\mathbb{R}^{2d}}\sgn(\xi)\left(\Delta_v\bar\chi^i-v\cdot\nabla_x\bar\chi^i-\mathcal D_\xi^{\Gamma,*}\bar q^i\right)\,dx\,dv\,d\xi\\
    &=-\int_{\mathbb{R}}\int_{\mathbb{R}^{2d}}\sgn(\xi)\mathcal D_\xi^{\Gamma,*}\bar q^i\,dx\,dv\,d\xi\\
    &=-\int_{\mathbb{R}}\int_{\mathbb{R}^{2d}}\partial_\xi\sgn(\xi) q^i\,dx\,dv\,d\xi\\
    &=-2\int_{\mathbb{R}}\int_{\mathbb{R}^{2d}} \,dq^i(x,v,0,t),
\end{align*}
It follows that the hyperbolic term cancels with the first-order terms in \eqref{eq: equation for L1 norm difference for f},
\begin{equation*}
    I_t^{hyp}=-\partial_t\int_{\mathbb{R}}\int_{\mathbb{R}^{2d}}|\bar\chi^1(x,v,\xi,t)|\,dx\,dv\,d\xi-\partial_t\int_{\mathbb{R}}\int_{\mathbb{R}^{2d}}|\bar\chi^2(x,v,\xi,t)|\,dx\,dv\,d\xi.
\end{equation*}
It remains to treat the parabolic terms.

\textbf{The parabolic term}
We first consider the parabolic terms \eqref{eq: parabolic term in uniqueness proof} involving $\Delta_v\bar\chi^i$. 
Integrating by parts and using $\nabla_v\bar\chi^i=\delta_{\xi=f^i}\nabla_vf^i$ together with Young's inequality, we have
\begin{align*}
    -2\int_{\mathbb{R}}\int_{\mathbb{R}^{2d}}\left[\Delta_v\bar\chi^1\bar\chi^2+\bar\chi^1\Delta_v\bar\chi^2\right]\,dx\,dv\,d\xi&=4\int_{\mathbb{R}}\int_{\mathbb{R}^{2d}}\nabla_v\bar\chi^1\cdot\nabla_v\bar\chi^2\,dx\,dv\,d\xi\\
    &=4\int_{\mathbb{R}}\int_{\mathbb{R}^{2d}}\delta_{\xi=f^1}\delta_{\xi=f^2}\nabla_vf^1\cdot\nabla_vf^2\,dx\,dv\\
    &\leq 2\int_{\mathbb{R}}\int_{\mathbb{R}^{2d}}\delta_{\xi=f^1}\delta_{\xi=f^2}\left(|\nabla_v f^1|^2+|\nabla_v f^2|^2\right)\,dx\,dv
\end{align*}
Taking the kinetic-measure bound \eqref{eq: inequality for kinetic measure} into account,
\begin{equation}\label{eq: distributional identity for kinetic measure}
     q^i\geq \delta_{\xi=f^i}|\nabla_v f^i|^2,
\end{equation}
we obtain
\begin{equation*}
    4\int_{\mathbb{R}}\int_{\mathbb{R}^{2d}}\nabla_v\bar\chi^1\cdot\nabla_v\bar\chi^2\,dx\,dv\,d\xi\leq 2 \int_{\mathbb{R}}\int_{\mathbb{R}^{2d}}\delta_0(\xi-f^2)\,dq^1+2 \int_{\mathbb{R}}\int_{\mathbb{R}^{2d}}\delta_0(\xi-f^1)\,dq^2.
\end{equation*}
This gives the nonpositive contribution
\begin{equation*}
    -2\int_{\mathbb{R}}\int_{\mathbb{R}^{2d}}\left[\Delta_v\bar\chi^1\bar\chi^2+\bar\chi^1\Delta_v\bar\chi^2\right]\,dx\,dv\,d\xi-2 \int_{\mathbb{R}}\int_{\mathbb{R}^{2d}}\delta_0(\xi-f^2)\,dq^1-2 \int_{\mathbb{R}}\int_{\mathbb{R}^{2d}}\delta_0(\xi-f^1)\,dq^2\leq 0.
\end{equation*}

The remaining terms come from the transport
\begin{equation*}
    2\int_{\mathbb{R}}\int_{\mathbb{R}^{2d}}\left[v\cdot\nabla_x\bar\chi^1\bar\chi^2+\bar\chi^1 v\cdot\nabla_x\bar\chi^2\right]\,dx\,dv\,d\xi.
\end{equation*}
 Using the product rule and integrating by parts, we see that this term vanishes,
 \begin{equation}\label{eq: parabolic transport in informal proof}
     2\int_{\mathbb{R}}\int_{\mathbb{R}^{2d}}\left[v\cdot\nabla_x\bar\chi^1\bar\chi^2+\bar\chi^1 v\cdot\nabla_x\bar\chi^2\right]\,dx\,dv\,d\xi=2\int_{\mathbb{R}}\int_{\mathbb{R}^{2d}}v\cdot\nabla_x(\bar\chi^1\bar\chi^2)\,dx\,dv\,d\xi=0.
 \end{equation}
We conclude that 
\begin{equation*}
    I_t^{par}\leq 0.
\end{equation*}

\textbf{Conclusion}
Combining the parabolic and hyperbolic terms, we have
\begin{equation*}
    \partial_t\|f^1(t)-f^2(t)\|_{L^1(\mathbb{R}^{2d})}=\int_{\mathbb{R}}\int_{\mathbb{R}^{2d}}\left(\partial_t|\bar\chi^1(x,v,\xi,t)|+\partial_t|\bar\chi^2(x,v,\xi,t)|+I_t^{par}+I_t^{hyp}\right)\,dx\,dv\,d\xi\leq 0.
\end{equation*}
Integrating in time, we obtain, for every $0\leq s\leq t\leq T$,
\begin{equation*}
    \|f^1(t)-f^2(t)\|_{L^1(\mathbb{R}^{2d})}\leq \|f^1(s)-f^2(s)\|_{L^1(\mathbb{R}^{2d})}.
\end{equation*}
Taking $s=0$ gives the $L^1(\mathbb R^{2d})$ contraction and uniqueness.

\subsection{Rigorous proof of uniqueness}\label{sec: rigorous proof of uniqueness}
Let
$(f^1,\chi^1,q^1),\, (f^2,\chi^2,q^2)$ 
be two pathwise kinetic solutions in the sense of Definition \ref{def:pathwise-kinetic-solution}, driven by the same rough signal.

We again start from \eqref{eq: writting difference of solutions in terms of kinetic function},
\begin{equation*}
    \|f^1(t)-f^2(t)\|_{L^1(\mathbb{R}^{2d})}=\int_{\mathbb{R}}\int_{\mathbb{R}^{2d}}\left(|\chi^1(x,v,\xi,t)|+|\chi^2(x,v,\xi,t)|-2\chi^1(x,v,\xi,t)\chi^2(x,v,\xi,t)\right)\,dx\,dv\,d\xi.
\end{equation*}
To apply the kinetic equation \eqref{eq:pathwise-kinetic-weak-definition}, we first smooth $\chi^i$ by convolution.
We can then compute the time derivative and estimate the resulting error terms.

For $t\in[0,T]$ define
\begin{equation}\label{eq: definition of G}
    G(t):= \int_{\mathbb{R}}\int_{\mathbb{R}^{2d}}|\chi^1(x,v,\xi,t)-\chi^2(x,v,\xi,t)|^2\,dx\,dv\,d\xi.
\end{equation}

Let $\kappa^\varepsilon_{2d}$ and $\kappa^\delta_1$ denote { nonnegative even} standard mollifiers of scale $\varepsilon$ and $\delta$ on $\mathbb{R}^{2d}$ and $\mathbb{R}$ respectively.
We define the mollifier in $\mathbb{R}^{2d}$ translated along the characteristics by
\begin{equation*}
    \kappa^{\varepsilon,trans}_{2d}(x,y,v,w,\xi,t):=\kappa^\varepsilon_{2d}(x-C_t^\xi-y,v-c_t^\xi-w),
\end{equation*}
and include smoothing in $\xi$ by setting
\begin{align}\label{eq: product of convolution kernel}
   \kappa^{\varepsilon,\delta}(x,y,v,w,\xi,\eta)&:={ \kappa^{\varepsilon}_{2d}(x-y,v-w)} \kappa^\delta_1(\xi-\eta),\notag\\
    \kappa^{\varepsilon,\delta,trans}(x,y,v,w,\xi,\eta,t)&:=\kappa^{\varepsilon,trans}_{2d}(x,y,v,w,\xi,t) \kappa^\delta_1(\xi-\eta).
\end{align}

To use Definition \ref{def:pathwise-kinetic-solution}, we smooth $\chi^i$ in $(x,v,\xi)$ with $\kappa^{\varepsilon,\delta,trans}$.
For the limits $\varepsilon,\delta\to0$, we also localise in $(x,v,\xi)$ with a smooth cutoff $\psi\in C_c^\infty(\mathbb{R}^{2d+1})$.
We take a family $(\psi_R)_{R\geq 1}$ tending to one as $R\to\infty$.
Its precise form will be given when we estimate the cutoff terms.
We thus consider the regularised version of \eqref{eq: definition of G},
\begin{multline}\label{eq: G epsilon psi delta}
    G_{\varepsilon,\psi,\delta}(t):= \int_{\mathbb{R}}\int_{\mathbb{R}^{2d}}\psi(x,v,\xi) (\sgn\ast\kappa^{\delta}_1)(\xi)\left((\chi^1+\chi^2)\ast\kappa^{\varepsilon,\delta, trans}\right)(x,v,\xi,t) \,dx\,dv\,d\xi\\
    -2\int_{\mathbb{R}}\int_{\mathbb{R}^{2d}} \psi(x,v,\xi)\left(\chi^1\ast\kappa^{\varepsilon,\delta, trans}\right)(x,v,\xi,t)\left(\chi^2\ast\kappa^{\varepsilon,\delta, trans}\right)(x,v,\xi,t) \,dx\,dv\,d\xi.
\end{multline}
To prove the $L^1(\mathbb R^{2d})$ contraction in Theorem \ref{thm:pathwise-wellposedness}, we estimate the time derivative of $G_{\varepsilon,\psi,\delta}(t)$ to prove non-positivity.
As in the informal proof, we begin with the mixed term.

For fixed $\varepsilon,\delta$, the weak formulation and the absence of time
atoms of $q^i$ imply that $\chi^i*\kappa^{\varepsilon,\delta,trans}$ is continuous
and of bounded variation in time.  With the help of the BV product rule, we obtain, in the sense
of distributions,
\begin{align*}\label{eq: mixed term}
    &-2\frac{d}{dt}\int_{\mathbb{R}}\int_{\mathbb{R}^{2d}} \psi\left(\chi^1\ast\kappa^{\varepsilon,\delta, trans}\right)\left(\chi^2\ast\kappa^{\varepsilon,\delta, trans}\right) \,dx\,dv\,d\xi\\
    =&-2\int_{\mathbb R^{2d+1}}\psi
    \left(\chi^2\ast\kappa^{\varepsilon,\delta,trans}\right)
    \frac{d}{dt}\left(\chi^1\ast\kappa^{\varepsilon,\delta,trans}\right)
    \,dx\,dv\,d\xi\\
    &-2\int_{\mathbb R^{2d+1}}\psi
    \left(\chi^1\ast\kappa^{\varepsilon,\delta,trans}\right)
    \frac{d}{dt}\left(\chi^2\ast\kappa^{\varepsilon,\delta,trans}\right)
    \,dx\,dv\,d\xi\\
   =:&I_{1,2}(t)+I_{2,1}(t).
\end{align*}
{ Thus $I_{1,2}$ contains the time derivative of the first kinetic
function, paired with the second; $I_{2,1}$ has the two roles interchanged.}
Throughout the proof, the outer integration variables are $(x,v,\xi)$.
The convolutions of $\chi^1$ and $\chi^2$ are specified using the variables $(y,w,\eta)$ and $(y',w',\eta')$ respectively.
{ We first compute $I_{1,2}(t)$. Expanding the convolutions and
using the weak equation for $\chi^1$, we have}
\begin{align*}
    { I_{1,2}(t)}&{ =}-2\int_{\mathbb{R}^{6d+3}} \psi(x,v,\xi) \chi^2(y',w',\eta',t)\kappa^{\varepsilon,\delta, trans}(y',x, w',v,\eta',\xi,t)\\
    &\qquad \left(\partial_t\kappa^{\varepsilon,\delta}+\Delta_w \kappa^{\varepsilon,\delta}+{ w}\cdot\nabla_y\kappa^{\varepsilon,\delta}\right)(y-C_t^\eta,x,w-c_t^\eta,v,\xi,\eta,t)\chi^1(y,w,\eta,t)\\
    &\qquad\,dy\,dy' \,dw\,dw' \, d\eta\,d\eta'\,\,dx\,dv\,d\xi\\
    &\quad +2\int_{\mathbb{R}^{6d+3}} \psi(x,v,\xi) \chi^2(y',w',\eta',t)\kappa^{\varepsilon,\delta,trans}(y',x, w',v,\eta',\xi,t)\\
    &\quad \left(\partial_\eta \kappa^{\varepsilon,\delta}-\nabla_y \kappa^{\varepsilon,\delta}\cdot\partial_\eta C_t^\eta-\nabla_w\kappa^{\varepsilon,\delta}\cdot\partial_\eta c_t^\eta\right)(y-C_t^\eta,x,w-c_t^\eta,v,\xi,\eta,t)\\
    &\qquad\,dq^1(y,w,\eta,t)\,dy'\,dw'\,d\eta'\,\,dx\,dv\,d\xi.
\end{align*}
{ The first integral contains the drift and diffusion terms.
We now compute the second integral, containing the kinetic measure $dq^1$.
As in \eqref{eq: kinetic measure term in formal proof}, the chain rule gives}
\begin{align*}
    &2\int_{\mathbb{R}^{6d+3}} \psi(x,v,\xi) \chi^2(y',w',\eta',t)\kappa^{\varepsilon,\delta,trans}(y',x, w',v,\eta',\xi,t)\\
    &\quad \left(\partial_\eta \kappa^{\varepsilon,\delta}-\nabla_y \kappa^{\varepsilon,\delta}\cdot\partial_\eta C_t^\eta-\nabla_w\kappa^{\varepsilon,\delta}\cdot\partial_\eta c_t^\eta\right)(y-C_t^\eta,x,w-c_t^\eta,v,\xi,\eta,t)\\
    &\qquad\,dq^1(y,w,\eta,t)\,dy'\,dw'\,d\eta'\,\,dx\,dv\,d\xi\\
    &=2\int_{\mathbb{R}^{6d+3}} \psi(x,v,\xi) \chi^2(y',w',\eta',t)\kappa^{\varepsilon,\delta,trans}(y',x, w',v,\eta',\xi,t)\\
    &\quad \partial_\eta \kappa^{\varepsilon,\delta,trans}(y,x,w,v,{ \eta,\xi},t)\,dq^1(y,w,\eta,t)
    \,dy'\,dw'\,d\eta'\,\,dx\,dv\,d\xi.
\end{align*}
{ For this $dq^1$ contribution to $I_{1,2}$, we use}
\begin{equation*}
    \partial_\eta \kappa^{\varepsilon,\delta,trans}=-\partial_{\xi}\kappa^{\varepsilon,\delta,trans}-\partial_\eta C_t^{\eta}\cdot\nabla_{y}\kappa^{\varepsilon,\delta,trans}-\partial_{\eta}c_t^{\eta}\cdot\nabla_{w}\kappa^{\varepsilon,\delta,trans},
\end{equation*}
{
We define
\begin{align*}
 I_t^{1,2,com}:=&-2\int_{\mathbb R^{6d+3}}
 \psi(x,v,\xi)\chi^2(y',w',\eta',t)
 \kappa^{\varepsilon,\delta,trans}(y',x,w',v,\eta',\xi,t)\\
 &\Big[\partial_\eta C_t^\eta\cdot\nabla_y
 \kappa^{\varepsilon,\delta,trans}(y,x,w,v,\eta,\xi,t)\\
 &+\partial_\eta c_t^\eta\cdot\nabla_w
 \kappa^{\varepsilon,\delta,trans}(y,x,w,v,\eta,\xi,t)\Big]
 \,dq^1(y,w,\eta,t)\,dy'\,dw'\,d\eta'\,dx\,dv\,d\xi.
\end{align*}
Integrating the $-\partial_\xi\kappa^{\varepsilon,\delta,trans}$ term by parts in $\xi$ gives
}
\begin{align*}
    &2\int_{\mathbb{R}^{6d+3}} \psi(x,v,\xi) \chi^2(y',w',\eta',t)\kappa^{\varepsilon,\delta,trans}(y',x, w',v,\eta',\xi,t)\\
    &\quad \partial_\eta \kappa^{\varepsilon,\delta,trans}(y,x,w,v,{ \eta,\xi},t)\,dq^1(y,w,\eta,t)
    \,dy'\,dw'\,d\eta'\,\,dx\,dv\,d\xi\\
    &=2\int_{\mathbb{R}^{6d+3}}  \chi^2(y',w',\eta',t)\partial_\xi\left[\psi(x,v,\xi)\kappa^{\varepsilon,\delta,trans}(y',x, w',v,\eta',\xi,t)\right]\\
    &\quad \kappa^{\varepsilon,\delta,trans}(y,x,w,v,{ \eta,\xi},t)\,dq^1(y,w,\eta,t)
    \,dy'\,dw'\,d\eta'\,\,dx\,dv\,d\xi+I_t^{1,2,com}\\
    &{=2\int_{\mathbb R^{6d+3}}
    \chi^2(y',w',\eta',t)\partial_\xi\psi(x,v,\xi)
    \kappa^{\varepsilon,\delta,trans}(y',x,w',v,\eta',\xi,t)}\\
    &\quad {\kappa^{\varepsilon,\delta,trans}(y,x,w,v,\eta,\xi,t)
    \,dq^1(y,w,\eta,t)\,dy'\,dw'\,d\eta'\,dx\,dv\,d\xi}\\
    &\quad {+2\int_{\mathbb R^{6d+3}}
    \psi(x,v,\xi)\chi^2(y',w',\eta',t)
    \partial_\xi\kappa^{\varepsilon,\delta,trans}(y',x,w',v,\eta',\xi,t)}\\
    &\quad {\kappa^{\varepsilon,\delta,trans}(y,x,w,v,\eta,\xi,t)
    \,dq^1(y,w,\eta,t)\,dy'\,dw'\,d\eta'\,dx\,dv\,d\xi
    +I_t^{1,2,com}}\\
    &{ =:I_t^{1,2,loc}+I_t^{1,2,\kappa}+I_t^{1,2,com}}.
\end{align*}
{
For the second term $I_t^{1,2,\kappa}$, the chain rule gives
\begin{equation*}
 \partial_\xi\kappa^{\varepsilon,\delta,trans}
 =-\partial_{\eta'}\kappa^{\varepsilon,\delta,trans}-\partial_{\eta'}C_t^{\eta'}\cdot\nabla_{y'}\kappa^{\varepsilon,\delta,trans} -\partial_{\eta'}c_t^{\eta'}\cdot\nabla_{w'}\kappa^{\varepsilon,\delta,trans}.
\end{equation*}
We denote the resulting commutator contribution by
\begin{align*}
 \widetilde I_t^{1,2,com}:={}&-2\int_{\mathbb R^{6d+3}}
 \psi(x,v,\xi)\chi^2(y',w',\eta',t)
 \kappa^{\varepsilon,\delta,trans}(y,x,w,v,\eta,\xi,t)\\
 &\quad\times\Big[\partial_{\eta'}C_t^{\eta'}\cdot\nabla_{y'}
 \kappa^{\varepsilon,\delta,trans}(y',x,w',v,\eta',\xi,t)\\
 &\qquad+\partial_{\eta'}c_t^{\eta'}\cdot\nabla_{w'}
 \kappa^{\varepsilon,\delta,trans}(y',x,w',v,\eta',\xi,t)\Big]\\
 &\quad\times dq^1(y,w,\eta,t)\,dy'\,dw'\,d\eta'\,dx\,dv\,d\xi.
\end{align*}
Substituting this identity and integrating by parts in $\eta'$, we use
\eqref{eq: distributional equalities for the kinetic function} to see that
}

\begin{align*}
    { I_t^{1,2,\kappa}}&{ =}-2\int_{\mathbb{R}^{6d+3}} \psi(x,v,\xi) \chi^2(y',w',\eta',t)\partial_{\eta'}\kappa^{\varepsilon,\delta,trans}(y',x, w',v,\eta',\xi,t)\\
    &\quad \kappa^{\varepsilon,\delta}(y-C_t^\eta,x,w-c_t^\eta,v,\xi,\eta,t)\,dq^1(y,w,\eta,t)
    \,dy'\,dw'\,d\eta'\,\,dx\,dv\,d\xi
    { +\widetilde I_t^{1,2,com}}\\
    &=2\int_{\mathbb{R}^{6d+2}} \psi(x,v,\xi) \kappa^{\varepsilon,\delta,trans}(y',x, w',v,0,\xi,t)\\
    &\quad \kappa^{\varepsilon,\delta}(y-C_t^\eta,x,w-c_t^\eta,v,\xi,\eta,t)\,dq^1(y,w,\eta,t)
    \,dy'\,dw'\,\,dx\,dv\,d\xi\\
    &\quad -2\int_{\mathbb{R}^{6d+3}} \psi(x,v,\xi) \delta_{\eta'=f^2}\kappa^{\varepsilon,\delta,trans}(y',x, w',v,\eta',\xi,t)\\
    &\quad \kappa^{\varepsilon,\delta}(y-C_t^\eta,x,w-c_t^\eta,v,\xi,\eta,t)\,dq^1(y,w,\eta,t)
    \,dy'\,dw'\,d\eta'\,\,dx\,dv\,d\xi
    { +\widetilde I_t^{1,2,com}}.
\end{align*}
{ This computes the $dq^1$ contribution to $I_{1,2}(t)$.
The calculation of $I_{2,1}(t)$ is identical after interchanging the two
solutions and the integration variables $(y,w,\eta)$ and $(y',w',\eta')$.
The commutator contributions $I_t^{1,2,com}$ and $\widetilde I_t^{1,2,com}$,
together with their counterparts from $I_{2,1}$, form $I_t^{err,com}$ below.}
We write
\begin{equation*}
    \kappa^{\varepsilon,\delta,trans}_1:=\kappa^{\varepsilon,\delta,trans}(y,x, w,v,\eta,\xi,t), \quad \kappa^{\varepsilon,\delta,trans}_2:=\kappa^{\varepsilon,\delta,trans}(y',x, w',v,\eta',\xi,t),
\end{equation*}
omitting the seven variables.
{ Combining $I_{1,2}(t)$ and $I_{2,1}(t)$ gives the decomposition}
\begin{equation*}
    I_{1,2}(t)+I_{2,1}(t)
    = I_t^{hyp}+ I_t^{par}+I_t^{err,loc}+I_t^{err,com},
\end{equation*}
with hyperbolic term
\begin{multline}
    I_t^{hyp}:= 2\int_{\mathbb{R}^{6d+2}} \psi(x,v,\xi) \kappa^{\varepsilon,\delta,trans}(y',x, w',v,0,\xi,t)     \kappa^{\varepsilon,\delta,trans}_1\,dq^1(y,w,\eta,t)
    \,dy'\,dw'\,\,dx\,dv\,d\xi\\
    { +}2\int_{\mathbb{R}^{6d+2}} \psi(x,v,\xi) \kappa^{\varepsilon,\delta,trans}(y,x, w,v,0,\xi,t)     \kappa^{\varepsilon,\delta,trans}_2\,dq^2(y',w',\eta',t)
    \,dy\,dw\,\,dx\,dv\,d\xi,
\end{multline}
parabolic term
\begin{multline}\label{eq: parabolic term in rigorous proof}
    I_t^{par}:= -2\int_{\mathbb{R}^{6d+3}} \psi(x,v,\xi) \delta_{\eta'=f^2}\kappa^{\varepsilon,\delta,trans}_2\kappa^{\varepsilon,\delta,trans}_1\,dq^1(y,w,\eta,t)
    \,dy'\,dw'\,d\eta'\,\,dx\,dv\,d\xi\\
    -2\int_{\mathbb{R}^{6d+3}} \psi(x,v,\xi) \delta_{\eta=f^1}\kappa^{\varepsilon,\delta,trans}_2\kappa^{\varepsilon,\delta,trans}_1\,dq^2(y',w',\eta',t)
    \,dy\,dw\,d\eta\,\,dx\,dv\,d\xi\\
    -2\int_{\mathbb{R}^{6d+3}} \psi(x,v,\xi) \chi^2(y',w',\eta',t)\kappa^{\varepsilon,\delta, trans}_2\\
    \left(\partial_t\kappa^{\varepsilon,\delta}+\Delta_w \kappa^{\varepsilon,\delta}+{ w}\cdot\nabla_y\kappa^{\varepsilon,\delta}\right)(y-C_t^\eta,x,w-c_t^\eta,v,\xi,\eta,t)\chi^1(y,w,\eta,t)
    \,dy\,dy' \,dw\,dw' \, d\eta\,d\eta'\,\,dx\,dv\,d\xi\\
    -2\int_{\mathbb{R}^{6d+3}} \psi(x,v,\xi) \chi^1(y,w,\eta,t)\kappa^{\varepsilon,\delta, trans}_1\\
    \left(\partial_t\kappa^{\varepsilon,\delta}+\Delta_{w'} \kappa^{\varepsilon,\delta}+{ w'}\cdot\nabla_{y'}\kappa^{\varepsilon,\delta}\right)(y'-C_t^{\eta'},x,w'-c_t^{\eta'},v,\xi,\eta',t)\chi^2(y',w',\eta',t)
    \\
    \,dy\,dy' \,dw\,dw' \, d\eta\,d\eta'\,\,dx\,dv\,d\xi,
\end{multline}
the commutator error
\begin{multline}\label{eq: error commutator}
    I_t^{err,com}=-2\int_{\mathbb{R}^{6d+3}} \psi(x,v,\xi) \chi^2(y',w',\eta',t)\kappa^{\varepsilon,\delta,trans}_2\\
    \left[\partial_\eta C_t^{\eta}\cdot\nabla_{y}\kappa^{\varepsilon,\delta,trans}_1+\partial_{\eta}c_t^{\eta}\cdot\nabla_{w}\kappa^{\varepsilon,\delta,trans}_1\right]\,dq^1(y,w,\eta,t)
    \,dy'\,dw'\,d\eta'\,\,dx\,dv\,d\xi\\
    -2\int_{\mathbb{R}^{6d+3}} \psi(x,v,\xi) \chi^1(y,w,\eta,t)\kappa^{\varepsilon,\delta,trans}_1\\
    \left[\partial_{\eta'} C_t^{\eta'}\cdot\nabla_{y'}\kappa^{\varepsilon,\delta,trans}_2+\partial_{\eta'}c_t^{\eta'}\cdot\nabla_{w'}\kappa^{\varepsilon,\delta,trans}_2\right]\,dq^2(y',w',\eta',t)
    \,dy\,dw\,d\eta\,\,dx\,dv\,d\xi\\
    -2\int_{\mathbb{R}^{6d+3}}  \psi(x,v,\xi)\chi^2(y',w',\eta',t)\left[\partial_{\eta'}C_t^{\eta'}\cdot\nabla_{y'}\kappa^{\varepsilon,\delta,trans}_2+\partial_{\eta'}c_t^{\eta'}\cdot\nabla_{w'}\kappa^{\varepsilon,\delta,trans}_2\right]\\
     \kappa^{\varepsilon,\delta,trans}_1\,dq^1(y,w,\eta,t)
    \,dy'\,dw'\,d\eta'\,\,dx\,dv\,d\xi\\
    -2\int_{\mathbb{R}^{6d+3}}  \psi(x,v,\xi)\chi^1(y,w,\eta,t)\left[{ \partial_{\eta}}C_t^{\eta}\cdot\nabla_{y}\kappa^{\varepsilon,\delta,trans}_1+\partial_{\eta}c_t^{\eta}\cdot\nabla_{w}\kappa^{\varepsilon,\delta,trans}_1\right]\\
     \kappa^{\varepsilon,\delta,trans}_2\,dq^2(y',w',\eta',t)
    \,dy\,dw\,d\eta\,\,dx\,dv\,d\xi,
\end{multline}
and finally, the local error
\begin{multline}\label{eq: local error term}
    I_t^{err,loc}=2\int_{\mathbb{R}^{6d+3}}  \chi^2(y',w',\eta',t)\partial_\xi\psi(x,v,\xi)\kappa^{\varepsilon,\delta,trans}_1\kappa^{\varepsilon,\delta,trans}_2\,dq^1(y,w,\eta,t)\,dy'\,dw'\,d\eta'\,\,dx\,dv\,d\xi\\
    +2\int_{\mathbb{R}^{6d+3}}  \chi^1(y,w,\eta,t)\partial_\xi\psi(x,v,\xi)\kappa^{\varepsilon,\delta,trans}_2\kappa^{\varepsilon,\delta,trans}_1\,dq^2(y',w',\eta',t)\,dy\,dw\,d\eta\,\,dx\,dv\,d\xi.
\end{multline}

\textbf{Hyperbolic terms}
The two hyperbolic terms are treated in the same way, so we give the calculation for the first.
Using $\partial_{\eta'}\sgn(\eta')=2\delta_{\eta'=0}$ and the chain rule, we obtain
\begin{multline}\label{eq: first hyperbolic term rigorous computation}
     2\int_{\mathbb{R}^{6d+2}} \psi(x,v,\xi) \kappa^{\varepsilon,\delta,trans}(y',x, w',v,0,\xi,t)     \kappa^{\varepsilon,\delta,trans}_1\,dq^1(y,w,\eta,t)
    \,dy'\,dw'\,\,dx\,dv\,d\xi\\
    =\int_{\mathbb{R}^{6d+3}} \psi(x,v,\xi) \partial_{\eta'}\sgn(\eta')\kappa^{\varepsilon,\delta,trans}_2     \kappa^{\varepsilon,\delta,trans}_1\,dq^1(y,w,\eta,t)
    \,dy'\,d\eta'\,dw'\,\,dx\,dv\,d\xi\\
    =-\int_{\mathbb{R}^{6d+3}} \psi(x,v,\xi) \sgn(\eta')\partial_{\eta'}\kappa^{\varepsilon,\delta,trans}_2     \kappa^{\varepsilon,\delta,trans}_1\,dq^1(y,w,\eta,t)
    \,dy'\,d\eta'\,dw'\,\,dx\,dv\,d\xi\\
    =\int_{\mathbb{R}^{6d+3}} \psi(x,v,\xi) \sgn(\eta')\partial_{\xi}\kappa^{\varepsilon,\delta,trans}_2     \kappa^{\varepsilon,\delta,trans}_1\,dq^1(y,w,\eta,t)
    \,dy'\,d\eta'\,dw'\,\,dx\,dv\,d\xi+ \tilde{I}_t^{hyp,com,1}\\
    =-\int_{\mathbb{R}^{6d+3}}  \sgn(\eta')\kappa^{\varepsilon,\delta,trans}_2 \partial_{\xi}\left[\psi(x,v,\xi)    \kappa^{\varepsilon,\delta,trans}_1\right]\,dq^1(y,w,\eta,t)
    \,dy'\,d\eta'\,dw'\,\,dx\,dv\,d\xi+ \tilde{I}_t^{hyp,com,1}\\
     =-\int_{\mathbb{R}^{6d+3}}  \psi(x,v,\xi) \sgn(\eta')\kappa^{\varepsilon,\delta,trans}_2 \partial_{\xi}   \kappa^{\varepsilon,\delta,trans}_1\,dq^1(y,w,\eta,t)\,dy'\,d\eta'\,dw'\,\,dx\,dv\,d\xi+ \tilde{I}_t^{hyp,com,1}+ I_t^{hyp,loc,1}\\
     =\int_{\mathbb{R}^{6d+3}}  \psi(x,v,\xi) \sgn(\eta')\kappa^{\varepsilon,\delta,trans}_2 \partial_{\eta}   \kappa^{\varepsilon,\delta,trans}_1\,dq^1(y,w,\eta,t) \,dy'\,d\eta'\,dw'\,\,dx\,dv\,d\xi+ I_t^{hyp,com,1}+ I_t^{hyp,loc,1},
\end{multline}
where $\tilde{I}_t^{hyp,com,1}$ is the intermediate error term given by the first integral in $I_t^{hyp,com,1}$ below.  The full hyperbolic commutator is
\begin{align}
 I_t^{hyp,com,1}
 ={}&\int_{\mathbb R^{6d+3}}\psi(x,v,\xi)\sgn(\eta')
 \left[\partial_{\eta'}C_t^{\eta'}\cdot\nabla_{y'}\kappa^{\varepsilon,\delta,trans}_2
 +\partial_{\eta'}c_t^{\eta'}\cdot\nabla_{w'}\kappa^{\varepsilon,\delta,trans}_2\right]
 \kappa^{\varepsilon,\delta,trans}_1\nonumber\\
 &\quad\times dq^1(y,w,\eta,t)\,dy'\,d\eta'\,dw'\,dx\,dv\,d\xi\nonumber\\
 &+\int_{\mathbb R^{6d+3}}\psi(x,v,\xi)\sgn(\eta')
 \kappa^{\varepsilon,\delta,trans}_2
 \left[\partial_\eta C_t^\eta\cdot\nabla_y\kappa^{\varepsilon,\delta,trans}_1
 +\partial_\eta c_t^\eta\cdot\nabla_w\kappa^{\varepsilon,\delta,trans}_1\right]\nonumber\\
 &\quad\times dq^1(y,w,\eta,t)\,dy'\,d\eta'\,dw'\,dx\,dv\,d\xi,
 \label{eq: hyperbolic commutator 1}
\end{align}
and the local hyperbolic error is 
\begin{equation}\label{eq: local hyperbolic term q1}
    I_t^{hyp,loc,1}:=-\int_{\mathbb{R}^{6d+3}}  \partial_\xi\psi(x,v,\xi) \sgn(\eta')\kappa^{\varepsilon,\delta,trans}_2    \kappa^{\varepsilon,\delta,trans}_1\,dq^1(y,w,\eta,t)
    \,dy'\,d\eta'\,dw'\,\,dx\,dv\,d\xi.
\end{equation}

The remaining term in the final line of \eqref{eq: first hyperbolic term rigorous computation} can be separated as
\begin{equation}\label{eq: hyperbolic term with two brackets}
    \int_{\mathbb{R}^{2d+1}}  \psi(x,v,\xi) \left(\int_{\mathbb{R}^{2d+1}}\sgn(\eta')\kappa^{\varepsilon,\delta,trans}_2\,dy'\,dw'\,d\eta'\right) \left(\int_{\mathbb{R}^{2d+1}}\partial_{\eta}   \kappa^{\varepsilon,\delta,trans}_1\,dq^1(y,w,\eta,t)\right)
    \,\,dx\,dv\,d\xi.
\end{equation}

The first bracket is the convolution
\begin{equation}\label{eq: sign convolution normalization}
    \int_{\mathbb{R}^{2d+1}}\sgn(\eta')\kappa^{\varepsilon,\delta,trans}_2\,dy'\,dw'\,d\eta'=(\sgn\ast_{\eta'}\kappa^{\varepsilon,\delta,trans}_2)(\xi),
\end{equation}
Integrating first in $(y',w')$ reduces this expression to $(\sgn*\kappa_1^\delta)(\xi)$, since the spatial mollifier has unit mass.
The second bracket forms part of the kinetic equation \eqref{eq:pathwise-kinetic-weak-definition}, which, in differential form, reads
\begin{multline*}
\int_{\mathbb R^{2d+1}} 
    \partial_\eta\kappa^{\varepsilon,\delta,trans}_1\,dq^1(y,w,\eta,t)
   =- { \partial_t}\int_{\mathbb R^{2d+1}}\chi^1(y,w,\eta,t)\kappa^{\varepsilon,\delta,trans}_1\,dy\,dw\,d\eta\\
    +\int_{\mathbb R^{2d+1}}
    \chi^1(y,w,\eta,t) \left(\partial_t\kappa^{\varepsilon,\delta}_1+\Delta_w\kappa^{\varepsilon,\delta}_1+{ w}\cdot\nabla_y\kappa^{\varepsilon,\delta}_1\right)
    (y-C_t^\eta,w-c_t^\eta,\eta,t)\,dy\,dw\,d\eta.
\end{multline*}
Substituting into \eqref{eq: hyperbolic term with two brackets}, we obtain
\begin{multline}
    \int_{\mathbb{R}^{2d+1}}  \psi(x,v,\xi) \left(\int_{\mathbb{R}^{2d+1}}\sgn(\eta')\kappa^{\varepsilon,\delta,trans}_2\,dy'\,dw'\,d\eta'\right) \left(\int_{\mathbb{R}^{2d+1}}\partial_{\eta}   \kappa^{\varepsilon,\delta,trans}_1\,dq^1(y,w,\eta,t)\right)
    \,\,dx\,dv\,d\xi\\
    =  \int_{\mathbb{R}^{2d+1}}  \psi(x,v,\xi) (\sgn\ast_{\eta'}\kappa^{\varepsilon,\delta,trans}_2)\Bigg[-{ \partial_t}(\chi^1\ast_{y,w,\eta}\kappa^{\varepsilon,\delta,trans}_1)\\
    +\int_{\mathbb R^{2d+1}}
    \chi^1(y,w,\eta,t) \left(\partial_t\kappa^{\varepsilon,\delta}_1+\Delta_w\kappa^{\varepsilon,\delta}_1+{ w}\cdot\nabla_y\kappa^{\varepsilon,\delta}_1\right)
    (y-C_t^\eta,w-c_t^\eta,\eta,t)\,dy\,dw\,d\eta\Bigg]
    \,\,dx\,dv\,d\xi\\
    =:-\int_{\mathbb{R}^{2d+1}}  \psi(x,v,\xi) (\sgn\ast_{\eta'}\kappa^{\varepsilon,\delta,trans}_2){ \partial_t}(\chi^1\ast_{y,w,\eta} \kappa^{\varepsilon,\delta,trans}_1)\,dx\,dv\,d\xi + I_t^{hyp,err,1},
\end{multline}
where $I_t^{hyp,err,1}$ denotes the term in the penultimate line,
\begin{multline}\label{eq: hyperbolic error term 1}
    I_t^{hyp,err,1}= \int_{\mathbb{R}^{4d+2}}  \psi(x,v,\xi) (\sgn\ast_{\eta'}\kappa^{\varepsilon,\delta,trans}_2)(\xi)
    \chi^1(y,w,\eta,t) \\
    \left(\partial_t\kappa^{\varepsilon,\delta}_1+\Delta_w\kappa^{\varepsilon,\delta}_1+{ w}\cdot\nabla_y\kappa^{\varepsilon,\delta}_1\right)
    (y-C_t^\eta,w-c_t^\eta,\eta,t)\,dy\,dw\,d\eta\,\,dx\,dv\,d\xi.
\end{multline}

Combining these identities, we have that
\begin{multline*}
    I_t^{hyp}= -\int_{\mathbb{R}^{2d+1}}  \psi(x,v,\xi) (\sgn\ast_{\eta'}\kappa^{\varepsilon,\delta,trans}_2){ \partial_t}(\chi^1\ast_{y,w,\eta} \kappa^{\varepsilon,\delta,trans}_1)\,dx\,dv\,d\xi \\
    -\int_{\mathbb{R}^{2d+1}}  \psi(x,v,\xi) (\sgn\ast_{\eta}\kappa^{\varepsilon,\delta,trans}_1){ \partial_t}(\chi^2\ast_{y',w',\eta'} \kappa^{\varepsilon,\delta,trans}_2)\,dx\,dv\,d\xi 
    +I_t^{hyp,com}+ I_t^{hyp,loc}+ I_t^{hyp,err},
\end{multline*}
where we defined
\begin{equation*}
    (I_t^{hyp,com}, I_t^{hyp,loc}, I_t^{hyp,err})=(I_t^{hyp,com,1}+I_t^{hyp,com,2}, I_t^{hyp,loc,1}+I_t^{hyp,loc,2}, I_t^{hyp,err,1}+I_t^{hyp,err,2}),
\end{equation*}
and where $I_t^{hyp,com,2},I_t^{hyp,loc,2}$ and $I_t^{hyp,err,2}$ are analogous to $I_t^{hyp,com,1},I_t^{hyp,loc,1}$ and $I_t^{hyp,err,1}$ with the roles of the two solutions $f^1$ and $f^2$ (and related functions) interchanged.
As in the formal proof, the first two terms cancel with the first-order terms in the expansion of $G_{\varepsilon,\psi,\delta}$ in \eqref{eq: G epsilon psi delta}.

\textbf{Parabolic terms}
As in the formal proof, we first treat the term with $\Delta_w\kappa^{\varepsilon,\delta}$.
Using integration by parts and $\nabla_w\chi^i=\delta_{\eta=f^i}\nabla_wf^i$, we have

\begin{align*}
    &-2\int_{\mathbb{R}^{6d+3}} \psi(x,v,\xi) \chi^2(y',w',\eta',t)\kappa^{\varepsilon,\delta, trans}_2 \Delta_w \kappa^{\varepsilon,\delta}(y-C_t^\eta,x,w-c_t^\eta,v,\xi,\eta,t)\chi^1(y,w,\eta,t)\\
    &\qquad \,dy\,dy' \,dw\,dw' \, d\eta\,d\eta'\,\,dx\,dv\,d\xi\\
    &=2\int_{\mathbb{R}^{6d+3}} \psi(x,v,\xi) \chi^2(y',w',\eta',t)\kappa^{\varepsilon,\delta, trans}_2 \nabla_w \kappa^{\varepsilon,\delta}(y-C_t^\eta,x,w-c_t^\eta,v,\xi,\eta,t)\cdot\delta_{\eta=f^1}\nabla_w f^1\\
    &\qquad \,dy\,dy' \,dw\,dw' \, d\eta\,d\eta'\,\,dx\,dv\,d\xi.
\end{align*}
For $\nabla_w\kappa^{\varepsilon,\delta}$, the kernel depends on $w$ and $v$ through $w-c_t^\eta-v$.  Hence we have $\nabla_w\kappa^{\varepsilon,\delta}=-\nabla_v\kappa^{\varepsilon,\delta}$, and another integration by parts gives
\begin{align*}
    &2\int_{\mathbb{R}^{6d+3}} \psi(x,v,\xi) \chi^2(y',w',\eta',t)\kappa^{\varepsilon,\delta, trans}_2 \nabla_w \kappa^{\varepsilon,\delta}(y-C_t^\eta,x,w-c_t^\eta,v,\xi,\eta,t)\cdot\delta_{\eta=f^1}\nabla_w f^1\\
    &\qquad \,dy\,dy' \,dw\,dw' \, d\eta\,d\eta'\,\,dx\,dv\,d\xi\\
    &=-2\int_{\mathbb{R}^{6d+3}} \psi(x,v,\xi) \chi^2(y',w',\eta',t)\kappa^{\varepsilon,\delta, trans}_2 \nabla_v \kappa^{\varepsilon,\delta}(y-C_t^\eta,x,w-c_t^\eta,v,\xi,\eta,t)\cdot\delta_{\eta=f^1}\nabla_w f^1\\
    &\qquad \,dy\,dy' \,dw\,dw' \, d\eta\,d\eta'\,\,dx\,dv\,d\xi\\
    &=2\int_{\mathbb{R}^{6d+3}} \chi^2(y',w',\eta',t) \kappa^{\varepsilon,\delta,trans}_1\nabla_v\left[ \psi(x,v,\xi)\kappa^{\varepsilon,\delta, trans}_2 \right]\cdot\delta_{\eta=f^1}\nabla_w f^1\\
    &\qquad \,dy\,dy' \,dw\,dw' \, d\eta\,d\eta'\,\,dx\,dv\,d\xi\\
    &= 2\int_{\mathbb{R}^{6d+3}} \psi(x,v,\xi)\chi^2(y',w',\eta',t) \kappa^{\varepsilon,\delta,trans}_1\nabla_v\kappa^{\varepsilon,\delta, trans}_2 \cdot\delta_{\eta=f^1}\nabla_w f^1\\
    &\qquad \,dy\,dy' \,dw\,dw' \, d\eta\,d\eta'\,\,dx\,dv\,d\xi+I_t^{par,loc,1},
\end{align*}
where we defined the local parabolic error $I_t^{par,loc,1}$ by
\begin{align*}
    I_t^{par,loc,1} &:= 2\int_{\mathbb{R}^{6d+3}} \chi^2(y',w',\eta',t) \kappa^{\varepsilon,\delta,trans}_1 \kappa^{\varepsilon,\delta, trans}_2\nabla_v \psi(x,v,\xi)\cdot\delta_{\eta=f^1}\nabla_w f^1\\
    &\qquad \,dy\,dy' \,dw\,dw' \, d\eta\,d\eta'\,\,dx\,dv\,d\xi.
\end{align*}
For the remaining term, we use the kernel identity, integration by parts, and $\nabla_{w'}\chi^i=\delta_{\eta'=f^i}\nabla_{w'}f^i$ to see that
\begin{align*}
    &2\int_{\mathbb{R}^{6d+3}} \psi(x,v,\xi)\chi^2(y',w',\eta',t)\kappa^{\varepsilon,\delta,trans}_1\nabla_v\kappa^{\varepsilon,\delta, trans}_2 \cdot\delta_{\eta=f^1}\nabla_w f^1\\
    &\qquad \,dy\,dy' \,dw\,dw' \, d\eta\,d\eta'\,\,dx\,dv\,d\xi\\
    &=-2\int_{\mathbb{R}^{6d+3}} \psi(x,v,\xi)\chi^2(y',w',\eta',t) \kappa^{\varepsilon,\delta,trans}_1\nabla_{w'}\kappa^{\varepsilon,\delta, trans}_2 \cdot\delta_{\eta=f^1}\nabla_w f^1\\
    &\qquad \,dy\,dy' \,dw\,dw' \, d\eta\,d\eta'\,\,dx\,dv\,d\xi\\
    &=2\int_{\mathbb{R}^{6d+3}} \psi(x,v,\xi)     \kappa^{\varepsilon,\delta,trans}_1\kappa^{\varepsilon,\delta, trans}_2 \delta_{\eta=f^1}\delta_{\eta'=f^2}\nabla_w f^1\cdot{ \nabla_{w'}} f^2\\
    &\qquad \,dy\,dy' \,dw\,dw' \, d\eta\,d\eta'\,\,dx\,dv\,d\xi.
\end{align*}
{
On the canonical parabolic part
$\delta_{\eta=f^1}|\nabla_wf^1|^2\,dy\,dw\,d\eta\,dt$,
we use Young's inequality to absorb the diffusion cross term.
For the remaining nonnegative part of $q^1$, the nonnegativity of
$\delta_{\eta'=f^2}$ and the kernels gives a nonpositive contribution.
The same argument applies to $q^2$.
}
Returning to \eqref{eq: parabolic term in rigorous proof}, we use \eqref{eq: distributional identity for kinetic measure} as in the formal proof to obtain
\begin{align}
    I_t^{par} &\leq I_t^{par,loc,1}+ I_t^{par,loc,2}\nonumber\\
    &\quad -2\int_{\mathbb{R}^{6d+3}} \psi(x,v,\xi) \chi^2(y',w',\eta',t)\kappa^{\varepsilon,\delta, trans}_2 \left(\partial_t\kappa^{\varepsilon,\delta}+{ w}\cdot\nabla_y\kappa^{\varepsilon,\delta}\right)\nonumber\\
    &\qquad (y-C_t^\eta,x,w-c_t^\eta,v,\xi,\eta,t)\chi^1(y,w,\eta,t)\,dy\,dy' \,dw\,dw' \, d\eta\,d\eta'\,\,dx\,dv\,d\xi\nonumber\\
    &\quad -2\int_{\mathbb{R}^{6d+3}} \psi(x,v,\xi) \chi^1(y,w,\eta,t)\kappa^{\varepsilon,\delta, trans}_1 \left(\partial_t\kappa^{\varepsilon,\delta}+{ w'}\cdot\nabla_{y'}\kappa^{\varepsilon,\delta}\right)\nonumber\\
    &\qquad (y'-C_t^{\eta'},x,w'-c_t^{\eta'},v,\xi,\eta',t)\chi^2(y',w',\eta',t)\,dy\,dy' \,dw\,dw' \, d\eta\,d\eta'\,\,dx\,dv\,d\xi\nonumber\\
    &=: I_t^{par,loc}+ I_t^{par,err},
    \label{eq: definition of parabolic error}
\end{align}
where $I_t^{par,loc}=I_t^{par,loc,1}+ I_t^{par,loc,2}$.  The term $I_t^{par,loc,2}$ is defined as $I_t^{par,loc,1}$ with $f^1$ and $f^2$ interchanged, and $I_t^{par,err}$ collects the other two integrals in the first inequality.

\textbf{Conclusion}
Combining the preceding estimates, we obtain
\begin{multline*}
    -2{ \partial_t}\int_{\mathbb{R}}\int_{\mathbb{R}^{2d}} \psi(x,v,\xi)\left(\chi^1\ast\kappa^{\varepsilon,\delta, trans}\right)(x,v,\xi,t)\left(\chi^2\ast\kappa^{\varepsilon,\delta, trans}\right)(x,v,\xi,t) \,dx\,dv\,d\xi\\
    \leq  -\int_{\mathbb{R}^{2d+1}}  \psi(x,v,\xi) (\sgn\ast_{\eta'}\kappa^{\varepsilon,\delta,trans}_2){ \partial_t}(\chi^1\ast_{y,w,\eta} \kappa^{\varepsilon,\delta,trans}_1)\,dx\,dv\,d\xi \\
    -\int_{\mathbb{R}^{2d+1}}  \psi(x,v,\xi) (\sgn\ast_{\eta}\kappa^{\varepsilon,\delta,trans}_1){ \partial_t}(\chi^2\ast_{y',w',\eta'} \kappa^{\varepsilon,\delta,trans}_2)\,dx\,dv\,d\xi \\
   +I_t^{err,loc}+I_t^{err,com}+I_t^{hyp,com}+ I_t^{hyp,loc}+ I_t^{hyp,err}+I_t^{par,loc}+ I_t^{par,err}.
\end{multline*}

Taking the cancellation of the first two integrals with the first-order terms in \eqref{eq: G epsilon psi delta} into account, we obtain
\begin{equation*}
     { \partial_t}G_{\varepsilon,\psi,\delta}\leq I_t^{err,loc}+I_t^{err,com}+I_t^{hyp,com}+ I_t^{hyp,loc}+ I_t^{hyp,err}+I_t^{par,loc}+ I_t^{par,err}.
\end{equation*}
Let $\psi_R,\,R\geq1$ be the cutoffs tending to one as $R\to\infty$, defined below in \eqref{eq: definition of rescaled cutoff function psi R}.

{
We use $\psi=\psi_R$ in all the terms below.
We first separate the coefficient-difference terms from the localisation
terms in the two commutators.
After grouping the terms involving $q^1$ and those involving $q^2$ separately, the error commutator \eqref{eq: error commutator} reads
\begin{align*}
    &I_t^{err,com}=-2\int_{\mathbb{R}^{6d+3}} \psi(x,v,\xi) \chi^2(y',w',\eta',t)\bigg(\kappa^{\varepsilon,\delta,trans}_2
    \left[\partial_\eta C_t^{\eta}\cdot\nabla_{y}\kappa^{\varepsilon,\delta,trans}_1+\partial_{\eta}c_t^{\eta}\cdot\nabla_{w}\kappa^{\varepsilon,\delta,trans}_1\right]\\
    &+\kappa^{\varepsilon,\delta,trans}_1
    \left[\partial_{\eta'}C_t^{\eta'}\cdot\nabla_{y'}\kappa^{\varepsilon,\delta,trans}_2+\partial_{\eta'}c_t^{\eta'}\cdot\nabla_{w'}\kappa^{\varepsilon,\delta,trans}_2\right]\bigg)
    \,dq^1(y,w,\eta,t)\,dy'\,dw'\,d\eta'\,\,dx\,dv\,d\xi\\
    &-2\int_{\mathbb{R}^{6d+3}} \psi(x,v,\xi) \chi^1(y,w,\eta,t)\bigg(\kappa^{\varepsilon,\delta,trans}_2
    \left[\partial_\eta C_t^{\eta}\cdot\nabla_{y}\kappa^{\varepsilon,\delta,trans}_1+\partial_{\eta}c_t^{\eta}\cdot\nabla_{w}\kappa^{\varepsilon,\delta,trans}_1\right]\\
    &+\kappa^{\varepsilon,\delta,trans}_1
    \left[\partial_{\eta'}C_t^{\eta'}\cdot\nabla_{y'}\kappa^{\varepsilon,\delta,trans}_2+\partial_{\eta'}c_t^{\eta'}\cdot\nabla_{w'}\kappa^{\varepsilon,\delta,trans}_2\right]\bigg)
    \,dq^2(y',w',\eta',t)\,dy\,dw\,d\eta\,\,dx\,dv\,d\xi\\
    &=:I_t^{com,err, q^1}+I_t^{com,err, q^2}.
\end{align*}
Both contributions have the same structure, so we decompose $I_t^{com,err, q^1}$. 
It follows from the definition of $\kappa^{\varepsilon,\delta,trans}_1$ that $\nabla_y\kappa^{\varepsilon,\delta,trans}_1=-\nabla_x\kappa^{\varepsilon,\delta,trans}_1 $ and $\nabla_w\kappa^{\varepsilon,\delta,trans}_1=-\nabla_v\kappa^{\varepsilon,\delta,trans}_1$.
The same identities hold for $\kappa^{\varepsilon,\delta,trans}_2$.
Using these identities to write the gradients in the same variables, we have
\begin{multline*}
    I_t^{com,err, q^1}=2\int_{\mathbb{R}^{6d+3}} \psi(x,v,\xi) \chi^2(y',w',\eta',t)\bigg(\kappa^{\varepsilon,\delta,trans}_2
    \left[\partial_\eta C_t^{\eta}\cdot\nabla_{x}\kappa^{\varepsilon,\delta,trans}_1+\partial_{\eta}c_t^{\eta}\cdot\nabla_{v}\kappa^{\varepsilon,\delta,trans}_1\right]\\
    +\kappa^{\varepsilon,\delta,trans}_1\left[\partial_{\eta'}C_t^{\eta'}\cdot\nabla_{x}\kappa^{\varepsilon,\delta,trans}_2+\partial_{\eta'}c_t^{\eta'}\cdot\nabla_{v}\kappa^{\varepsilon,\delta,trans}_2\right]\bigg)\,dq^1(y,w,\eta,t)
    \,dy'\,dw'\,d\eta'\,\,dx\,dv\,d\xi.
\end{multline*}
Adding and subtracting the same term, we have that
\begin{align*}
    &\kappa^{\varepsilon,\delta,trans}_2
    \partial_\eta C_t^{\eta}\cdot\nabla_{x}\kappa^{\varepsilon,\delta,trans}_1
    +\kappa^{\varepsilon,\delta,trans}_1\partial_{\eta'}C_t^{\eta'}\cdot\nabla_{x}\kappa^{\varepsilon,\delta,trans}_2\\
    &=\kappa^{\varepsilon,\delta,trans}_2
    \partial_{\eta }C_t^{\eta}\cdot\nabla_{x}\kappa^{\varepsilon,\delta,trans}_1-\kappa^{\varepsilon,\delta,trans}_2
    \partial_{\eta'} C_t^{\eta'}\cdot\nabla_{x}\kappa^{\varepsilon,\delta,trans}_1\\
    &\quad+\kappa^{\varepsilon,\delta,trans}_2
    \partial_{\eta'} C_t^{\eta'}\cdot\nabla_{x}\kappa^{\varepsilon,\delta,trans}_1
    +\kappa^{\varepsilon,\delta,trans}_1\partial_{\eta'}C_t^{\eta'}\cdot\nabla_{x}\kappa^{\varepsilon,\delta,trans}_2\\
    &=\kappa^{\varepsilon,\delta,trans}_2
    (\partial_{\eta }C_t^{\eta}-\partial_{\eta'}C_t^{\eta'})\cdot\nabla_{x}\kappa^{\varepsilon,\delta,trans}_1+
    \partial_{\eta'} C_t^{\eta'}\cdot\nabla_{x}\left(\kappa^{\varepsilon,\delta,trans}_1
    \kappa^{\varepsilon,\delta,trans}_2\right),
\end{align*}
and analogously for the terms involving the gradient in $v$
\begin{multline*}
    \kappa^{\varepsilon,\delta,trans}_2 \partial_{\eta}c_t^{\eta}\cdot\nabla_{v}\kappa^{\varepsilon,\delta,trans}_1    +\kappa^{\varepsilon,\delta,trans}_1\partial_{\eta'}c_t^{\eta'}\cdot\nabla_{v}\kappa^{\varepsilon,\delta,trans}_2\\
    =\kappa^{\varepsilon,\delta,trans}_2 (\partial_{\eta}c_t^{\eta}-\partial_{\eta'}c_t^{\eta'})\cdot\nabla_{v}\kappa^{\varepsilon,\delta,trans}_1    +\partial_{\eta'}c_t^{\eta'}\cdot\nabla_{v}\left(\kappa^{\varepsilon,\delta,trans}_1\kappa^{\varepsilon,\delta,trans}_2\right).
\end{multline*}
We thus obtain the decomposition of $I_t^{com,err, q^1}$,
\begin{align}
    I_t^{com,err, q^1}&=2\int_{\mathbb{R}^{6d+3}} \psi\chi^2\kappa^{\varepsilon,\delta,trans}_2
    \Bigl(
    (\partial_{\eta }C_t^{\eta}-\partial_{\eta'}C_t^{\eta'})\cdot\nabla_{x}\kappa^{\varepsilon,\delta,trans}_1\nonumber\\
    &\qquad+(\partial_{\eta}c_t^{\eta}-\partial_{\eta'}c_t^{\eta'})\cdot\nabla_{v}\kappa^{\varepsilon,\delta,trans}_1\Bigr)\,dq^1
    \,dy'\,dw'\,d\eta'\,\,dx\,dv\,d\xi\nonumber\\
    &\quad+2\int_{\mathbb{R}^{6d+3}} \psi \chi^2\bigg(
    \partial_{\eta'} C_t^{\eta'}\cdot\nabla_{x}\left(\kappa^{\varepsilon,\delta,trans}_1
    \kappa^{\varepsilon,\delta,trans}_2\right)+\partial_{\eta'}c_t^{\eta'}\cdot\nabla_{v}\left(\kappa^{\varepsilon,\delta,trans}_1\kappa^{\varepsilon,\delta,trans}_2\right)\bigg)\nonumber\\
    &\qquad\,dq^1\,dy'\,dw'\,d\eta'\,\,dx\,dv\,d\xi\nonumber\\
    &=:I_t^{com,err,q^1,dif}+I_t^{com,err,q^1,loc}.
    \label{eq: equation for commutator error corresponding to q1}
\end{align}
Here $I_t^{com,err,q^1,dif}$ is the first integral, containing the
coefficient differences, and $I_t^{com,err,q^1,loc}$ is the second
integral, whose derivatives fall on $\psi$ after integration by parts
in $(x,v)$.
Interchanging the two solutions gives
\begin{equation*}
 I_t^{com,err,q^2}
 =I_t^{com,err,q^2,dif}+I_t^{com,err,q^2,loc}.
\end{equation*}
For $I_t^{hyp,com}=I_t^{hyp,com,1}+I_t^{hyp,com,2}$, defined by
\eqref{eq: hyperbolic commutator 1} and its $q^2$ counterpart, the same
calculation applies, up to numerical factors, with $\chi^2$ replaced by
$\sgn(\eta')$ and $\chi^1$ by $\sgn(\eta)$, giving
\begin{equation*}
 I_t^{hyp,com,i}
 =:I_t^{hyp,com,i,dif}+I_t^{hyp,com,i,loc},\qquad i\in\{1,2\}.
\end{equation*}
The superscripts $dif$ and $loc$ again denote the coefficient-difference
and localisation contributions, respectively. Set
\begin{align*}
 I_t^{com,dif}
 &:=\sum_{i=1}^2
 \bigl(I_t^{com,err,q^i,dif}+I_t^{hyp,com,i,dif}\bigr),\\
 I_t^{com,loc}
 &:=\sum_{i=1}^2
 \bigl(I_t^{com,err,q^i,loc}+I_t^{hyp,com,i,loc}\bigr).
\end{align*}
Then
\begin{equation*}
 I_t^{err,com}+I_t^{hyp,com}
 =I_t^{com,dif}+I_t^{com,loc}.
\end{equation*}
Define
\begin{align*}
 \mathcal E_{\varepsilon,R,\delta}^{com}(s,t)
 &:=\int_s^t I_r^{com,dif}\,dr,\\
 \mathcal E_{\varepsilon,R,\delta}^{loc}(s,t)
 &:=\int_s^t\bigl(I_r^{err,loc}+I_r^{hyp,loc}
                   +I_r^{par,loc}+I_r^{com,loc}\bigr)\,dr,\\
 \mathcal E_{\varepsilon,R,\delta}^{kin}(s,t)
 &:=\int_s^t\bigl(I_r^{hyp,err}+I_r^{par,err}\bigr)\,dr.
\end{align*}
In these integrals, the terms containing $dq^i$ are integrated directly
against $q^i$ on $\mathbb R^{2d+1}\times(s,t]$; terms with time
densities are integrated against $dr$.
Integrating the above inequality over $(s,t]$ gives
}
\begin{align}\label{eq: equation for G epsilon psi delta in delta limit}
    G_{\varepsilon,\psi_R,\delta}(t)-G_{\varepsilon,\psi_R,\delta}(s){ \leq
    \mathcal E_{\varepsilon,R,\delta}^{com}(s,t)
    +\mathcal E_{\varepsilon,R,\delta}^{loc}(s,t)
    +\mathcal E_{\varepsilon,R,\delta}^{kin}(s,t).}
\end{align}
In Subsection~\ref{sec: technical estimates for uniqueness}, we will prove,
for every $0\leq s\leq t\leq T$,
\begin{align*}
 \lim_{\delta\to0}
 |\mathcal E_{\varepsilon,R,\delta}^{com}(s,t)|
 &=0,\qquad \varepsilon>0,\ R>1,\\
 \lim_{R\to\infty}\lim_{\delta\to0}
 |\mathcal E_{\varepsilon,R,\delta}^{loc}(s,t)|
 &=0,\qquad \varepsilon>0,\\
 \lim_{\varepsilon\to0}\lim_{R\to\infty}\lim_{\delta\to0}
 |\mathcal E_{\varepsilon,R,\delta}^{kin}(s,t)|
 &=0.
\end{align*}

\textbf{Conclusion.}
We take first $\delta\to0$, then $R\to\infty$, and finally $\varepsilon\to0$.
Using the approximation of the identity and the common measure-preserving shift, we have
\begin{equation*}
 \lim_{\varepsilon\to0}\lim_{R\to\infty}\lim_{\delta\to0}
 G_{\varepsilon,\psi_R,\delta}(r)
 =\|f^1(r)-f^2(r)\|_{L^1(\mathbb R^{2d})},\qquad r\in[0,T].
\end{equation*}
Passing to these limits in
\eqref{eq: equation for G epsilon psi delta in delta limit}, we obtain
\begin{equation*}
 \|f^1(t)-f^2(t)\|_{L^1(\mathbb R^{2d})}
 \leq\|f^1(s)-f^2(s)\|_{L^1(\mathbb R^{2d})},
 \qquad 0\leq s\leq t\leq T.
\end{equation*}
Taking $s=0$ proves uniqueness.

\subsection{Technical estimates to close the uniqueness proof}\label{sec: technical estimates for uniqueness}

We estimate the commutator, local, and kinetic terms in turn.

\textbf{The commutator error $\mathcal{E}_{\varepsilon,R,\delta}^{com}$.}
{
We estimate $I_t^{com,dif}$ for fixed $\varepsilon>0$ and $R>1$.
It suffices to consider the first integral in
\eqref{eq: equation for commutator error corresponding to q1}.
}

On the support of $\kappa^{\varepsilon,\delta,trans}_2\kappa^{\varepsilon,\delta,trans}_1$, we have $|\eta-\xi|+|\eta'-\xi|\leq c \delta$ for a constant $c\in(0,\infty)$ independent of $\delta$.  The triangle inequality then gives $|\eta-\eta'|\leq 2c\delta$.
Thanks to the cutoff $\psi$, the variables $\eta,\eta'$ lie in a compact interval $[-R_*,R_*]$.  We set
\begin{equation*}
    \omega_{R_*}(\delta):=\sup_{|\eta|,|\eta'|<R_* \text{with }|\eta-\eta'|\leq \delta }|A''(\eta)-A''(\eta')|.
\end{equation*}
By the definitions of $C_t^{\eta}$ and $c_t^\eta$ in
\eqref{eq:C-shift} and \eqref{eq:c-holder-shift}, we obtain constants $c,c'\in(0,\infty)$ such that
\begin{equation*}
    |\partial_{\eta }C_t^{\eta}-\partial_{\eta'}C_t^{\eta'}|+|\partial_{\eta}c_t^{\eta}-\partial_{\eta'}c_t^{\eta'}|\leq c' \|z\|_{C^\beta([0,T];\mathbb R^d)}\omega_{R_*}(c\delta).
\end{equation*}
{
For the first commutator integral in
\eqref{eq: equation for commutator error corresponding to q1},
we first bound $\psi$ and $\chi^2$ by their supremum norms and integrate
$\kappa^{\varepsilon,\delta,trans}_2$ in $(y',w',\eta')$, which gives $1$.
We then integrate the derivatives of
$\kappa^{\varepsilon,\delta,trans}_1$ in $(x,v,\xi)$ and use
$\int_{\mathbb R^{2d}}|\nabla\kappa_{2d}^\varepsilon|\,dx\,dv\leq C/\varepsilon$ for constant $C\in (0,\infty)$.
Taking the bound on the coefficient differences into account, we
bound the absolute contribution over $(s,t]$ by
\begin{equation*}
 \int_{\mathbb R^{2d+1}\times(s,t]}
 C_{T,z}\varepsilon^{-1}\omega_{R_*}(c\delta)\,dq^1
 \leq C_{T,z}\varepsilon^{-1}\omega_{R_*}(c\delta)
 q^1(\mathbb R^{2d+1}\times[0,T])\longrightarrow0
 \qquad\text{as }\delta\to0.
\end{equation*}
Here $C_{T,z}$ depends on $T$ and $z$.  We keep $\varepsilon,R$ fixed and use the uniform continuity of $A''$ on the compact kinetic interval.
}

{
The coefficient-difference terms involving $q^2$ satisfy the same bound.
For the terms from $I_t^{hyp,com}$, the same estimate follows using
$|\sgn|\leq1$.
Thus all coefficient-difference contributions from $I^{err,com}$ and
$I^{hyp,com}$ give, for fixed $\varepsilon>0$ and $R>1$,
\begin{equation*}
 |\mathcal E_{\varepsilon,R,\delta}^{com}(s,t)|
 \leq C_{T,z}\varepsilon^{-1}\omega_{R_*}(c\delta)
 \sum_{i=1}^2 q^i(\mathbb R^{2d+1}\times[0,T])
 \longrightarrow0\quad\text{as }\delta\to0.
\end{equation*}
}

\textbf{The local error { $\mathcal E_{\varepsilon,R,\delta}^{loc}(s,t)$}.}
To control the local errors, we choose the cutoffs $\psi_R, R>1$ as follows.
Their transition region is scaled with the cutoff radius.
Let $\psi_0\in C_c^\infty(\mathbb{R}^{2d+1})$, $\psi_0\in[0,1]$, with $\psi_0(x)=1$ for $x\in B_1$, the unit ball in $\mathbb{R}^{2d+1}$, and $\psi_0(x)=0$ for $x\in \mathbb{R}^{2d+1}\setminus B_2$.
We define 
\begin{equation}\label{eq: definition of rescaled cutoff function psi R}
    \psi_R(x,v,\xi):=\psi_0\left(\frac{x}{R},\frac{v}{R},\frac{\xi}{R}\right), 
\end{equation}
Then $\psi_R\in[0,1]$, $\psi_R\to1$ pointwise, and there is a constant $c\in(0,\infty)$ such that
\begin{equation}\label{eq: bound on gradient of psi R}
    \|\nabla\psi_R\|_{L^\infty(\mathbb{R}^{2d+1})}\leq \frac{c}{R}, \quad \|\Delta\psi_R\|_{L^\infty(\mathbb{R}^{2d+1})}\leq \frac{c}{R^2}.
\end{equation}
We use the decay in $R$ of the derivatives of $\psi_R$ to control the growth of the Vlasov transport term.

We begin with the local error \eqref{eq: local error term},
\begin{align*}
    I_t^{err,loc}=&2\int_{\mathbb{R}^{6d+3}}  \chi^2(y',w',\eta',t)\partial_\xi\psi_R(x,v,\xi)\kappa^{\varepsilon,\delta,trans}_1\kappa^{\varepsilon,\delta,trans}_2\,dq^1(y,w,\eta,t)\,dy'\,dw'\,d\eta'\,\,dx\,dv\,d\xi\\
    &+2\int_{\mathbb{R}^{6d+3}}  \chi^1(y,w,\eta,t)\partial_\xi\psi_R(x,v,\xi)\kappa^{\varepsilon,\delta,trans}_2\kappa^{\varepsilon,\delta,trans}_1\,dq^2(y',w',\eta',t)\,dy\,dw\,d\eta\,\,dx\,dv\,d\xi\\
    =:& I_t^{err,loc,q^1}+ I_t^{err,loc,q^2}.
\end{align*}
Both terms have the same form, so we consider $ I_t^{err,loc,q^1}$.
Since the kinetic function is bounded by $1$ in absolute value and the translated kernel has mass $1$, we have
\begin{multline*}
    |I_t^{err,loc,q^1}|\\
    \leq 2\|\partial_\xi\psi_R\|_{L^\infty(\mathbb{R}^{2d+1})}\int_{\mathbb{R}^{2d+1}}\left(\int_{\mathbb{R}^{2d+1}}\kappa^{\varepsilon,\delta,trans}_1\,dq^1(y,w,\eta,t)\right)\left(\int_{\mathbb{R}^{2d+1}}  \kappa^{\varepsilon,\delta,trans}_2\,dy'\,dw'\,d\eta'\right)\,dx\,dv\,d\xi\\
    = 2\|\partial_\xi\psi_R\|_{L^\infty(\mathbb{R}^{2d+1})}\int_{\mathbb{R}^{2d+1}}\left(\int_{\mathbb{R}^{2d+1}}\kappa^{\varepsilon,\delta,trans}_1\,dq^1(y,w,\eta,t)\right)\,dx\,dv\,d\xi.
\end{multline*}
For fixed $(y,w,\eta,t)$, we also have $\int_{\mathbb{R}^{2d+1}}\kappa^{\varepsilon,\delta,trans}_1\,dx\,dv\,d\xi=1$.
{
Using this normalisation,
\eqref{eq: bound on gradient of psi R}, and finiteness of $q^1$, we obtain
the space-time bound for the absolute contribution to
$\mathcal E_{\varepsilon,R,\delta}^{loc}(s,t)$,
\begin{align*}
 &2\|\partial_\xi\psi_R\|_{L^\infty(\mathbb R^{2d+1})}
 \int_{\mathbb R^{2d+1}\times(s,t]}
 \left(\int_{\mathbb R^{2d+1}}
 \kappa^{\varepsilon,\delta,trans}_1\,dx\,dv\,d\xi\right)
 \,dq^1(y,w,\eta,r)\\
 \leq&\frac{C}{R}q^1(\mathbb R^{2d+1}\times[0,T])
 \longrightarrow0, \quad \text{as } R\to\infty.
\end{align*}
} The local hyperbolic term is treated in the same way.  Its $q^1$-contribution is \eqref{eq: local hyperbolic term q1},
\begin{equation*}
    I_t^{hyp,loc,1}=-\int_{\mathbb{R}^{6d+3}}  \partial_\xi\psi_R(x,v,\xi) \sgn(\eta')\kappa^{\varepsilon,\delta,trans}_2    \kappa^{\varepsilon,\delta,trans}_1\,dq^1(y,w,\eta,t)
    \,dy'\,d\eta'\,dw'\,\,dx\,dv\,d\xi,
\end{equation*}
which converges to zero as $R\to\infty$ by the same bound and $|\sgn(\eta')|\leq1$.
We next treat the localisation term from the commutator.
Integrating the $q^1$-contribution in \eqref{eq: equation for commutator error corresponding to q1} by parts, we obtain
\begin{equation*}
    { -}2\int_{\mathbb{R}^{6d+3}}  \chi^2\kappa^{\varepsilon,\delta,trans}_1
    \kappa^{\varepsilon,\delta,trans}_2\bigg(
    \partial_{\eta'} C_t^{\eta'}\cdot\nabla_{x}\psi_R+\partial_{\eta'}c_t^{\eta'}\cdot\nabla_{v}\psi_R\bigg)\,dq^1
    \,dy'\,dw'\,d\eta'\,\,dx\,dv\,d\xi.
\end{equation*}
{
By \eqref{eq:C-shift} and \eqref{eq:c-holder-shift},
\begin{equation*}
 \sup_{r\in[0,T],\eta\in\mathbb R}
 \bigl(|\partial_\eta C_r^\eta|+|\partial_\eta c_r^\eta|\bigr)
 \leq(1+T)\|A''\|_{L^\infty(\mathbb R;\mathbb R^d)}
 \|z\|_{C^\beta([0,T];\mathbb R^d)}.
\end{equation*}
Using \eqref{eq: bound on gradient of psi R} and normalization of the
kernels, the absolute contributions over $(s,t]$ of this term and its
$q^2$ counterpart are bounded by
\begin{equation*}
 \frac{C_{T,z}}{R}
 \sum_{i=1}^2 q^i(\mathbb R^{2d+1}\times[0,T])
 \longrightarrow0\qquad\text{as }R\to\infty.
\end{equation*}
For the cutoff-derivative terms from $I^{hyp,com}$, we replace
$\chi^2$ by $\sgn(\eta')$ and $\chi^1$ by $\sgn(\eta)$.
Using $|\sgn|\leq1$ gives the same bound.
These bounds are uniform in $\delta\in(0,1)$.
}

It remains to estimate the parabolic local term.
We follow the calculation in \eqref{eq: parabolic transport in informal proof}.
We have that 
\begin{align}
    I_t^{par,loc}&=2\int_{\mathbb{R}^{6d+3}} \chi^2(y',w',\eta',t)
     \kappa^{\varepsilon,\delta,trans}_1 \kappa^{\varepsilon,\delta, trans}_2\nabla_v \psi_R(x,v,\xi)\cdot\delta_{\eta=f^1}\nabla_w f^1\nonumber\\*
    &\qquad\,dy\,dy' \,dw\,dw' \, d\eta\,d\eta'\,\,dx\,dv\,d\xi\nonumber\\
    &\quad+2\int_{\mathbb{R}^{6d+3}} \chi^1(y,w,\eta,t)
     \kappa^{\varepsilon,\delta,trans}_1 \kappa^{\varepsilon,\delta, trans}_2\nabla_v \psi_R(x,v,\xi)\cdot\delta_{\eta'=f^2}\nabla_{w'} f^2\nonumber\\*
    &\qquad\,dy\,dy' \,dw\,dw' \, d\eta\,d\eta'\,\,dx\,dv\,d\xi.
\end{align}
To combine the terms, we use \eqref{eq: distributional equalities for the kinetic function} and integrate the first line by parts in $w$.  The identity $\nabla_w\kappa_1^{\varepsilon,\delta,trans}=-\nabla_v\kappa_1^{\varepsilon,\delta,trans}$ then puts both integrals in the same form.
We obtain
\begin{align*}
    I_t^{par,loc}&=2\int_{\mathbb{R}^{6d+3}} \chi^1\chi^2
     \kappa^{\varepsilon,\delta, trans}_2\nabla_v \psi_R(x,v,\xi)\cdot \nabla_v\kappa^{\varepsilon,\delta,trans}_1
    \,dy\,dy' \,dw\,dw' \, d\eta\,d\eta'\,\,dx\,dv\,d\xi\\
    &\quad+2\int_{\mathbb{R}^{6d+3}} \chi^1 \chi^2
     \kappa^{\varepsilon,\delta,trans}_1 \nabla_v \psi_R(x,v,\xi)\cdot \nabla_v\kappa^{\varepsilon,\delta, trans}_2
    \,dy\,dy' \,dw\,dw' \, d\eta\,d\eta'\,\,dx\,dv\,d\xi\\
    &=2\int_{\mathbb{R}^{6d+3}} \chi^1 \chi^2
      \nabla_v \psi_R(x,v,\xi)\cdot \left(\nabla_v\kappa^{\varepsilon,\delta,trans}_1\kappa^{\varepsilon,\delta, trans}_2+\kappa^{\varepsilon,\delta,trans}_1\nabla_v\kappa^{\varepsilon,\delta, trans}_2\right)\\*
    &\qquad\,dy\,dy' \,dw\,dw' \, d\eta\,d\eta'\,\,dx\,dv\,d\xi\\
    &=2\int_{\mathbb{R}^{6d+3}} \chi^1 \chi^2
      \nabla_v \psi_R(x,v,\xi)\cdot \nabla_v\left(\kappa^{\varepsilon,\delta,trans}_1\kappa^{\varepsilon,\delta, trans}_2\right)
    \,dy\,dy' \,dw\,dw' \, d\eta\,d\eta'\,\,dx\,dv\,d\xi.
\end{align*}
Integrating by parts gives
\begin{equation*}
     I_t^{par,loc}={ -}2\int_{\mathbb{R}^{6d+3}} \chi^1 \chi^2 \kappa^{\varepsilon,\delta,trans}_1\kappa^{\varepsilon,\delta, trans}_2
      \Delta_v \psi_R(x,v,\xi)
    \,dy\,dy' \,dw\,dw' \, d\eta\,d\eta'\,\,dx\,dv\,d\xi.
\end{equation*}
Using the $L^\infty(\mathbb R^{2d+1})$ bound for the cutoff derivative, $|\chi^1\chi^2|\leq \chi^1$, and the kernel mass $1$, we obtain
\begin{multline*}
      |I_t^{par,loc}|\leq 2\|\Delta_v\psi_R\|_{L^\infty(\mathbb{R}^{2d+1})}\int_{\mathbb{R}^{6d+3}} |\chi^1 \chi^2|\kappa^{\varepsilon,\delta,trans}_1\kappa^{\varepsilon,\delta, trans}_2 \,dy\,dy' \,dw\,dw' \, d\eta\,d\eta'\,\,dx\,dv\,d\xi\\
      \leq 2\|\Delta_v\psi_R\|_{L^\infty(\mathbb{R}^{2d+1})}\int_{\mathbb{R}^{6d+3}} |\chi^1 \chi^2|\kappa^{\varepsilon,\delta,trans}_1\kappa^{\varepsilon,\delta, trans}_2 \,dy\,dy' \,dw\,dw' \, d\eta\,d\eta'\,\,dx\,dv\,d\xi\\
      \leq 2\|\Delta_v\psi_R\|_{L^\infty(\mathbb{R}^{2d+1})}\int_{\mathbb{R}^{2d+1}} |\chi^1(y,w,\eta,t)
|\,dy \,dw \, d\eta.
\end{multline*}
Taking \eqref{eq: bound on gradient of psi R} and the identity
\begin{equation*}
    \int_{\mathbb{R}}|\chi^1(y,w,\eta,t)|\,d\eta=|f^1(y,w,t)|,
\end{equation*}
into account, we obtain a constant $c\in(0,\infty)$ such that
\begin{equation}\label{eq:parabolic-localisation-bound}
    |I_t^{par,loc}|\leq \frac{c}{R^2}\|f^1(t)\|_{L^1(\mathbb{R}^{2d})}.
\end{equation}
For the limit $R\to\infty$, we use the $L^1(\mathbb R^{2d})$ bound in \eqref{eq: regularity of solution in definition of kinetic solution} to see that this term vanishes.  This completes the local error estimates.

\textbf{The kinetic error { $\mathcal E_{\varepsilon,R,\delta}^{kin}(s,t)$}.}
We finally estimate
{ $\mathcal E_{\varepsilon,R,\delta}^{kin}(s,t)
=\int_s^t(I_r^{hyp,err}+I_r^{par,err})\,dr$}.
Since the untransformed mollifier is independent of time, we can write the hyperbolic error in \eqref{eq: hyperbolic error term 1} as
\begin{align*}
    I_t^{hyp,err}&= \int_{\mathbb{R}^{4d+2}}  \psi_R(x,v,\xi) (\sgn\ast_{\eta'}\kappa^{\varepsilon,\delta,trans}_2)(\xi)
    \chi^1(y,w,\eta,t)\\*
    &\qquad\times\left(\Delta_w\kappa^{\varepsilon,\delta,trans}_1+(w-c_t^\eta)\cdot\nabla_y\kappa^{\varepsilon,\delta,trans}_1\right)
    \,dy\,dw\,d\eta\,\,dx\,dv\,d\xi\\
    &\quad+\int_{\mathbb{R}^{4d+2}}  \psi_R(x,v,\xi) (\sgn\ast_{\eta}\kappa^{\varepsilon,\delta,trans}_1)(\xi)
    \chi^2(y',w',\eta',t)\\*
    &\qquad\times\left(\Delta_{w'}\kappa^{\varepsilon,\delta,trans}_2+(w'-{ c_t^{\eta'}})\cdot\nabla_{y'}\kappa^{\varepsilon,\delta,trans}_2\right)
    \,dy'\,dw'\,d\eta'\,\,dx\,dv\,d\xi,
\end{align*}
and the parabolic error in \eqref{eq: definition of parabolic error} as
\begin{align}
    I_t^{par,err}&=-2\int_{\mathbb{R}^{6d+3}} \psi_R(x,v,\xi) \chi^2(y',w',\eta',t)\kappa^{\varepsilon,\delta, trans}_2(w-c_t^\eta)\cdot\nabla_y\kappa^{\varepsilon,\delta,trans}_1\chi^1(y,w,\eta,t)\nonumber\\*
    &\qquad\,dy\,dy' \,dw\,dw' \, d\eta\,d\eta'\,\,dx\,dv\,d\xi\nonumber\\
    &\quad-2\int_{\mathbb{R}^{6d+3}} \psi_R(x,v,\xi) \chi^1(y,w,\eta,t)\kappa^{\varepsilon,\delta, trans}_1(w'-c_t^{\eta'})\cdot\nabla_{y'}\kappa^{\varepsilon,\delta,trans}_2\chi^2(y',w',\eta',t)\nonumber\\*
    &\qquad\,dy\,dy' \,dw\,dw' \, d\eta\,d\eta'\,\,dx\,dv\,d\xi.
    \label{eq: parabolic error term}
\end{align}
We treat diffusion and transport separately.
For the diffusion part of the first hyperbolic integral, the kernel identities and integration by parts give
\begin{align*}
   &\int_{\mathbb{R}^{2d+1}}  \psi_R(x,v,\xi) (\sgn\ast_{\eta'}\kappa^{\varepsilon,\delta,trans}_2)(\xi) \Delta_v(\kappa^{\varepsilon,\delta,trans}_1\ast_{y,w,\eta} \chi^1)\,dx\,dv\,d\xi\\
=&\int_{\mathbb{R}^{2d+1}}  \Delta_v\psi_R(x,v,\xi) (\sgn\ast_{\eta'}\kappa^{\varepsilon,\delta,trans}_2)(\xi) (\kappa^{\varepsilon,\delta,trans}_1\ast_{y,w,\eta} \chi^1)\,dx\,dv\,d\xi.
\end{align*}
Using the local error estimate above, we obtain a constant $c\in(0,\infty)$ such that
\begin{equation}\label{eq:linear-diffusion-localisation-bound}
    \left|\int_{\mathbb{R}^{2d+1}}  \Delta_v\psi_R(x,v,\xi) (\sgn\ast_{\eta'}\kappa^{\varepsilon,\delta,trans}_2)(\xi) (\kappa^{\varepsilon,\delta,trans}_1\ast_{y,w,\eta} \chi^1)\,dx\,dv\,d\xi\right|\leq \frac{c}{R^2} \|f^1(t)\|_{L^1(\mathbb{R}^{2d})}.
\end{equation}
The second diffusion integral has the same bound, with the $L^1(\mathbb R^{2d})$ norm of $f^1$ replaced by the $L^1(\mathbb R^{2d})$ norm of $f^2$.
These terms both vanish in the cutoff limit $R\to\infty$.

It remains to treat the transport terms.
The analysis of the parabolic and hyperbolic transport terms is similar, so we focus on the more difficult case of the parabolic terms.
By \eqref{eq: sign convolution normalization}, integration in $(y',w',\eta')$ reduces the hyperbolic multiplier to $(\sgn*\kappa_1^\delta)(\xi)$, which is independent of $(x,v)$. Thus, integration by parts in $x$ differentiates only the cutoff.
The parabolic multiplier also depends on $(x,v)$, so its two symmetric leading contributions must first be combined before integration by parts.
We begin by decomposing the first parabolic contribution.
It can be written as
\begin{align*}
    &-2\int_{\mathbb{R}^{2d+1}} \psi_R(x,v,\xi) (\chi^2\ast_{y',w',\eta'}\kappa^{\varepsilon,\delta, trans}_2)\\*
    &\qquad\times\Bigl(\int_{\mathbb{R}^{2d+1}}(w-c_t^\eta)\cdot\nabla_y\kappa^{\varepsilon,\delta,trans}_1\chi^1(y,w,\eta,t)  \,dy \,dw \, d\eta\Bigr)\,\,dx\,dv\,d\xi.
\end{align*}
For the inner integral, we use the substitution
\begin{equation*}
    Y=y-C_t^\eta, \quad W=w-c_t^\eta.
\end{equation*}
Using \eqref{transform}, the definition of the kernel, and $W=v+(W-v)$, we have that
\begin{multline*}
    \int_{\mathbb{R}^{2d+1}}(w-c_t^\eta)\cdot\nabla_y\kappa^{\varepsilon,\delta,trans}_1\chi^1(y,w,\eta,t)  \,dy \,dw \, d\eta\\
    =\int_{\mathbb{R}^{2d+1}}W\cdot\nabla_Y\left(\kappa^\varepsilon_{2d}(Y-x,W-v)\kappa^\delta_{1}(\eta-\xi)\right)\bar\chi^1(Y,W,\eta,t)  \,dY \,dW \, d\eta\\
    =\int_{\mathbb{R}^{2d+1}}v\cdot\nabla_Y\left(\kappa^\varepsilon_{2d}(Y-x,W-v)\kappa^\delta_{1}(\eta-\xi)\right)\bar\chi^1(Y,W,\eta,t)  \,dY \,dW \, d\eta\\
    +\int_{\mathbb{R}^{2d+1}}(W-v)\cdot\nabla_Y\left(\kappa^\varepsilon_{2d}(Y-x,W-v)\kappa^\delta_{1}(\eta-\xi)\right)\bar\chi^1(Y,W,\eta,t)  \,dY \,dW \, d\eta.
\end{multline*}
Using $\nabla_Y\kappa^\varepsilon_{2d}(Y-x,W-v)=-\nabla_x\kappa^\varepsilon_{2d}(Y-x,W-v)$, we see that
\begin{multline*}
     \int_{\mathbb{R}^{2d+1}}(w-c_t^\eta)\cdot\nabla_y\kappa^{\varepsilon,\delta,trans}_1\chi^1(y,w,\eta,t)  \,dy \,dw \, d\eta=-v\cdot\nabla_x(\bar\chi^1\ast_{y,w,\eta}\kappa^{\varepsilon,\delta})\\
      +\int_{\mathbb{R}^{2d+1}}(W-v)\cdot\nabla_Y\left(\kappa^\varepsilon_{2d}(Y-x,W-v)\kappa^\delta_{1}(\eta-\xi)\right)\bar\chi^1(Y,W,\eta,t)  \,dY \,dW \, d\eta,
\end{multline*}
where $\kappa^{\varepsilon,\delta}$ is defined in \eqref{eq: product of convolution kernel}.
Substituting into $I_t^{par,err}$, we obtain for the first integral
\begin{multline}\label{eq: first parabolic error term decomposition}
    2\int_{\mathbb{R}^{2d+1}} \psi_R(x,v,\xi) (\chi^2\ast_{y',w',\eta'}\kappa^{\varepsilon,\delta, trans}_2)v\cdot\nabla_x(\bar\chi^1\ast_{y,w,\eta}\kappa^{\varepsilon,\delta})\,\,dx\,dv\,d\xi\\
    -2\int_{\mathbb{R}^{2d+1}} \psi_R(x,v,\xi) (\chi^2\ast_{y',w',\eta'}\kappa^{\varepsilon,\delta, trans}_2)\\
    \times\left(\int_{\mathbb{R}^{2d+1}}(W-v)\cdot\nabla_Y\left(\kappa^\varepsilon_{2d}(Y-x,W-v)\kappa^\delta_{1}(\eta-\xi)\right)\bar\chi^1(Y,W,\eta,t)  \,dY \,dW \, d\eta\right)\,\,dx\,dv\,d\xi.
\end{multline}
{
Adding the leading term from the second parabolic
transport integral, we obtain
\begin{align*}
 &2\int_{\mathbb R^{2d+1}}\psi_R
 (\chi^2*\kappa^{\varepsilon,\delta,trans})
 v\cdot\nabla_x(\chi^1*\kappa^{\varepsilon,\delta,trans})\,dx\,dv\,d\xi\\
 &+2\int_{\mathbb R^{2d+1}}\psi_R
 (\chi^1*\kappa^{\varepsilon,\delta,trans})
 v\cdot\nabla_x(\chi^2*\kappa^{\varepsilon,\delta,trans})\,dx\,dv\,d\xi\\
 =&2\int_{\mathbb R^{2d+1}}\psi_Rv\cdot\nabla_x
 \bigl[(\chi^1*\kappa^{\varepsilon,\delta,trans})
 (\chi^2*\kappa^{\varepsilon,\delta,trans})\bigr]\,dx\,dv\,d\xi\\
 =&-2\int_{\mathbb{R}^{2d+1}} v\cdot\nabla_x\psi_R(x,v,\xi) (\chi^2\ast_{y',w',\eta'}\kappa^{\varepsilon,\delta, trans}_2)(\bar\chi^1\ast_{y,w,\eta}\kappa^{\varepsilon,\delta})\,\,dx\,dv\,d\xi.
\end{align*}
}
We use the scaled cutoff \eqref{eq: definition of rescaled cutoff function psi R} to estimate this integral.
On the support of $\nabla_x\psi_R$, we have $|v|<2R$, which gives a constant $c\in(0,\infty)$ such that
\begin{equation*}
    |v\cdot\nabla_x\psi_R|\leq c\mathbf 1_{\{|(x,v,\xi)|>R\}}.
\end{equation*}
Consequently, by using that $|\chi^2\ast_{y',w',\eta'}\kappa^{\varepsilon,\delta, trans}_2|\leq 1$, we obtain
\begin{align*}
    &\left|-2\int_{\mathbb{R}^{2d+1}} v\cdot\nabla_x\psi_R(x,v,\xi) (\chi^2\ast_{y',w',\eta'}\kappa^{\varepsilon,\delta, trans}_2)(\bar\chi^1\ast_{y,w,\eta}\kappa^{\varepsilon,\delta})\,\,dx\,dv\,d\xi\right|\\
    \leq& c\int_{|(x,v,\xi)|>R}|(\bar\chi^1\ast_{y,w,\eta}\kappa^{\varepsilon,\delta})|\,\,dx\,dv\,d\xi\\
    \leq& c\int_{|(x,v,\xi)|>(R-2)}|\bar\chi^1|\,\,dx\,dv\,d\xi,
\end{align*}
where the final inequality holds whenever $\varepsilon,\delta<1$.
Thanks to $\|\bar\chi^1(t)\|_{L^1(\mathbb{R}^{2d+1})}=\|f^1(t)\|_{L^1(\mathbb{R}^{{ 2d}})}$, dominated convergence gives that this term vanishes as $R\to\infty$.

It remains to treat the commutator error, the final integral of \eqref{eq: first parabolic error term decomposition}.
By the boundedness of the cutoff function and smoothed kinetic function,
\begin{multline}\label{eq: commutator error}
    \left|-2\int_{\mathbb{R}^{2d+1}} \psi_R(x,v,\xi) (\chi^2\ast_{y',w',\eta'}\kappa^{\varepsilon,\delta, trans}_2)\right.\\
    \left.\times\left(\int_{\mathbb{R}^{2d+1}}(W-v)\cdot\nabla_Y\left(\kappa^\varepsilon_{2d}(Y-x,W-v)\kappa^\delta_{1}(\eta-\xi)\right)\bar\chi^1(Y,W,\eta,t)  \,dY \,dW \, d\eta\right)\,\,dx\,dv\,d\xi\right|\\
    \leq 2 \int_{\mathbb{R}^{2d+1}}\left|\int_{\mathbb{R}^{2d+1}}(W-v)\cdot\nabla_Y\left(\kappa^\varepsilon_{2d}(Y-x,W-v)\kappa^\delta_{1}(\eta-\xi)\right)\bar\chi^1(Y,W,\eta,t)  \,dY \,dW \, d\eta\right|\,\,dx\,dv\,d\xi.
\end{multline}
We show that the right-hand side tends to zero.
The factor $(W-v)$ alone does not give convergence, since differentiating the kernel gives a factor $\varepsilon^{-1}$.
We centre the kernel by setting
\begin{equation*}
    Z=Y-x,\quad U=W-v.
\end{equation*}
The inner integral above is then
\begin{equation}\label{eq: inner integral commutator}
    \int_{\mathbb{R}^{2d+1}}U\cdot\nabla_Z\left(\kappa^\varepsilon_{2d}(Z,U)\kappa^\delta_{1}(\eta-\xi)\right)\bar\chi^1(Z+x,U+v,\eta,t)  \,dZ \,dU \, d\eta.
\end{equation}
By the divergence theorem, we have
\begin{equation*}
     \int_{\mathbb{R}^{2d+1}}U\cdot\nabla_Z\kappa^\varepsilon_{2d}(Z,U) \,dZ =0.
\end{equation*}
The same identity holds with $U$ replaced by any function independent of $Z$.  Adding the zero integral with coefficient $-U\kappa^\delta_{1}(\eta-\xi) \bar\chi^1(x,U+v,\eta,t)$ to \eqref{eq: inner integral commutator}, we obtain
\begin{equation*}
    \int_{\mathbb{R}^{2d+1}}U\cdot\nabla_Z\kappa^\varepsilon_{2d}(Z,U)\kappa^\delta_{1}(\eta-\xi)\left(\bar\chi^1(Z+x,U+v,\eta,t)-\bar\chi^1(x,U+v,\eta,t)\right)  \,dZ \,dU \, d\eta.
\end{equation*}
The two kinetic functions now differ only by the shift $Z$ in their first argument, which is small on the support of the kernel.
Substituting this into the parabolic commutator \eqref{eq: commutator error} gives
\begin{align}
    &2 \int_{\mathbb{R}^{2d+1}}\Bigl| \int_{\mathbb{R}^{2d+1}}U\cdot\nabla_Z\kappa^\varepsilon_{2d}(Z,U)\kappa^\delta_{1}(\eta-\xi)\nonumber\\*
    &\qquad\times\left(\bar\chi^1(Z+x,U+v,\eta,t)-\bar\chi^1(x,U+v,\eta,t)\right)  \,dZ \,dU \, d\eta\Bigr|\,\,dx\,dv\,d\xi\nonumber\\
    &\leq  2 \int_{\mathbb{R}^{4d+2}} |U| \, |\nabla_Z\kappa^\varepsilon_{2d}(Z,U)| \kappa^\delta_{1}(\eta-\xi)\left|\bar\chi^1(Z+x,U+v,\eta,t)-\bar\chi^1(x,U+v,\eta,t)\right|  \,dZ \,dU \, d\eta\,\,dx\,dv\,d\xi.
\end{align}
Using the mass of $\kappa^\delta_1$ in $\xi$, which is $1$, together with Fubini's theorem and translation invariance, we obtain the bound
\begin{equation*}
    2 \int_{\mathbb{R}^{2d}} |U| \, |\nabla_Z\kappa^\varepsilon_{2d}(Z,U)| \left\|\bar\chi^1(Z+\cdot,\cdot,\cdot,t)-\bar\chi^1(\cdot,\cdot,\cdot,t)\right\|_{ L^1(\mathbb{R}^{2d+1})}  \,dZ \,dU.
\end{equation*}

Taking $supp(\kappa^{\varepsilon}_{2d})\subseteq B_\varepsilon(0)$ into account, we have
\begin{multline*}
    2 \sup_{|Z|<\varepsilon}\left\|\bar\chi^1(Z+\cdot,\cdot,\cdot,t)-\bar\chi^1(\cdot,\cdot,\cdot,t)\right\|_{ L^1(\mathbb{R}^{2d+1})}\int_{\mathbb{R}^{2d}} |U| \, |\nabla_Z\kappa^\varepsilon_{2d}(Z,U)|   \,dZ \,dU \\
    \leq c \sup_{|Z|<\varepsilon}\left\|\bar\chi^1(Z+\cdot,\cdot,\cdot,t)-\bar\chi^1(\cdot,\cdot,\cdot,t)\right\|_{ L^1(\mathbb{R}^{2d+1})},
\end{multline*}
for a constant $c\in(0,\infty)$ independent of $\varepsilon$, where the final inequality used standard properties of the derivative of a convolution kernel.
The $L^1(\mathbb R^{2d+1})$ continuity of translations implies that this norm tends to zero as $\varepsilon\to0$.
This proves the commutator estimate.

For the hyperbolic terms, the factor $(\sgn\ast\kappa_1^\delta)(\xi)$ replaces the regularised kinetic functions.  Taking $\|\sgn\ast\kappa_1^\delta\|_{L^\infty(\mathbb{R})}\leq 1$ into account, the same estimates give convergence of the localisation and commutator terms to zero.

This completes the analysis of the kinetic errors, and therefore the $L^1_{x,v}$-contraction and uniqueness.

\section{Existence via uniform estimates and compactness}\label{sec:existence}
This section proves the existence part of Theorem~\ref{thm:pathwise-wellposedness}.
In Section \ref{sec: Deriving an expression for the solution of the regularised equation}, we regularise \eqref{SPDE-0-intro} and use Duhamel's formula to represent the solution.
In Section \ref{sec: Uniform estimates for the regularised equation and existence}, we derive uniform estimates and use compactness to prove existence.

\subsection{Deriving an expression for the solution of the regularised equation}\label{sec: Deriving an expression for the solution of the regularised equation}
We use the smooth transformed formulation from Subsection~\ref{subsec:transformed-kinetic-derivation} to represent the regularised solution.  As in Definition~\ref{def:pathwise-kinetic-solution}, the path-dependent transformation is applied to the tests, and the kinetic-measure terms are defined by duality.

It follows from \eqref{eq:smooth-approx-z-delta} that $z_\delta\to z$ uniformly on $[0,T]$.  Using the formulas for the shifts, we also have convergence of $c_{\delta}^\xi$, $C_{\delta}^\xi$ to $c^\xi$, $C^\xi$, uniformly in time and locally uniformly in $\xi$.  For each $\varepsilon,\delta\in(0,1)$, consider the regularised equation driven by $z_\delta$,
\begin{align}\label{eq-approx}
    df_{\varepsilon,\delta}
    =(\Delta_v+\varepsilon\Delta_x-v\cdot\nabla_x)f_{\varepsilon,\delta}\,dt
    -\sum_{i=1}^d\partial_{v_i}A^i(f_{\varepsilon,\delta})dz_{\delta}^i .
\end{align}
{
For every fixed $\varepsilon,\delta\in(0,1)$ and nonnegative $f_0\in L^1(\mathbb R^{2d})\cap L^2(\mathbb R^{2d})$, equation \eqref{eq-approx} has a unique nonnegative weak solution in the energy class
\begin{equation*}
 f_{\varepsilon,\delta}\in C([0,T];L^1(\mathbb R^{2d}))
 \cap L^\infty(0,T;L^2(\mathbb R^{2d}))
 \cap L^2(0,T;H^1(\mathbb R^{2d})).
\end{equation*}
We use the deterministic parabolic construction in the proof of \cite[Theorem 5.12]{HWJ25}, applied to \eqref{eq-approx}.
For fixed $\delta$, $\dot z_\delta$ is bounded on $[0,T]$, and Assumption~\ref{ass:A} makes $r\mapsto A^i(r)\dot z_\delta^i(t)$ globally Lipschitz, uniformly in $t$.
The smooth driver thus gives a regular first-order flux, to which the same construction and renormalisation argument apply.
With the help of \cite[Proposition 2.8]{HWJ25}, keeping both diffusion terms, we see that the weak solution is a renormalised kinetic solution with measure
\begin{equation*}
 q_{\varepsilon,\delta}(dx\,dv\,d\xi\,dt)
 =\big(|\nabla_v f_{\varepsilon,\delta}|^2+\varepsilon|\nabla_x f_{\varepsilon,\delta}|^2\big)
 \,dx\,dv\,\delta_{f_{\varepsilon,\delta}(x,v,t)}(d\xi)\,dt.
\end{equation*}
Conversely, integrating the kinetic formulation in $\xi$ recovers the weak equation.  Cutoffs and the finite mass of $q_{\varepsilon,\delta}$ justify this step, so the two formulations agree in this energy class.
}
This is a nonnegative measure on $\mathbb R^{2d}\times\mathbb R\times[0,T]$.  We interpret derivatives of $q_{\varepsilon,\delta}$ distributionally by transferring them to the smooth kernels or test functions.
We derive estimates whose constants depend on the driving signal only through $\|z\|_{C^\beta([0,T];\mathbb R^d)}$, uniformly in the approximation parameters.

For the smooth path $z_\delta$, set
\begin{equation*}
    c_{\delta,t}^\xi
    :=\left(A^{1\,\prime}(\xi)z_\delta^1(t),\ldots,A^{d\,\prime}(\xi)z_\delta^d(t)\right),
    \qquad
    C_{\delta,t}^\xi:=\int_0^t c_{\delta,r}^\xi\,dr,
\end{equation*}
and define
\begin{equation*}
    \Gamma_{\delta,t}^\xi(x,v):=(x+C_{\delta,t}^\xi,v+c_{\delta,t}^\xi,\xi,t).
\end{equation*}
Let $\chi_{\varepsilon,\delta}$ be the kinetic function associated with $f_{\varepsilon,\delta}$ and put
\begin{equation*}
    \bar\chi_{\varepsilon,\delta}(x,v,\xi,t)
    :=\chi_{\varepsilon,\delta}(\Gamma_{\delta,t}^\xi(x,v)).
\end{equation*}
Applying the kinetic formulation of \eqref{eq-approx} with the transformed test functions from Definition~\ref{def:pathwise-kinetic-solution} gives, in the sense of distributions,
\begin{equation}\label{pathwise-kinetic-solution}
    \partial_t\bar\chi_{\varepsilon,\delta}
    =L_\varepsilon\bar\chi_{\varepsilon,\delta}
     { -}\mathcal D_{\xi,\delta}^{\Gamma,*}\bar q_{\varepsilon,\delta},
    \qquad
    L_\varepsilon:=\Delta_v+\varepsilon\Delta_x-v\cdot\nabla_x,
\end{equation}
where $\bar q_{\varepsilon,\delta}$ is the pullback of $q_{\varepsilon,\delta}$ by $\Gamma_{\delta,t}^\xi$ and
\begin{equation*}
    \mathcal D_{\xi,\delta}^{\Gamma}\Phi
    :=\partial_\xi\Phi
      -\nabla_x\Phi\cdot\partial_\xi C_{\delta,t}^\xi
      -\nabla_v\Phi\cdot\partial_\xi c_{\delta,t}^\xi .
\end{equation*}
The source term in \eqref{pathwise-kinetic-solution} is defined by
\begin{equation*}
    \left\langle \mathcal D_{\xi,\delta}^{\Gamma,*}\bar q_{\varepsilon,\delta},\Phi\right\rangle
    =\int_{\mathbb R^{2d+1}\times[0,T]}
    \mathcal D_{\xi,\delta}^{\Gamma}\Phi(x,v,\xi,t)
    \,d\bar q_{\varepsilon,\delta}(x,v,\xi,t).
\end{equation*}
We use this pairing for the transformed kinetic-measure term.

Let $S_t^\varepsilon$ be the semigroup generated by $L_{\varepsilon}$.
{ Following the weak Duhamel argument in \cite[Appendix B]{HWJ25}, applied here to $L_\varepsilon$ and the source term in \eqref{pathwise-kinetic-solution}, we obtain}
\begin{equation}\label{eq: epression for bar chi Duhamel}
     \bar\chi_{\varepsilon,\delta}(t)
     =S_t^\varepsilon\bar\chi_0
      { -}\int_0^tS_{t-s}^\varepsilon
        \mathcal D_{\xi,\delta}^{\Gamma,*}\bar q_{\varepsilon,\delta}(s)\,ds .
\end{equation}
Let $(H^{\varepsilon}_t)_{t\in[0,T]}$ be the heat semigroup generated by $\varepsilon\Delta_x$.  Since convolution in $x$ commutes with the kinetic semigroup, we have
\begin{equation*}
    S_t^\varepsilon=H_t^\varepsilon P_t^{kine}= P_t^{kine} H_t^\varepsilon,
\end{equation*}
where $P_t^{kine}$ is the kinetic semigroup introduced in Section~\ref{sec: kinetic semigroup}.

{
For $0\leq s\leq t\leq T$, set
\begin{align*}
    Z^\delta_{s,t}:=z_\delta(t)-z_\delta(s),
    \quad
    \mathbb Z^\delta_{s,t}:=\int_s^t (z_\delta(r)-z_\delta(s))\,dr.
\end{align*}
For fixed $\xi$, define the translation
\begin{align*}
    (T^{\xi,\delta}_{s,t}h)(x,v)
    :=h\big(x-A'(\xi)\odot(\mathbb Z^\delta_{s,t}-(t-s)Z^\delta_{s,t}),\,v-A'(\xi)\odot Z^\delta_{s,t}\big),
\end{align*}
where $\odot$ denotes componentwise multiplication: for every $a,b\in\mathbb R^d$,
\begin{equation*}
    a\odot b:=(a_1b_1,\ldots,a_db_d).
\end{equation*}

By \eqref{k-semigroup},
\begin{align*}
    (S_{t-s}^\varepsilon h)(x,v)
    &=\int_{\mathbb R^{2d}}
    \big[H_{t-s}^\varepsilon(\Gamma_{t-s}p_{t-s})\big]
    (x-y-(t-s)w,v-w)h(y,w)\,dy\,dw.
\end{align*}
Substituting into \eqref{eq: epression for bar chi Duhamel} and applying the inverse transform, we use the definition of $\mathcal D_{\xi,\delta}^{\Gamma,*}$ to obtain
\begin{align*}
 f_{\varepsilon,\delta}(x,v,t)
 =&\int_{\mathbb R}(S_t^\varepsilon\bar\chi_0(\xi))
       (x-C_{\delta,t}^\xi,v-c_{\delta,t}^\xi)\,d\xi\\
 &-\int_0^t\int_{\mathbb R^{2d+1}}
 \mathcal D_{\xi,\delta}^{\Gamma}
 \Big\{\big[H_{t-s}^\varepsilon(\Gamma_{t-s}p_{t-s})\big]\\
 &
 (x-C_{\delta,t}^\xi-y-(t-s)w,v-c_{\delta,t}^\xi-w)\Big\}
 \,\bar q_{\varepsilon,\delta}(s,dy\,dw\,d\xi)\,ds.
\end{align*}
Here $\mathcal D_{\xi,\delta}^{\Gamma}$ acts in the source variables $(y,w,\xi)$ at time $s$, namely
\begin{equation*}
 \mathcal D_{\xi,\delta}^{\Gamma}
 =\partial_\xi-\partial_\xi C_{\delta,s}^\xi\cdot\nabla_y
                  -\partial_\xi c_{\delta,s}^\xi\cdot\nabla_w.
\end{equation*}
The identities hold in the sense of distributions in $(x,v)$.
To justify integration by parts in $\xi$, we first test against $\varphi\in C_c^\infty(\mathbb R^{2d})$.
Let $\Phi(s,y,w,\xi)$ be the integral of the kernel in the preceding formula against $\varphi(x,v)\,dx\,dv$; since the kernel has unit mass, $|\Phi|\leq\|\varphi\|_{L^\infty(\mathbb R^{2d})}$.
Choose $\rho\in C_c^\infty(\mathbb R)$ equal to one on $[-1,1]$ and replace $\Phi$ by $\rho(\xi/R)\Phi$, which has compact support in $\xi$.
It follows from the definition of $\mathcal D_{\xi,\delta}^{\Gamma,*}$ that
\begin{equation*}
 \left\langle\mathcal D_{\xi,\delta}^{\Gamma,*}\bar q_{\varepsilon,\delta},
                  \rho(\xi/R)\Phi\right\rangle
 =\int_{\mathbb R^{2d+1}\times[0,t]}
 \rho(\xi/R)\mathcal D_{\xi,\delta}^{\Gamma}\Phi\,d\bar q_{\varepsilon,\delta}+\frac1R\int_{\mathbb R^{2d+1}\times[0,t]}
 \rho'(\xi/R)\Phi\,d\bar q_{\varepsilon,\delta}.
\end{equation*}
The second term comes from differentiating the cutoff and satisfies
\begin{align*}
 \left|\frac1R\int_{\mathbb R^{2d+1}\times[0,t]}
 \rho'(\xi/R)\Phi\,d\bar q_{\varepsilon,\delta}\right|
 &\leq\frac{\|\rho'\|_{L^\infty(\mathbb R)}
                 \|\varphi\|_{L^\infty(\mathbb R^{2d})}}{R}
 q_{\varepsilon,\delta}(\mathbb R^{2d+1}\times[0,T])\\
 &\longrightarrow0\qquad\text{as }R\to\infty,
\end{align*}
by \eqref{L2}.  Letting $R\to\infty$ removes the cutoff and gives the integration by parts used above.

Since
\begin{align*}
 C_{\delta,t}^\xi-C_{\delta,s}^\xi-(t-s)c_{\delta,s}^\xi
 &=A'(\xi)\odot\mathbb Z^\delta_{s,t},\\
 c_{\delta,t}^\xi-c_{\delta,s}^\xi
 &=A'(\xi)\odot Z^\delta_{s,t},
\end{align*}
the chain rule gives
\begin{align*}
 &\mathcal D_{\xi,\delta}^{\Gamma}
 \Big\{\big[H_{t-s}^\varepsilon(\Gamma_{t-s}p_{t-s})\big]
 (x-C_{\delta,t}^\xi-y-(t-s)w,v-c_{\delta,t}^\xi-w)\Big\}\\
=&-\Big[
   \partial_\xi(C_{\delta,t}^\xi-C_{\delta,s}^\xi-(t-s)c_{\delta,s}^\xi)\cdot\nabla_x
   +\partial_\xi(c_{\delta,t}^\xi-c_{\delta,s}^\xi)\cdot\nabla_v\Big]\\
 &\times\big[H_{t-s}^\varepsilon(\Gamma_{t-s}p_{t-s})\big]
 (x-C_{\delta,t}^\xi-y-(t-s)w,v-c_{\delta,t}^\xi-w)\\
 =&-\Big[(A''(\xi)\odot\mathbb Z^\delta_{s,t})\cdot\nabla_x
                  +(A''(\xi)\odot Z^\delta_{s,t})\cdot\nabla_v\Big]\\
 &\times\big[H_{t-s}^\varepsilon(\Gamma_{t-s}p_{t-s})\big]
 (x-C_{\delta,t}^\xi-y-(t-s)w,v-c_{\delta,t}^\xi-w).
\end{align*}
Changing variables to $y'=y+C_{\delta,s}^\xi$, $w'=w+c_{\delta,s}^\xi$ takes $\bar q_{\varepsilon,\delta}$ to $q_{\varepsilon,\delta}$.  We rename $(y',w')$ as $(y,w)$ and obtain the kernel
\begin{equation*}
 \big[H_{t-s}^\varepsilon(\Gamma_{t-s}p_{t-s})\big]
 \big(x-y-(t-s)w-A'(\xi)\odot\mathbb Z^\delta_{s,t},
                       v-w-A'(\xi)\odot Z^\delta_{s,t}\big).
\end{equation*}
Using the definition of $T_{s,t}^{\xi,\delta}$ and changing variables once more, we have
\begin{align*}
 &\int_{\mathbb R^{2d}}
 \big[H_{t-s}^\varepsilon(\Gamma_{t-s}p_{t-s})\big]
 \big(x-y-(t-s)w-A'(\xi)\odot\mathbb Z^\delta_{s,t},v-w-A'(\xi)\odot Z^\delta_{s,t}\big)h(y,w)\,dy\,dw\\
=&(\Gamma_{t-s}p_{t-s})\ast
                 (\Gamma_{t-s}T_{s,t}^{\xi,\delta}H_{t-s}^\varepsilon h)(x,v).
\end{align*}
Moving the spatial derivatives onto the kernel, we obtain
}
\begin{align}\label{barrho-ep}
 f_{\varepsilon,\delta}(x,v,t)=&\int_{\mathbb{R}}(\Gamma_tp_t)\ast(\Gamma_tT^{\xi,\delta}_{0,t}H^{\varepsilon}_t\bar{\chi}_0(\xi))(x,v)\,d\xi\notag\\
&{ +}\int_{\mathbb{R}}\int^t_0\Big[\Big((A''(\xi)\odot{ \mathbb Z^\delta_{s,t}})\cdot\nabla_x\Big)\Gamma_{t-s}p_{t-s}\Big]\notag\\
&\qquad\qquad\ast(\Gamma_{t-s}T^{\xi,\delta}_{s,t}H^{\varepsilon}_{t-s}q_{\varepsilon,\delta}(s,\xi))(x,v)\,ds\,d\xi\notag\\
&{ +}\int_{\mathbb{R}}\int^t_0\Big[\big((A''(\xi)\odot Z^\delta_{s,t})\cdot\nabla_v\big)\Gamma_{t-s}p_{t-s}\Big]
\ast(\Gamma_{t-s}T^{\xi,\delta}_{s,t}H^{\varepsilon}_{t-s}q_{\varepsilon,\delta}(s,\xi))(x,v)\,ds\,d\xi.
\end{align}
Here $q_{\varepsilon,\delta}(s,\xi)$ denotes the time-$s$ slice of the kinetic measure in $(x,v,\xi)$.  In \eqref{barrho-ep}, the smooth kernels are convolved with this finite measure.

\subsection{Uniform estimates for the regularised equation and existence}\label{sec: Uniform estimates for the regularised equation and existence}

We derive uniform Besov estimates for the energy solutions of \eqref{eq-approx} driven by the smooth paths $z_\delta$.  The constants depend on the path only through its H\"older norm $\|z\|_{C^\beta([0,T];\mathbb R^d)}$.
We first recall an estimate for the kernel $p$ from \cite[Lemma~4.2]{HWJ25}.
\begin{lemma}\label{lem-fractional-kernel-es}
For every $T>0$, $\ell\ge0$, $m,n\in\mN_0$, and $\beta,\gamma\ge0$, there is a constant $C>0$ such that, for all $t\in(0,T]$ and $j\ge-1$,
\begin{align}
    \int_{\mR^{2d}}|x|^\beta|v|^{\gamma}|\nabla^m_x\nabla^n_v\cR_j^{\theta}\Gamma_tp(t,x,v)|dxdv\le C 2^{{(3m+n-3\beta+\gamma)}j}(t^{-\frac{1}{2}}2^{-j})^{\ell}.
\end{align}	
\end{lemma}

We also use the following anisotropic Bernstein inequality, adapted from \cite[Lemma 2.1]{HaoRocknerZhang2026}.

\begin{lemma}\label{Bernstein}
For every $k_1,k_2\in\mN_0$ and $1\le p\le q\le\infty$, there exists a constant $C=C(k_1,k_2,p,q,d)>0$ such that, for every $j\geq-1$,
\begin{align*}
\|\nabla^{k_1}_x\nabla^{k_2}_v\mathcal{R}^{\theta}_jf\|_{L^{q}(\mathbb{R}^{2d})}\leq C2^{j(3k_1+k_2+\frac{4d}{p}-\frac{4d}{q})}\|\mathcal{R}^{\theta}_jf\|_{L^{p}(\mathbb{R}^{2d})}.
\end{align*}
\end{lemma}

\begin{lemma}\label{lem-besov}
Let Assumptions~\ref{ass:A} and \ref{ass:holder-path} hold.
Let $p\in[1,\infty)$ be such that
\begin{align}\label{eq:p-range-besov}
\eta_p:=\frac{2}{p}-4d\left(1-\frac1p\right)>{ \max\{1-2\beta,0\}}.
\end{align}
{
Then, for every
\begin{equation*}
 0<\kappa<\frac2p-4d\left(1-\frac1p\right)-\max\{1-2\beta,0\}
\end{equation*}
and every $\varepsilon,\delta\in(0,1)$, there exists a constant $c\in(0,\infty)$ such that
}
\begin{align}\label{besov-es}
\|f_{\varepsilon,\delta}\|_{L^p([0,T];\mathbf{B}^{\kappa}_{p;\theta}(\mathbb R^{2d}))}
\leq c\left(
\|f_0\|_{L^1(\mathbb{R}^{2d})}
+\|z\|_{C^\beta([0,T];\mathbb R^d)}
\Big\|\int_{\mathbb{R}}{ |A''(\xi)|}q_{\varepsilon,\delta}(\xi)d\xi\Big\|_{L^1([0,T];L^1(\mathbb{R}^{2d}))}\right).
\end{align}
The constant is independent of $\varepsilon,\delta\in(0,1)$, but it may depend on $d,p,\kappa,\beta,T$.
In particular, for $p=1$, the admissible range is $0<\kappa<\min\{2,1+2\beta\}$.
\end{lemma}
\begin{proof}
We use \eqref{barrho-ep} for the smooth path $z_\delta$.  Thanks to \eqref{eq:smooth-approx-z-delta}, the paths $z_\delta$ are uniformly bounded in $C^\beta([0,T];\mathbb R^d)$.  We thus obtain, up to a constant depending only on $T$,
\begin{align}\label{eq:path-increment-bounds}
|Z^\delta_{s,t}|\leq C\|z\|_{C^\beta([0,T];\mathbb R^d)}(t-s)^\beta,
\qquad
|\mathbb Z^\delta_{s,t}|\leq C\|z\|_{C^\beta([0,T];\mathbb R^d)}(t-s)^{1+\beta}.
\end{align}
{
We apply $\mathcal R_j^\theta$ to \eqref{barrho-ep}.  As a Fourier multiplier, it acts on the convolution kernels and commutes with $\nabla_x$ and $\nabla_v$.  Applying Minkowski's inequality in $(y,w,\xi)$ with respect to $q_{\varepsilon,\delta}(s,dy\,dw\,d\xi)$, we obtain, for almost every $s<t$,
\begin{align*}
 &\Bigg\|\int_{\mathbb R^{2d+1}}
 (A''(\xi)\odot\mathbb Z^\delta_{s,t})\cdot
 \big[H_{t-s}^\varepsilon\nabla_x\mathcal R_j^\theta\Gamma_{t-s}p_{t-s}\big]\\
 &\big(x-y-(t-s)w-A'(\xi)\odot\mathbb Z^\delta_{s,t},
                   v-w-A'(\xi)\odot Z^\delta_{s,t}\big)
 \,q_{\varepsilon,\delta}(s,dy\,dw\,d\xi)\Bigg\|_{L^p(\mathbb R^{2d})}\\
 &\leq |\mathbb Z^\delta_{s,t}|
 \int_{\mathbb R^{2d+1}}|A''(\xi)|\\
 &\times\Big\|
 \big[H_{t-s}^\varepsilon\nabla_x\mathcal R_j^\theta\Gamma_{t-s}p_{t-s}\big]
 \big(\cdot-y-(t-s)w-A'(\xi)\odot\mathbb Z^\delta_{s,t},\\
 &\hspace{19em}\cdot-w-A'(\xi)\odot Z^\delta_{s,t}\big)
 \Big\|_{L^p(\mathbb R^{2d})}
 \,q_{\varepsilon,\delta}(s,dy\,dw\,d\xi)\\
 &\quad= |\mathbb Z^\delta_{s,t}|
 \|H_{t-s}^\varepsilon\nabla_x\mathcal R_j^\theta\Gamma_{t-s}p_{t-s}\|_{L^p(\mathbb R^{2d})}
 \int_{\mathbb R^{2d+1}}|A''(\xi)|\,q_{\varepsilon,\delta}(s,dy\,dw\,d\xi)\\
 &\quad\leq |\mathbb Z^\delta_{s,t}|
 \|\nabla_x\mathcal R_j^\theta\Gamma_{t-s}p_{t-s}\|_{L^p(\mathbb R^{2d})}
 \int_{\mathbb R^{2d+1}}|A''(\xi)|\,q_{\varepsilon,\delta}(s,dy\,dw\,d\xi).
\end{align*}
We integrate in $s$, using Minkowski's inequality for the time integral and Young's inequality for the initial term.
Taking $|A''(\xi)\odot\mathbb Z^\delta_{s,t}|\leq|A''(\xi)||\mathbb Z^\delta_{s,t}|$ and the same bound with $Z^\delta_{s,t}$ into account, we obtain
\begin{align*}
\|\mathcal R_j^\theta f_{\varepsilon,\delta}(t)\|_{L^p(\mathbb R^{2d})}
&\leq \|\mathcal R_j^\theta\Gamma_t p_t\|_{L^p(\mathbb R^{2d})}
 \int_{\mathbb R}
 \|\Gamma_tT_{0,t}^{\xi,\delta}H_t^\varepsilon\bar\chi_0(\xi)\|_{L^1(\mathbb R^{2d})}\,d\xi\\
&\quad+\int_0^t|\mathbb Z^\delta_{s,t}|
 \|\nabla_x\mathcal R_j^\theta\Gamma_{t-s}p_{t-s}\|_{L^p(\mathbb R^{2d})}
 \int_{\mathbb R^{2d+1}}|A''(\xi)|
 \,q_{\varepsilon,\delta}(s,dy\,dw\,d\xi)\,ds\\
&\quad+\int_0^t|Z^\delta_{s,t}|
 \|\nabla_v\mathcal R_j^\theta\Gamma_{t-s}p_{t-s}\|_{L^p(\mathbb R^{2d})}
 \int_{\mathbb R^{2d+1}}|A''(\xi)|
 \,q_{\varepsilon,\delta}(s,dy\,dw\,d\xi)\,ds.
\end{align*}
The translations $\Gamma_t$ and $T_{s,t}^{\xi,\delta}$ preserve Lebesgue measure, and $H_t^\varepsilon$ is an $L^1(\mathbb R^{2d})$-contraction.  Thus
\begin{equation*}
 \|\Gamma_tT_{0,t}^{\xi,\delta}H_t^\varepsilon\bar\chi_0(\xi)\|_{L^1(\mathbb R^{2d})}
 \leq\|\bar\chi_0(\xi)\|_{L^1(\mathbb R^{2d})}.
\end{equation*}
The measure terms depend only on the mass of $|A''(\xi)|q_{\varepsilon,\delta}(s)$.
The $L^1(\mathbb R^{2d})$ norm below is that of its $(y,w)$-marginal.  By the canonical form of $q_{\varepsilon,\delta}$, this marginal has the density
\begin{align*}
 &\int_{\mathbb R^{2d+1}}|A''(\xi)|\,q_{\varepsilon,\delta}(s,dy\,dw\,d\xi)\\
 &\quad=\int_{\mathbb R^{2d}}|A''(f_{\varepsilon,\delta}(y,w,s))|
 \big(|\nabla_w f_{\varepsilon,\delta}(y,w,s)|^2
      +\varepsilon|\nabla_y f_{\varepsilon,\delta}(y,w,s)|^2\big)\,dy\,dw\\
 &\quad=\Big\|\int_{\mathbb R}|A''(\xi)|q_{\varepsilon,\delta}(s,\xi)\,d\xi
   \Big\|_{L^1(\mathbb R^{2d})}.
\end{align*}
Taking these bounds and \eqref{eq:path-increment-bounds} into account, we obtain
}
\begin{multline}\label{eq:dyadic-start}
\|\mathcal{R}_j^\theta f_{\varepsilon,\delta}(t)\|_{L^p(\mathbb R^{2d})}\leq \|\mathcal{R}_j^\theta\Gamma_t p_t\|_{L^p(\mathbb R^{2d})} \int_{\mathbb{R}}\|\bar\chi_0(\xi)\|_{L^1(\mathbb R^{2d})}\,d\xi\\
+ C \|z\|_{C^\beta([0,T];\mathbb R^d)}\int_0^t (t-s)^{1+\beta}
\|\nabla_x\mathcal{R}_j^\theta\Gamma_{t-s}p_{t-s}\|_{L^p(\mathbb R^{2d})}
\Big\|\int_{\mathbb{R}}{ |A''(\xi)|}q_{\varepsilon,\delta}(s,\xi)d\xi\Big\|_{L^1(\mathbb R^{2d})}\,ds\\
+ C \|z\|_{C^\beta([0,T];\mathbb R^d)}\int_0^t (t-s)^\beta
\|\nabla_v\mathcal{R}_j^\theta\Gamma_{t-s}p_{t-s}\|_{L^p(\mathbb R^{2d})}
\Big\|\int_{\mathbb{R}}{ |A''(\xi)|}q_{\varepsilon,\delta}(s,\xi)d\xi\Big\|_{L^1(\mathbb R^{2d})}\,ds.
\end{multline}
Since $\int_{\mathbb{R}}\|\bar\chi_0(\xi)\|_{L^1(\mathbb R^{2d})}d\xi=\|f_0\|_{L^1(\mathbb R^{2d})}$, it remains to estimate the kernels.

The kinetic scaling $\theta=(3,1)$ has homogeneous dimension $4d$.  Applying Lemma~\ref{lem-fractional-kernel-es} with $p=1$ in the spatial variables, we obtain, for every $m,n\in\mathbb N_0$ and $\ell\ge0$, a constant $c\in(0,\infty)$ such that
\begin{equation*}
\|\nabla_x^m\nabla_v^n\mathcal R_j^\theta\Gamma_t p_t\|_{L^1(\mathbb R^{2d})}
\leq c 2^{(3m+n)j}\big((t^{-1/2}2^{-j})^\ell\wedge1\big).
\end{equation*}
With the help of Bernstein's inequality with $q=p$, this $L^1(\mathbb R^{2d})$ bound gives the $L^p(\mathbb R^{2d})$ estimates
\begin{align}\label{eq:kernel-Lp-estimates}
\|\mathcal{R}_j^\theta\Gamma_t p_t\|_{L^p(\mathbb R^{2d})}
&\leq c 2^{4d(1-1/p)j}\big((t^{-1/2}2^{-j})^\ell\wedge1\big),
\notag\\
\|\nabla_x\mathcal{R}_j^\theta\Gamma_t p_t\|_{L^p(\mathbb R^{2d})}
&\leq c 2^{(4d(1-1/p)+3)j}\big((t^{-1/2}2^{-j})^\ell\wedge1\big),
\notag\\
\|\nabla_v\mathcal{R}_j^\theta\Gamma_t p_t\|_{L^p(\mathbb R^{2d})}
&\leq c 2^{(4d(1-1/p)+1)j}\big((t^{-1/2}2^{-j})^\ell\wedge1\big).
\end{align}
The elementary dyadic time estimate
\begin{align}\label{eq:time-dyadic-estimate}
\left\|t^a\big((t^{-1/2}2^{-j})^\ell\wedge1\big)\right\|_{L^p(0,T)}
\leq c 2^{-2j(a+1/p)},
\qquad a>-1/p,
\end{align}
follows by splitting the integral into $(0,2^{-2j})$ and $(2^{-2j},T)$, with $\ell$ chosen sufficiently large.

{
We estimate the three terms in \eqref{eq:dyadic-start} separately in $L^p(0,T)$, for $j\geq0$.
For the free term, \eqref{eq:kernel-Lp-estimates} and \eqref{eq:time-dyadic-estimate} with $a=0$ give
\begin{align*}
 \left\|\|\mathcal R_j^\theta\Gamma_t p_t\|_{L^p(\mathbb R^{2d})}
                 \|f_0\|_{L^1(\mathbb R^{2d})}\right\|_{L^p(0,T)}
&\leq c 2^{4d(1-1/p)j}
 \left\|(t^{-1/2}2^{-j})^\ell\wedge1\right\|_{L^p(0,T)}
 \|f_0\|_{L^1(\mathbb R^{2d})}\\
&\leq c 2^{(4d(1-1/p)-2/p)j}\|f_0\|_{L^1(\mathbb R^{2d})}.
\end{align*}
For the $x$-derivative term, we use \eqref{eq:kernel-Lp-estimates} and \eqref{eq:time-dyadic-estimate} with $a=1+\beta$ to obtain
\begin{align*}
 &\Bigg\|\int_0^t(t-s)^{1+\beta}
 \|\nabla_x\mathcal R_j^\theta\Gamma_{t-s}p_{t-s}\|_{L^p(\mathbb R^{2d})}\times
 \Big\|\int_{\mathbb R}|A''(\xi)|q_{\varepsilon,\delta}(s,\xi)\,d\xi
 \Big\|_{L^1(\mathbb R^{2d})}\,ds\Bigg\|_{L^p(0,T)}\\
\leq&
 \left\|t^{1+\beta}\|\nabla_x\mathcal R_j^\theta\Gamma_t p_t\|_{L^p(\mathbb R^{2d})}
 \right\|_{L^p(0,T)}
 \Big\|\int_{\mathbb R}|A''(\xi)|q_{\varepsilon,\delta}(\xi)\,d\xi
 \Big\|_{L^1(0,T;L^1(\mathbb R^{2d}))}\\
\leq &c
 2^{(4d(1-1/p)+3)j}\,2^{-2j(1+\beta+1/p)}
 \Big\|\int_{\mathbb R}|A''(\xi)|q_{\varepsilon,\delta}(\xi)\,d\xi
 \Big\|_{L^1(0,T;L^1(\mathbb R^{2d}))}\\
=&
c 2^{(4d(1-1/p)-2/p+1-2\beta)j}
 \Big\|\int_{\mathbb R}|A''(\xi)|q_{\varepsilon,\delta}(\xi)\,d\xi
 \Big\|_{L^1(0,T;L^1(\mathbb R^{2d}))}.
\end{align*}
For the $v$-derivative term, using $a=\beta$ in the same argument gives that
\begin{align*}
 &\Bigg\|\int_0^t(t-s)^\beta
 \|\nabla_v\mathcal R_j^\theta\Gamma_{t-s}p_{t-s}\|_{L^p(\mathbb R^{2d})}\times
 \Big\|\int_{\mathbb R}|A''(\xi)|q_{\varepsilon,\delta}(s,\xi)\,d\xi
 \Big\|_{L^1(\mathbb R^{2d})}\,ds\Bigg\|_{L^p(0,T)}\\
\leq&
 \left\|t^\beta\|\nabla_v\mathcal R_j^\theta\Gamma_t p_t\|_{L^p(\mathbb R^{2d})}
 \right\|_{L^p(0,T)}
 \Big\|\int_{\mathbb R}|A''(\xi)|q_{\varepsilon,\delta}(\xi)\,d\xi
 \Big\|_{L^1(0,T;L^1(\mathbb R^{2d}))}\\
\leq& c
 2^{(4d(1-1/p)+1)j}\,2^{-2j(\beta+1/p)}
 \Big\|\int_{\mathbb R}|A''(\xi)|q_{\varepsilon,\delta}(\xi)\,d\xi
 \Big\|_{L^1(0,T;L^1(\mathbb R^{2d}))}\\
=&c
 2^{(4d(1-1/p)-2/p+1-2\beta)j}
 \Big\|\int_{\mathbb R}|A''(\xi)|q_{\varepsilon,\delta}(\xi)\,d\xi
 \Big\|_{L^1(0,T;L^1(\mathbb R^{2d}))}.
\end{align*}
Multiplying the last two bounds by their common factor $C\|z\|_{C^\beta([0,T];\mathbb R^d)}$ and adding the free-term bound, we obtain
}
\begin{align}\label{eq:dyadic-final-bound}
\|\mathcal{R}_j^\theta f_{\varepsilon,\delta}\|_{L^p(0,T;L^p(\mathbb R^{2d}))}
&\leq c 2^{(4d(1-1/p)-2/p)j}\|f_0\|_{L^1(\mathbb R^{2d})}
\notag\\
&\quad +c\|z\|_{C^\beta([0,T];\mathbb R^d)} 2^{(4d(1-1/p)-2/p+1-2\beta)j}
\Big\|\int_{\mathbb{R}}{ |A''(\xi)|}q_{\varepsilon,\delta}(\xi)d\xi\Big\|_{L^1(0,T;L^1(\mathbb R^{2d}))}.
\end{align}
{
The two derivative terms have the same frequency exponent.  Comparing it with the exponent of the free term, we have
\begin{align*}
 &\max\Big\{4d(1-1/p)-\frac2p,\,
             4d(1-1/p)-\frac2p+1-2\beta\Big\}\\
=&4d(1-1/p)-\frac2p+\max\{1-2\beta,0\}.
\end{align*}
It follows that the derivative terms give the larger exponent when $\beta<1/2$, the free term gives it when $\beta>1/2$, and the exponents agree when $\beta=1/2$.
For $j\geq0$, both frequency factors in \eqref{eq:dyadic-final-bound} are bounded by $2^{(4d(1-1/p)-2/p+\max\{1-2\beta,0\})j}$.
After multiplication by $2^{\kappa j}$, summability therefore requires
\begin{equation*}
 \kappa+4d(1-1/p)-\frac2p+\max\{1-2\beta,0\}<0.
\end{equation*}
Equivalently, the range of $\kappa$ is
}
\begin{align*}
0<\kappa<\min\Big\{\eta_p,\,\eta_p-(1-2\beta)\Big\},
\qquad
\eta_p=\frac2p-4d\left(1-\frac1p\right).
\end{align*}
The first restriction controls the free term and the second the two kinetic-measure terms.  {
Multiplying \eqref{eq:dyadic-final-bound} by $2^{\kappa j}$ gives the summable factors $2^{-(\eta_p-\kappa)j}$ and $2^{-(\eta_p-1+2\beta-\kappa)j}$.  The inequality
\begin{equation*}
\|f_{\varepsilon,\delta}\|_{L^p(0,T;\mathbf B^\kappa_{p;\theta}(\mathbb R^{2d}))}
\leq\sum_{j=-1}^{\infty}2^{\kappa j}
\|\mathcal R_j^\theta f_{\varepsilon,\delta}\|_{L^p(0,T;L^p(\mathbb R^{2d}))}
\end{equation*}
then yields \eqref{besov-es}.  For the low-frequency block $j=-1$, we use Young's inequality and the $L^1(\mathbb R^{2d})$ contraction of the regularised equation.
}
\end{proof}

\begin{corollary}\label{cor-besov}
{ Let $p$ and $\kappa$ be in the ranges specified in Lemma~\ref{lem-besov}.}
Under the assumptions of Lemma \ref{lem-besov}, for every cutoff function $\chi \in C^\infty_c(\mathbb{R}^{2d})$,
\begin{align}\label{0425:02-cor}
\sup_{\varepsilon,\delta\in(0,1)}
\| f_{\varepsilon,\delta} \chi \|_{L^1([0,T]; \mathbf{B}^\kappa_{1;\theta}(\mathbb R^{2d}))}
\leq& C(\chi)\Big(\|f_0\|_{L^1(\mathbb{R}^{2d})}\notag\\
&+\|z\|_{C^\beta([0,T];\mathbb R^d)}
\sup_{\varepsilon,\delta\in(0,1)}
\Big\|\int_{\mathbb{R}}{ |A''(\xi)|}q_{\varepsilon,\delta}(\xi)d\xi
\Big\|_{L^1([0,T];L^1(\mathbb{R}^{2d}))}\Big).
\end{align}
\end{corollary}
\begin{proof}
Let $p$ be as in Lemma \ref{lem-besov}. Multiplication by a smooth compactly supported function is continuous on anisotropic Besov spaces.  Using also the embedding of $L^p(\operatorname{supp}\chi)$ into $L^1(\operatorname{supp}\chi)$, we have that
$$
\| f_{\varepsilon,\delta} \chi \|_{L^1([0,T] ; \mathbf{B}^\kappa_{1;\theta}(\mathbb R^{2d}))}
\le C(T,\chi)
\| f_{\varepsilon,\delta} \|_{L^p([0,T]; \mathbf{B}^\kappa_{p;\theta}(\mathbb R^{2d}))}.
$$
The conclusion follows from \eqref{besov-es}.
\end{proof}

For the time-regularity estimates, we first derive an $L^2(\mathbb R^{2d})$ bound for the energy solutions of \eqref{eq-approx}.
\begin{lemma}\label{L2-es}
Let $f_{\varepsilon,\delta}$ be the nonnegative energy solution of \eqref{eq-approx} with initial datum $f_0\in L^1(\mathbb R^{2d})\cap L^2(\mathbb R^{2d})$.  Then, for every $t\in[0,T]$,
\begin{align}\label{L2}
    \|f_{\varepsilon,\delta}(t)\|_{L^2(\mathbb{R}^{2d})}^2
    +2\int_0^t\|\nabla_v f_{\varepsilon,\delta}(s)\|_{L^2(\mathbb{R}^{2d})}^2\,ds
    +2\varepsilon\int_0^t\|\nabla_x f_{\varepsilon,\delta}(s)\|_{L^2(\mathbb{R}^{2d})}^2\,ds
    \leq \|f_0\|_{L^2(\mathbb{R}^{2d})}^2 .
\end{align}
In particular, the estimate is uniform in $\varepsilon,\delta\in(0,1)$.
\end{lemma}
\begin{proof}
For the smooth path $z_\delta$, equation \eqref{eq-approx} reads
\begin{equation*}
    \partial_t f_{\varepsilon,\delta}
    =(\Delta_v+\varepsilon\Delta_x-v\cdot\nabla_x)f_{\varepsilon,\delta}
    -\sum_{i=1}^d \partial_{v_i}A^i(f_{\varepsilon,\delta})\,\dot z_\delta^i(t).
\end{equation*}
The following calculation is justified by applying the renormalised formulation to smooth quadratic truncations with uniformly bounded second derivatives and then passing to the quadratic entropy.  The energy bounds and the boundedness of $A'$ justify this passage.  To handle the unbounded transport field $v\cdot\nabla_x$, we first localise the calculation.
For $R>0$, choose $\alpha_R\in C_c^\infty(\mathbb{R}^d)$ analogous to the cutoff function $\psi_R$ from the uniqueness proof \eqref{eq: definition of rescaled cutoff function psi R}:
\begin{equation*}
    \alpha_R(x)=1 \text{ if } |x|\leq R, \quad \alpha_R(x)=0 \text{ if } |x|\geq 2R,
\end{equation*}
with a smooth transition on $R\leq |x| \leq 2R$ satisfying, for every $x\in\mathbb{R}^d$ and a constant $c\in(0,\infty)$,
\begin{equation}\label{eq: derivative of cutoff function alpha R}
    |\nabla\alpha_R(x)|\leq \frac{c}{R}\mathbf 1_{\{R\leq |x| \leq 2R\}}, \quad |\Delta\alpha_R(x)|\leq \frac{c}{R^2}\mathbf 1_{\{R\leq |x| \leq 2R\}}.
\end{equation}
For $R_1,R_2\geq 0$, set $\alpha_{R_1,R_2}(x,v):=\alpha_{R_1}(x)\alpha_{R_2}(v)$ to localise in both $x$ and $v$.

{
Testing the equation against $2\alpha_{R_1,R_2}f_{\varepsilon,\delta}$, with the diffusion derivatives transferred onto $\alpha_{R_1,R_2}f_{\varepsilon,\delta}$, gives
\begin{align}\label{eq: first expression for l2 estimate}
    \frac{d}{dt}\int_{\mathbb R^{2d}}\alpha_{R_1,R_2}f_{\varepsilon,\delta}^2\,dx\,dv\notag=&-2\int_{\mathbb R^{2d}}\alpha_{R_1,R_2}
    \big(|\nabla_v f_{\varepsilon,\delta}|^2
         +\varepsilon|\nabla_x f_{\varepsilon,\delta}|^2\big)\,dx\,dv\notag\\
    &-2\int_{\mathbb R^{2d}}\alpha_{R_1}f_{\varepsilon,\delta}
    \nabla\alpha_{R_2}\cdot\nabla_v f_{\varepsilon,\delta}\,dx\,dv\notag\\
    &-2\varepsilon\int_{\mathbb R^{2d}}\alpha_{R_2}f_{\varepsilon,\delta}
    \nabla\alpha_{R_1}\cdot\nabla_x f_{\varepsilon,\delta}\,dx\,dv\notag\\
    &-2\int_{\mathbb R^{2d}}\alpha_{R_1,R_2}f_{\varepsilon,\delta}
    v\cdot\nabla_x f_{\varepsilon,\delta}\,dx\,dv\notag\\
    &-2\sum_{i=1}^d\dot z_\delta^i(t)
    \int_{\mathbb R^{2d}}\alpha_{R_1,R_2}f_{\varepsilon,\delta}
    \partial_{v_i}A^i(f_{\varepsilon,\delta})\,dx\,dv.
\end{align}
}
For the kinetic transport, we have
\begin{align*}
    &-2\int_{\mathbb R^{2d}}\alpha_{R_1,R_2}f_{\varepsilon,\delta} v\cdot\nabla_x f_{\varepsilon,\delta}\,dx\,dv=\int_{\mathbb R^{2d}}\alpha_{R_2} f_{\varepsilon,\delta}^2\nabla\alpha_{R_1}\cdot v\,dx\,dv.
\end{align*}
For the path-dependent transport, the chain rule gives that
\begin{equation*}
    f_{\varepsilon,\delta}\partial_{v_i}A^i(f_{\varepsilon,\delta})
    ={\partial_{v_i}\left(\int_0^{f_{\varepsilon,\delta}}r(A^i)'(r)\,dr\right)}.
\end{equation*}
Hence
\begin{align*}
    &-2\sum_{i=1}^d\dot z_\delta^i(t)
    \int_{\mathbb R^{2d}}\alpha_{R_1,R_2}f_{\varepsilon,\delta}
    \partial_{v_i}A^i(f_{\varepsilon,\delta})\,dx\,dv=2\sum_{i=1}^d\dot z_\delta^i(t)
    \int_{\mathbb R^{2d}}\alpha_{R_1}\partial_{v_i}\alpha_{R_2}
    {\left(\int_0^{f_{\varepsilon,\delta}}r(A^i)'(r)\,dr\right)}\,dx\,dv.
\end{align*}
Integrating \eqref{eq: first expression for l2 estimate} in time gives
\begin{multline}\label{eq: second expression for l2 estimate}
    \int_{\mathbb R^{2d}}\alpha_{R_1,R_2}f_{\varepsilon,\delta}^2(t)\,dx\,dv
    +2\int_0^t\int_{\mathbb R^{2d}}\alpha_{R_1,R_2}|\nabla_v f_{\varepsilon,\delta}|^2\,dx\,dv\,ds\\
    +2\varepsilon\int_0^t\int_{\mathbb R^{2d}}\alpha_{R_1,R_2}|\nabla_x f_{\varepsilon,\delta}|^2\,dx\,dv\,ds
    =\int_{\mathbb R^{2d}}\alpha_{R_1,R_2} f_0^2\,dx\,dv+ I_{t,R_1,R_2}^{cut},
\end{multline}
where $I_{t,R_1,R_2}^{cut}$ collects the derivatives of $\alpha_{R_1,R_2}$,
\begin{align*}
    I_{t,R_1,R_2}^{cut}
    &=-2\int_0^t\int_{\mathbb R^{2d}}\alpha_{R_1} f_{\varepsilon,\delta}
      \nabla\alpha_{R_2}\cdot\nabla_v f_{\varepsilon,\delta}\,dx\,dv\,ds\\
    &\quad-2\varepsilon\int_0^t\int_{\mathbb R^{2d}}\alpha_{R_2} f_{\varepsilon,\delta}
      \nabla\alpha_{R_1}\cdot\nabla_x f_{\varepsilon,\delta}\,dx\,dv\,ds\\
    &\quad+\int_0^t\int_{\mathbb R^{2d}}\alpha_{R_2} f_{\varepsilon,\delta}^2
      \nabla\alpha_{R_1}\cdot v\,dx\,dv\,ds\\
    &\quad+2\sum_{i=1}^d\int_0^t\dot z_\delta^i(s)
      \int_{\mathbb R^{2d}}\alpha_{R_1}\partial_{v_i}\alpha_{R_2}
      {\left(\int_0^{f_{\varepsilon,\delta}}r(A^i)'(r)\,dr\right)}\,dx\,dv\,ds.
\end{align*}
By \eqref{eq: derivative of cutoff function alpha R} and Cauchy's inequality, the first three terms vanish as $R_1\to\infty$ and then $R_2\to\infty$.  The last term is the boundary flux produced by integration by parts in $v$.  After letting $R_1\to\infty$, its support lies in $\{R_2\leq |v|\leq2R_2\}$, and there exists a constant $c\in(0,\infty)$ such that
\begin{equation*}
\left|\int_{\mathbb R^{2d}}\partial_{v_i}\alpha_{R_2}
 {\left(\int_0^{f_{\varepsilon,\delta}}r(A^i)'(r)\,dr\right)}\,dx\,dv\right|
\leq c R_2^{-1}
\int_{\{(x,v)\in\mathbb R^{2d}:R_2\leq |v|\leq2R_2\}} |f_{\varepsilon,\delta}|^2\,dx\,dv,
\end{equation*}
since {$\left|\int_0^r u(A^i)'(u)\,du\right|\leq\frac12\|(A^i)'\|_{L^\infty(\mathbb R)}|r|^2$}.  Thus the boundary term vanishes as the cutoff is removed, recovering the cancellation for compactly supported approximations.  We conclude that
\begin{equation*}
    \lim_{R_2\to\infty}\lim_{R_1\to\infty}|I_{t,R_1,R_2}^{cut}|=0.
\end{equation*}
Letting the cutoffs tend to one in \eqref{eq: second expression for l2 estimate} gives \eqref{L2}.
\end{proof}

\begin{lemma}\label{lem-weighted-kinetic-measure}
Let Assumption~\ref{ass:A} hold, and let $f_{\varepsilon,\delta}$ be the nonnegative energy solution of \eqref{eq-approx} with initial datum $f_0\in L^1(\mathbb R^{2d})\cap L^2(\mathbb R^{2d})$.  Let $q_{\varepsilon,\delta}$ be the canonical kinetic measure associated with the parabolic part of \eqref{eq-approx}, namely
\begin{equation}\label{eq:canonical-q-eps-delta}
    q_{\varepsilon,\delta}
    =
    \delta_{\xi=f_{\varepsilon,\delta}}
    \left(|\nabla_v f_{\varepsilon,\delta}|^2
    +\varepsilon|\nabla_x f_{\varepsilon,\delta}|^2\right).
\end{equation}
Then
\begin{equation}\label{eq:weighted-q-estimate}
    \sup_{\varepsilon,\delta\in(0,1)}
    \left\|\int_{\mathbb R}|A''(\xi)|q_{\varepsilon,\delta}(\xi)\,d\xi
    \right\|_{L^1([0,T];L^1(\mathbb R^{2d}))}
    \leq
    \frac12\|A''\|_{L^\infty(\mathbb R)}\|f_0\|_{L^2(\mathbb R^{2d})}^2 .
\end{equation}
\end{lemma}
\begin{proof}
{ By \eqref{eq:canonical-q-eps-delta},}
\begin{align*}
    \left\|\int_{\mathbb R}|A''(\xi)|q_{\varepsilon,\delta}(\xi)\,d\xi
    \right\|_{L^1([0,T];L^1(\mathbb R^{2d}))}
    &=
    \int_0^T\int_{\mathbb R^{2d}}
    |A''(f_{\varepsilon,\delta})|
    \left(|\nabla_v f_{\varepsilon,\delta}|^2
    +\varepsilon|\nabla_x f_{\varepsilon,\delta}|^2\right)\,dx\,dv\,dt\\
    &\leq
    \|A''\|_{L^\infty(\mathbb R)}
    \int_0^T
    \left(\|\nabla_v f_{\varepsilon,\delta}(t)\|_{L^2(\mathbb R^{2d})}^2
    +\varepsilon\|\nabla_x f_{\varepsilon,\delta}(t)\|_{L^2(\mathbb R^{2d})}^2\right)\,dt .
\end{align*}
The estimate \eqref{L2} gives
\begin{equation*}
    \int_0^T
    \left(\|\nabla_v f_{\varepsilon,\delta}(t)\|_{L^2(\mathbb R^{2d})}^2
    +\varepsilon\|\nabla_x f_{\varepsilon,\delta}(t)\|_{L^2(\mathbb R^{2d})}^2\right)\,dt
    \leq \frac12\|f_0\|_{L^2(\mathbb R^{2d})}^2,
\end{equation*}
which proves \eqref{eq:weighted-q-estimate}.
\end{proof}

\begin{lemma}\label{lem-uniform-time-regularity}
{
Fix an integer $m_*>2d+3$.
}
Let Assumptions~\ref{ass:A} and \ref{ass:holder-path} hold.  For every $\gamma\in(0,\beta\wedge\frac12)$ and any cut-off function $\chi \in C_c^\infty(\mathbb{R}^{2d})$,
\begin{align}\label{0521:05}
    \sup_{\varepsilon,\delta\in(0,1)}
    \|f_{\varepsilon,\delta} \chi\|_{W^{\gamma, 1}([0, T]; \bB^{-{ m_*}}_{2;\theta}(\mathbb R^{2d}))}
    \leq C\big(f_0,T,\chi,\|z\|_{C^\beta([0,T];\mathbb R^d)},{ m_*,\|A'\|_{L^\infty(\mathbb R)},}\|A''\|_{L^\infty(\mathbb R)}\big).
\end{align}
\end{lemma}
\begin{proof}
We use tests transported along the characteristics of $z_\delta$ to control the term with $\dot z_\delta$, whose total variation is not uniformly bounded as $\delta\to0$.

Let $\varphi\in C_c^\infty(\mathbb R^{2d})$ with
$\|\varphi\|_{\bB^{{ m_*}}_{2;\theta}(\mathbb R^{2d})}\leq1$.  We test the kinetic formulation for $f_{\varepsilon,\delta}$.  For $0\leq s<t\leq T$ and a cutoff $\rho_R\in C_c^\infty(\mathbb R_\xi)$ with $\rho_R=1$ on $[-R,R]$, recall that 
\begin{equation*}
    Z^\delta_{r,t}=z_\delta(t)-z_\delta(r),
    \qquad
    \mathbb Z^\delta_{r,t}=\int_r^t(z_\delta(\ell)-z_\delta(r))\,d\ell, 
\end{equation*}
define
\begin{equation*}
    \Psi_{r,t}^{\delta,R}(x,v,\xi)
    :={(\chi\varphi)}\big(x+(t-r)v+A'(\xi)\odot \mathbb Z^\delta_{r,t},
               v+A'(\xi)\odot Z^\delta_{r,t}\big)\rho_R(\xi),
    \qquad r\in[s,t].
\end{equation*}
This test function follows the backward flow of
$(v,A'(\xi)\odot\dot z_\delta)$.  Since
\begin{equation*}
    \partial_r Z^\delta_{r,t}=-\dot z_\delta(r),
    \qquad
    \partial_r \mathbb Z^\delta_{r,t}=-(t-r)\dot z_\delta(r),
\end{equation*}
differentiation gives
\begin{equation}\label{eq:adjoint-test-cancellation}
    \partial_r\Psi_{r,t}^{\delta,R}
    +v\cdot\nabla_x\Psi_{r,t}^{\delta,R}
    +(A'(\xi)\odot\dot z_\delta(r))\cdot\nabla_v\Psi_{r,t}^{\delta,R}=0.
\end{equation}
{
The time-dependent weak formulation on $[s,t]$, before applying \eqref{eq:adjoint-test-cancellation}, gives
\begin{align*}
 &\int_{\mathbb R}\langle\chi_{\varepsilon,\delta}(t,\xi),
                         \chi\varphi\rho_R(\xi)\rangle\,d\xi
 -\int_{\mathbb R}\langle\chi_{\varepsilon,\delta}(s,\xi),
                         \Psi_{s,t}^{\delta,R}(\cdot,\cdot,\xi)\rangle\,d\xi\\
 =&\int_s^t\int_{\mathbb R^{2d+1}}\chi_{\varepsilon,\delta}
 \Big[\partial_r\Psi_{r,t}^{\delta,R}+v\cdot\nabla_x\Psi_{r,t}^{\delta,R}
 +(A'(\xi)\odot\dot z_\delta(r))\cdot\nabla_v\Psi_{r,t}^{\delta,R}\Big]
 \,dx\,dv\,d\xi\,dr\\
 &+\int_s^t\int_{\mathbb R^{2d+1}}\chi_{\varepsilon,\delta}
          (\Delta_v+\varepsilon\Delta_x)\Psi_{r,t}^{\delta,R}
          \,dx\,dv\,d\xi\,dr-\int_{\mathbb R^{2d+1}\times(s,t)}
          \partial_\xi\Psi_{r,t}^{\delta,R}(x,v,\xi)
          \,dq_{\varepsilon,\delta}(x,v,\xi,r).
\end{align*}

It follows from \eqref{eq:adjoint-test-cancellation} that the first integral on the right vanishes.
For the diffusion integral, integration by parts in $(x,v)$ and the identity
\begin{equation*}
 \nabla_{x,v}\chi_{\varepsilon,\delta}
 =\delta_{\xi=f_{\varepsilon,\delta}}\nabla_{x,v}f_{\varepsilon,\delta}
\end{equation*}
give
\begin{align*}
 &\int_{\mathbb R}\langle\chi_{\varepsilon,\delta}(t,\xi),
                         \chi\varphi\rho_R(\xi)\rangle\,d\xi
 -\int_{\mathbb R}\langle\chi_{\varepsilon,\delta}(s,\xi),
                         \Psi_{s,t}^{\delta,R}(\cdot,\cdot,\xi)\rangle\,d\xi\\
=&-\int_s^t\int_{\mathbb R^{2d}}
 \nabla_v f_{\varepsilon,\delta}(x,v,r)\cdot
 (\nabla_v\Psi_{r,t}^{\delta,R})(x,v,f_{\varepsilon,\delta}(x,v,r))
 \,dx\,dv\,dr\\
 &-\varepsilon\int_s^t\int_{\mathbb R^{2d}}
 \nabla_x f_{\varepsilon,\delta}(x,v,r)\cdot
 (\nabla_x\Psi_{r,t}^{\delta,R})(x,v,f_{\varepsilon,\delta}(x,v,r))
 \,dx\,dv\,dr\\
 &-\int_{\mathbb R^{2d+1}\times(s,t)}
 \partial_\xi\Psi_{r,t}^{\delta,R}(x,v,\xi)
 \,dq_{\varepsilon,\delta}(x,v,\xi,r).
\end{align*}
Choose $\rho_R(\xi)=\rho(\xi/R)$, with $\rho=1$ on $[-1,1]$.  In the last integral, the term containing $\partial_\xi\rho_R$ is bounded by $C R^{-1}q_{\varepsilon,\delta}(\mathbb R^{2d}\times\mathbb R\times[0,T])$ and vanishes by \eqref{L2}.  Write $\Psi_{r,t}^{\delta}$ for the test without $\rho_R$.  Letting $R\to\infty$ gives
}
\begin{align}\label{eq:time-reg-holder-test}
    \langle f_{\varepsilon,\delta}(t)-f_{\varepsilon,\delta}(s),{\chi\varphi}\rangle
    =\int_{\mathbb R}\left\langle
    \chi_{\varepsilon,\delta}(s,\xi),
    \Psi_{s,t}^{\delta}( \cdot,\cdot,\xi)-{\chi\varphi}
    \right\rangle\,d\xi+{ \mathcal D_{s,t}^{\varepsilon,\delta}(\chi\varphi)}
    +\mathcal Q_{s,t}^{\varepsilon,\delta}({\chi\varphi}),
\end{align}
{
where spatial derivatives are taken at fixed $\xi$ before evaluating at $\xi=f_{\varepsilon,\delta}(x,v,r)$.
Using $\nabla_{x,v}\chi_{\varepsilon,\delta}=\delta_{\xi=f_{\varepsilon,\delta}}\nabla_{x,v}f_{\varepsilon,\delta}$, we write the diffusion term as
\begin{align*}
\mathcal D_{s,t}^{\varepsilon,\delta}(\chi\varphi)
:=-\int_s^t\int_{\mathbb R^{2d}}\Big[&
\nabla_v f_{\varepsilon,\delta}(x,v,r)\cdot
(\nabla_v\Psi_{r,t}^{\delta})(x,v,f_{\varepsilon,\delta}(x,v,r))\\
&+\varepsilon\nabla_x f_{\varepsilon,\delta}(x,v,r)\cdot
(\nabla_x\Psi_{r,t}^{\delta})(x,v,f_{\varepsilon,\delta}(x,v,r))\Big]\,dx\,dv\,dr.
\end{align*}
The measure term is
}
\begin{equation*}
    \mathcal Q_{s,t}^{\varepsilon,\delta}({\chi\varphi})
    :=-\int_s^t\int_{\mathbb R}
    \left\langle q_{\varepsilon,\delta}(r,\xi),
    \partial_\xi\Psi_{r,t}^{\delta}(\cdot,\cdot,\xi)\right\rangle\,d\xi\,dr .
\end{equation*}
{
Thanks to the boundedness of $A'$, the transported tests have spatial support in a common compact set, uniformly in $r,t,\xi,\delta$.  Using $\mathbf B^{m_*}_{2;\theta}(\mathbb R^{2d})\hookrightarrow W^{1,\infty}(\mathbb R^{2d})$ for $m_*>2d+3$ and $\theta=(3,1)$, we bound their spatial first derivatives by $C_\chi\|\varphi\|_{\mathbf B^{m_*}_{2;\theta}(\mathbb R^{2d})}$.  The constants may also depend on $T,m_*,\|A'\|_{L^\infty(\mathbb R)}$ and the H\"older bound for $z$.
}

It follows from \eqref{eq:smooth-approx-z-delta} that $z_\delta$ is uniformly bounded in $C^\beta([0,T];\mathbb R^d)$.  We thus have
\begin{equation*}
    |Z^\delta_{s,t}|\leq C\|z\|_{C^\beta([0,T];\mathbb R^d)} |t-s|^\beta,
    \qquad
    |\mathbb Z^\delta_{s,t}|\leq C\|z\|_{C^\beta([0,T];\mathbb R^d)} |t-s|^{1+\beta}.
\end{equation*}
Since ${\chi\varphi}$ is compactly supported, the additional deterministic shift $(t-s)v$ is bounded by $C_\chi |t-s|$ on the support of the transported tests.  {
Using the mean value theorem on this compact set and the first-derivative bound, we obtain
}
\begin{equation*}
    \left|\int_{\mathbb R}\left\langle
    \chi_{\varepsilon,\delta}(s,\xi),
    \Psi_{s,t}^{\delta}(\cdot,\cdot,\xi)-{\chi\varphi}
    \right\rangle\,d\xi\right|
    \leq C_\chi\|f_{\varepsilon,\delta}(s)\|_{L^2(\mathbb R^{2d})}
        \big(|t-s|+\|z\|_{C^\beta([0,T];\mathbb R^d)} |t-s|^\beta\big)
        \|\varphi\|_{\bB^{{ m_*}}_{2;\theta}(\mathbb R^{2d})} .
\end{equation*}
For the kinetic-measure remainder, we compute
\begin{align*}
    \partial_\xi\Psi_{r,t}^{\delta}(x,v,\xi)
    =&{\nabla_x(\chi\varphi)}\big(x+(t-r)v+A'(\xi)\odot \mathbb Z^\delta_{r,t},
               v+A'(\xi)\odot Z^\delta_{r,t}\big)\cdot
      \big(A''(\xi)\odot \mathbb Z^\delta_{r,t}\big)\\
    &+{\nabla_v(\chi\varphi)}\big(x+(t-r)v+A'(\xi)\odot \mathbb Z^\delta_{r,t},
               v+A'(\xi)\odot Z^\delta_{r,t}\big)\cdot
      \big(A''(\xi)\odot Z^\delta_{r,t}\big).
\end{align*}
Consequently,
\begin{equation*}
    |\mathcal Q_{s,t}^{\varepsilon,\delta}({\chi\varphi})|
    \leq C_\chi\|\varphi\|_{\bB^{{ m_*}}_{2;\theta}(\mathbb R^{2d})}\|z\|_{C^\beta([0,T];\mathbb R^d)}
    \int_s^t |t-r|^\beta
    \left\|\int_{\mathbb R}|A''(\xi)|q_{\varepsilon,\delta}(r,\xi)\,d\xi
    \right\|_{L^1(\mathbb R^{2d})}\,dr .
\end{equation*}
{
For the diffusion part, we use the common compact support and Cauchy--Schwarz to see that
\begin{align*}
|\mathcal D_{s,t}^{\varepsilon,\delta}(\chi\varphi)|
&\leq C_\chi\|\varphi\|_{\mathbf B^{m_*}_{2;\theta}(\mathbb R^{2d})}
\int_s^t\left(\|\nabla_vf_{\varepsilon,\delta}(r)\|_{L^2(\mathbb R^{2d})}
 +\varepsilon\|\nabla_xf_{\varepsilon,\delta}(r)\|_{L^2(\mathbb R^{2d})}\right)\,dr\\
&\leq C_\chi\|f_0\|_{L^2(\mathbb R^{2d})}\|\varphi\|_{\mathbf B^{m_*}_{2;\theta}(\mathbb R^{2d})}|t-s|^{1/2},
\end{align*}
by \eqref{L2} and $\varepsilon\leq1$.  We pass to the negative Besov norm using normalised dyadic tests.  Their $\mathbf B^{m_*}_{2;\theta}(\mathbb R^{2d})$ norm in block $j$ is bounded by $C2^{m_*j}$ times their $L^2(\mathbb R^{2d})$ norm.  Combining these bounds, we obtain
}
\begin{align*}
    \|f_{\varepsilon,\delta}(t)\chi-f_{\varepsilon,\delta}(s)\chi\|_{\bB^{-{ m_*}}_{2;\theta}(\mathbb R^{2d})}
    &\leq C\big(f_0,T,\chi,\|z\|_{C^\beta([0,T];\mathbb R^d)}\big)
    \left(|t-s|^\beta+|t-s|^{1/2}\right)
    \\
    &\quad +C_\chi\|z\|_{C^\beta([0,T];\mathbb R^d)}
    \int_s^t |t-r|^\beta
    \left\|\int_{\mathbb R}|A''(\xi)|q_{\varepsilon,\delta}(r,\xi)\,d\xi
    \right\|_{L^1(\mathbb R^{2d})}\,dr .
\end{align*}
Since $\gamma<\beta\wedge\frac12$, integration over $0\leq s<t\leq T$ gives a finite fractional Sobolev seminorm in time.  With the help of Fubini's theorem, we obtain for the last term
{
\begin{align*}
 &\int_0^T\int_0^t\frac{1}{|t-s|^{1+\gamma}}
 \int_s^t|t-r|^\beta
 \Big\|\int_{\mathbb R}|A''(\xi)|q_{\varepsilon,\delta}(r,\xi)\,d\xi
 \Big\|_{L^1(\mathbb R^{2d})}\,dr\,ds\,dt\\
 &\qquad\leq C_{\beta,\gamma,T}
 \Big\|\int_{\mathbb R}|A''(\xi)|q_{\varepsilon,\delta}(\xi)\,d\xi
 \Big\|_{L^1(0,T;L^1(\mathbb R^{2d}))}.
\end{align*}
}
Combining this with the $L^1([0,T];\bB^{-{ m_*}}_{2;\theta}(\mathbb R^{2d}))$ bound from \eqref{L2} and the weighted measure estimate \eqref{eq:weighted-q-estimate}, we obtain \eqref{0521:05}.
\end{proof}

\begin{proposition}\label{prop-tightness}
Let Assumptions~\ref{ass:A} and \ref{ass:holder-path} hold.
Then the family $(f_{\varepsilon,\delta})_{\varepsilon,\delta\in(0,1)}$ is relatively compact in $L^1([0,T];L^1(D))$, for every bounded domain $D\subset\mathbb{R}^{2d}$.
\end{proposition}
\begin{proof}
{
Let $m_*$ be as in Lemma~\ref{lem-uniform-time-regularity}.
}
Fix a bounded domain $D\subset\mathbb R^{2d}$ and choose $\chi\in C_c^\infty(\mathbb R^{2d})$ such that $\chi=1$ on a neighbourhood of $D$.  By Corollary~\ref{cor-besov}, Lemma~\ref{lem-weighted-kinetic-measure}, and Lemma~\ref{lem-uniform-time-regularity}, there exists a constant $C_D$ such that
\begin{equation*}
    \sup_{\varepsilon,\delta\in(0,1)}
    \left(
    \|f_{\varepsilon,\delta}\chi\|_{L^1([0,T];\bB^\kappa_{1;\theta}(\mathbb R^{2d}))}
    +\|f_{\varepsilon,\delta}\chi\|_{W^{\gamma,1}([0,T];\bB^{-{ m_*}}_{2;\theta}(\mathbb R^{2d}))}
    \right)
    \leq C_D .
\end{equation*}
Here $\kappa>0$ is the spatial regularity from Lemma~\ref{lem-besov}, and $\gamma\in(0,\beta\wedge\frac12)$ is the time regularity from Lemma~\ref{lem-uniform-time-regularity}.

We have the compact local embedding
\begin{equation*}
    \bB^\kappa_{1;\theta}(\operatorname{supp}\chi)
    \Subset L^1(\operatorname{supp}\chi),
\end{equation*}
while $L^1(\operatorname{supp}\chi)$ embeds continuously into $\bB^{-{ m_*}}_{2;\theta}(\operatorname{supp}\chi)$.  The Aubin--Lions compactness lemma in the form of Simon then implies that, for every $R>0$, the set
\begin{equation*}
\Big\{g:\ \|g\|_{L^1([0,T];\bB^\kappa_{1;\theta}(\mathbb R^{2d}))}
+\|g\|_{W^{\gamma,1}([0,T];\bB^{-{ m_*}}_{2;\theta}(\mathbb R^{2d}))}\leq R\Big\}
\end{equation*}
is relatively compact in $L^1([0,T];L^1(\operatorname{supp}\chi))$.  Since $f_{\varepsilon,\delta}=f_{\varepsilon,\delta}\chi$ on $D$, the family $(f_{\varepsilon,\delta})_{\varepsilon,\delta}$ is relatively compact in $L^1([0,T];L^1(D))$.
\end{proof}

\begin{theorem}\label{thm:pathwise-existence}
Let Assumptions~\ref{ass:A} and \ref{ass:holder-path} hold, and let $f_0\in L^1(\mathbb R^{2d})\cap L^2(\mathbb R^{2d})$ be nonnegative.  Then there exists a pathwise kinetic solution $f$ of \eqref{SPDE-0-intro} driven by $z$ in the sense of Definition~\ref{def:pathwise-kinetic-solution}, with initial datum $f_0$.
\end{theorem}
\begin{proof}

Let $(z_\delta)_\delta$ be the smooth approximating family in \eqref{eq:smooth-approx-z-delta}.  For each $\varepsilon,\delta\in(0,1)$, let $f_{\varepsilon,\delta}$ be the unique nonnegative energy solution of \eqref{eq-approx} with initial datum $f_0$, constructed in Subsection~\ref{sec: Deriving an expression for the solution of the regularised equation}, and let $q_{\varepsilon,\delta}$ be its canonical kinetic measure \eqref{eq:canonical-q-eps-delta}.  The preceding uniform estimates apply to these solutions.

\textbf{Passing to the limits.}
Write $f_n=f_{\varepsilon_n,\delta_n}$ and $q_n=q_{\varepsilon_n,\delta_n}$ for the subsequences selected below.  By Proposition~\ref{prop-tightness}, for every bounded domain $D\subset\mathbb R^{2d}$, the family $(f_{\varepsilon,\delta})_{\varepsilon,\delta}$ is relatively compact in $L^1([0,T];L^1(D))$.  A diagonal argument over increasing balls gives sequences $\varepsilon_n\downarrow0$, $\delta_n\downarrow0$ and a function $f$ such that
\begin{equation}\label{eq:existence-strong-local}
    f_n\to f
    \qquad\text{strongly in }L^1([0,T];L^1_{\mathrm{loc}}(\mathbb R^{2d})).
\end{equation}
Taking the $L^2(\mathbb R^{2d})$ estimate \eqref{L2} into account, we have, up to another subsequence,
\begin{equation}\label{eq:existence-weak-L2}
    f_n\rightharpoonup f
    \quad\text{weakly in }L^2([0,T];L^2(\mathbb R_x^d;H^1(\mathbb R_v^d))),
    \qquad
    f_n\stackrel{*}{\rightharpoonup} f
    \quad\text{in }L^\infty([0,T];L^2(\mathbb R^{2d})).
\end{equation}
Testing the weak formulation with compactly supported cutoffs tending to one gives
\begin{equation*}
    \|f_{\varepsilon,\delta}(t)\|_{L^1(\mathbb R^{2d})}
    =\|f_0\|_{L^1(\mathbb R^{2d})},
    \qquad t\in[0,T].
\end{equation*}
By lower semicontinuity, we obtain
\begin{equation*}
 f\in L^\infty([0,T];L^1(\mathbb R^{2d}))
 \cap L^2([0,T];L^2(\mathbb R_x^d;H^1(\mathbb R_v^d))).
\end{equation*}

We next pass to the kinetic formulation.  Let $\chi_n$ be the kinetic function of $f_n$.  Using \eqref{eq:existence-strong-local} and
\begin{equation*}
    \int_{\mathbb R}|\chi(a,\xi)-\chi(b,\xi)|\,d\xi=|a-b|,
\end{equation*}
we obtain
\begin{equation}\label{eq:chi-strong-local}
    \chi_n\to\chi
    \qquad\text{strongly in }L^1([0,T];L^1_{\mathrm{loc}}(\mathbb R^{2d}\times\mathbb R)),
\end{equation}
where $\chi$ is the kinetic function generated by $f$.

For the regularised solutions, the canonical kinetic measures $q_n$ are
\begin{equation*}
    q_n=\delta_{\xi=f_n}\big(|\nabla_v f_n|^2+\varepsilon_n|\nabla_x f_n|^2\big),
\end{equation*}
Their masses are bounded by \eqref{L2}, locally and globally in $\xi$.  We also use the weighted bound \eqref{eq:weighted-q-estimate} in the compactness estimates above.
{
More precisely, \eqref{L2} gives
$q_n(\mathbb R^{2d+1}\times[0,T])\leq\frac12\|f_0\|_{L^2(\mathbb R^{2d})}^2$.
Using increasing compact cutoffs gives the same bound for $q$.
}  After extracting a subsequence, $q_n$ converges weakly-* on compact subsets of $\mathbb R^{2d}\times\mathbb R\times[0,T]$ to a nonnegative Radon measure $q$.  Since
\begin{equation*}
    q_n\geq \delta_{\xi=f_n}|\nabla_v f_n|^2,
\end{equation*}
we pass this bound to the limit as follows.  For every nonnegative $\psi\in C_c(\mathbb R^{2d}\times\mathbb R\times[0,T])$, strong convergence of $f_n$ implies that
$\psi(x,v,f_n,t)\to\psi(x,v,f,t)$ strongly in $L^r_{\mathrm{loc}}([0,T]\times\mathbb R^{2d})$ for every finite $r$.  Taking $\nabla_v f_n\rightharpoonup\nabla_v f$ weakly in $L^2([0,T]\times\mathbb R^{2d})$ into account, weak lower semicontinuity of the weighted convex integrals gives
\begin{align*}
    \int_0^T\int_{\mathbb R^{2d}}\psi(x,v,f,t)|\nabla_v f|^2\,dx\,dv\,dt\leq&\liminf_{n\to\infty}
    \int_0^T\int_{\mathbb R^{2d}}\psi(x,v,f_n,t)|\nabla_v f_n|^2\,dx\,dv\,dt
    \\
    \leq&\int_{\mathbb R^{2d}\times\mathbb R\times[0,T]}
    \psi(x,v,\xi,t)\,dq(x,v,\xi,t).
\end{align*}
Thus
\begin{equation}\label{eq:q-lower-bound-limit}
    q\geq \delta_{\xi=f}|\nabla_v f|^2
\end{equation}
in the sense of measures.

We now pass to the limit in the equation.  For each $n$, let $c_n^\xi$ and $C_n^\xi$ be the shifts generated by $z_{\delta_n}$.  Their explicit formulas and \eqref{eq:smooth-approx-z-delta} give
\begin{equation}\label{eq:shift-convergence-existence}
    c_n^\xi\to c^\xi,
    \qquad
    C_n^\xi\to C^\xi
    \quad\text{uniformly in }t\in[0,T],
\end{equation}
locally uniformly in $\xi$.  Since $A\in C^2(\mathbb R;\mathbb R^d)$ and $A''$ is continuous on compact $\xi$-sets, it follows from the same formulas that
\begin{equation}\label{eq:shift-xi-derivative-convergence-existence}
    \partial_\xi c_n^\xi\to\partial_\xi c^\xi,
    \qquad
    \partial_\xi C_n^\xi\to\partial_\xi C^\xi
\end{equation}
locally uniformly in $(t,\xi)$.  As in Definition~\ref{def:pathwise-kinetic-solution}, we apply the transformation to the test function.  For $\Phi\in C_c^\infty(\mathbb R^{2d}\times\mathbb R\times[0,T))$, set
\begin{equation*}
    \Phi_n^\Gamma(x,v,\xi,t)
    :=\Phi(x-C_{n,t}^\xi,v-c_{n,t}^\xi,\xi,t),
\end{equation*}
and define $\Phi^\Gamma$ analogously with the limiting shifts $C^\xi,c^\xi$.  The kinetic formulation for $f_n$ driven by the smooth path $z_{\delta_n}$ gives
\begin{multline}\label{eq:approx-pathwise-weak-existence}
    \int_{\mathbb R^{2d+1}}\chi_0(x,v,\xi)\Phi_n^\Gamma(x,v,\xi,0)\,dx\,dv\,d\xi\\
    +\int_0^T\int_{\mathbb R^{2d+1}}
    \chi_n(x,v,\xi,t)
    \left(\partial_t\Phi+\Delta_v\Phi+{ v}\cdot\nabla_x\Phi\right)
    (x-C_{n,t}^\xi,v-c_{n,t}^\xi,\xi,t)\,dx\,dv\,d\xi\,dt\\
    +\varepsilon_n\int_0^T\int_{\mathbb R^{2d+1}}
    \chi_n(x,v,\xi,t)
    \Delta_x\Phi(x-C_{n,t}^\xi,v-c_{n,t}^\xi,\xi,t)\,dx\,dv\,d\xi\,dt\\
    =\int_0^T\int_{\mathbb R^{2d+1}}
    \left(
    \partial_\xi\Phi
    -\nabla_x\Phi\cdot\partial_\xi C_{n,t}^\xi
    -\nabla_v\Phi\cdot\partial_\xi c_{n,t}^\xi
    \right)(x-C_{n,t}^\xi,v-c_{n,t}^\xi,\xi,t)\,dq_n .
\end{multline}
The initial term is independent of $n$ because $c_{n,0}^\xi=C_{n,0}^\xi=0$.  It follows from \eqref{eq:chi-strong-local} and \eqref{eq:shift-convergence-existence} that the two terms with $\chi_n$ converge.  To treat the artificial diffusion as $\varepsilon_n\to0$, note that, for large $n$, the shifted support of $\Phi$ lies in a fixed compact subset of $\mathbb R^{2d}\times\mathbb R\times[0,T]$.  The uniform bound of $\chi_n$ in $L^1([0,T]\times\mathbb R^{2d+1})$ on this set then makes the term vanish.
{
For the kinetic-measure term on the right-hand side of
\eqref{eq:approx-pathwise-weak-existence}, the chain rule gives
\begin{align*}
    \partial_\xi\Phi_n^\Gamma(x,v,\xi,t)
    &= (\partial_\xi\Phi)(x-C_{n,t}^\xi,v-c_{n,t}^\xi,\xi,t)\\
    &\quad-(\nabla_x\Phi)(x-C_{n,t}^\xi,v-c_{n,t}^\xi,\xi,t)
    \cdot\partial_\xi C_{n,t}^\xi\\
    &\quad-(\nabla_v\Phi)(x-C_{n,t}^\xi,v-c_{n,t}^\xi,\xi,t)
    \cdot\partial_\xi c_{n,t}^\xi.
\end{align*}
Thus this term equals $\int^T_0\int_{\mathbb{R}^{2d}\times\mathbb{R}}\partial_\xi\Phi_n^\Gamma\,dq_n$.
The $\xi$-support remains in the fixed compact $\xi$-support of $\Phi$.
On this set the shifts are uniformly bounded, so
$\partial_\xi\Phi_n^\Gamma$ and $\partial_\xi\Phi^\Gamma$ are supported
in a common compact subset of $\mathbb R^{2d+1}\times[0,T]$ for all large $n$.
Consequently, \eqref{eq:shift-convergence-existence} and
\eqref{eq:shift-xi-derivative-convergence-existence} imply
\begin{equation*}
    \|\partial_\xi\Phi_n^\Gamma-\partial_\xi\Phi^\Gamma
    \|_{L^\infty(\mathbb R^{2d+1}\times[0,T])}\longrightarrow0.
\end{equation*}
Splitting the difference of the measure integrals gives
\begin{align*}
    &\int_{\mathbb R^{2d+1}\times[0,T]}\partial_\xi\Phi_n^\Gamma\,dq_n
    -\int_{\mathbb R^{2d+1}\times[0,T]}\partial_\xi\Phi^\Gamma\,dq\\=&\int_{\mathbb R^{2d+1}\times[0,T]}
    (\partial_\xi\Phi_n^\Gamma-\partial_\xi\Phi^\Gamma)\,dq_n
    +\int_{\mathbb R^{2d+1}\times[0,T]}\partial_\xi\Phi^\Gamma\,d(q_n-q),\\
    &\left|\int_{\mathbb R^{2d+1}\times[0,T]}
    (\partial_\xi\Phi_n^\Gamma-\partial_\xi\Phi^\Gamma)\,dq_n\right|\leq\tfrac12\|f_0\|_{L^2(\mathbb R^{2d})}^2
    \|\partial_\xi\Phi_n^\Gamma-\partial_\xi\Phi^\Gamma
    \|_{L^\infty(\mathbb R^{2d+1}\times[0,T])}
    \longrightarrow0,\\
    &\int_{\mathbb R^{2d+1}\times[0,T]}\partial_\xi\Phi^\Gamma\,d(q_n-q)
    \longrightarrow0.
\end{align*}
The uniform mass bound in \eqref{L2} and weak-* convergence of $q_n$ apply since
$\partial_\xi\Phi^\Gamma$ is continuous and compactly supported.
It follows that the kinetic-measure term converges to
}
\begin{equation*}
    \int_0^T\int_{\mathbb R^{2d+1}}
    \left(
    \partial_\xi\Phi
    -\nabla_x\Phi\cdot\partial_\xi C_t^\xi
    -\nabla_v\Phi\cdot\partial_\xi c_t^\xi
    \right)(x-C_t^\xi,v-c_t^\xi,\xi,t)\,dq .
\end{equation*}
Passing to the limit in \eqref{eq:approx-pathwise-weak-existence}, we obtain \eqref{eq:pathwise-kinetic-weak-definition}.

{

\textbf{Time traces and self-comparison.}
For every $\varphi\in C_c^\infty(\mathbb R^{2d+1})$, the transformed
equation gives, as an identity of time measures on $(0,T)$,
\begin{equation*}
 d\langle\bar\chi(t),\varphi\rangle
 =\langle\bar\chi,\Delta_v\varphi+v\cdot\nabla_x\varphi\rangle\,dt
   -\int_{\mathbb R^{2d+1}}
   (\mathcal D_\xi^\Gamma\varphi)(x,v,\xi,t)\,d\bar q(x,v,\xi,t).
\end{equation*}
The finiteness of the time measure on the right implies that
$\langle\bar\chi,\varphi\rangle$ is BV and has one-sided limits.
Denote the weak left and right limits of $\chi$ by $h^-,h^+$,
\begin{equation*}
\begin{aligned}
 \langle h^-(t),\varphi\rangle
 &:=\operatorname*{ess\,lim}_{s\uparrow t}
       \langle\chi(s),\varphi\rangle,
 &&0<t\leq T,\\
 \langle h^+(t),\varphi\rangle
 &:=\operatorname*{ess\,lim}_{s\downarrow t}
       \langle\chi(s),\varphi\rangle,
 &&0\leq t<T,
\end{aligned}
\end{equation*}
for every $\varphi\in C_c^\infty(\mathbb R^{2d+1})$.
They satisfy the same global $L^1(\mathbb R^{2d+1})$ bound as $\chi$.
Testing $0\leq\chi\leq1$ on $\{\xi>0\}$ and
$\chi=0$ on $\{\xi<0\}$ against nonnegative smooth compactly
supported functions in the respective regions and passing to the
one-sided weak time limits gives
\begin{equation}\label{eq:trace-sign-bound}
 0\leq\operatorname{sgn}(\xi)h^\pm\leq1.
\end{equation}
Moreover, $\delta_0-\partial_\xi\chi(s)=\delta_{\xi=f(s)}$ implies,
for every nonnegative $\psi\in C_c^\infty(\mathbb R^{2d+1})$,
\begin{align*}
 \langle\delta_0-\partial_\xi h^\pm(t),\psi\rangle
 &=\int_{\mathbb R^{2d}}\psi(x,v,0)\,dx\,dv
   +\int_{\mathbb R^{2d+1}}h^\pm(t)\partial_\xi\psi\,dx\,dv\,d\xi\\
 &=\operatorname*{ess\,lim}_{s\to t^\pm}
   \int_{\mathbb R^{2d}}\psi(x,v,f(x,v,s))\,dx\,dv\geq0.
\end{align*}
Hence
\begin{equation}\label{eq:minimal-generalized-traces}
 \nu^\pm:=\delta_0-\partial_\xi h^\pm\geq0.
\end{equation}
Testing \eqref{eq:minimal-generalized-traces} with products of
nonnegative tests in $(x,v)$ and $\xi$ gives nonnegative measures
in $\xi$ satisfying
\begin{equation*}
 \nu^\pm(x,v,d\xi,t)=\delta_0-\partial_\xi h^\pm(x,v,\xi,t)
\end{equation*}
for almost every $(x,v)$.  By Fubini,
$h^\pm(x,v,\cdot,t)\in L^1(\mathbb R)$ for almost every $(x,v)$.
Choose $\rho_R(\xi)=\rho(\xi/R)$ with
$\rho\in C_c^\infty(\mathbb R)$, $\rho=1$ on $[-1,1]$,
$0\leq\rho_R\uparrow1$, and $\|\rho_R'\|_{L^\infty(\mathbb R)}\leq C/R$.
Testing the preceding identity with $\rho_R$ gives
\begin{align*}
 \int_{\mathbb R}\rho_R(\xi)\,\nu^\pm(x,v,d\xi,t)
 &=1+\int_{\mathbb R}h^\pm(x,v,\xi,t)\rho_R'(\xi)\,d\xi,\\
 \left|\int_{\mathbb R}h^\pm(x,v,\xi,t)\rho_R'(\xi)\,d\xi\right|
 &\leq\frac{C}{R}\int_{\mathbb R}|h^\pm(x,v,\xi,t)|\,d\xi
 \longrightarrow0.
\end{align*}
Monotone convergence yields that
\begin{equation*}
 \nu^\pm(x,v,\mathbb R,t)=1
 \qquad\text{for almost every }(x,v)\in\mathbb R^{2d}.
\end{equation*}
For almost every $t$, $h^\pm(t)=\chi(t)$ and
$\nu^\pm=\delta_{\xi=f}$.

To account for a possible initial jump, extend $\bar\chi(t)=\chi_0$
to $t<0$ and set $h^-(0)=\chi_0$.  We will identify
$h^+(0)=\chi_0$ below.  The limiting weak formulation yields 
\begin{equation*}
 \langle h^+(0)-\chi_0,\varphi\rangle
 =-\int_{\mathbb R^{2d+1}\times\{0\}}
 \partial_\xi\varphi(x,v,\xi)\,dq(x,v,\xi,r).
\end{equation*}
We integrate the weak equation from the left trace $\chi_0$, including any contribution of $q$ at $t=0$. Since the tests vanish near $T$, restricting $q$ to
$\mathbb R^{2d+1}\times[0,T)$ preserves the weak equation
and \eqref{eq:q-lower-bound-limit}.

Let $\chi(x,v,\xi,t)=\mathbf 1_{\{0<\xi<f(x,v,t)\}}$ be the kinetic
function of the limit $f$.  To identify $h^\pm(t)$ as
indicator functions, we regularise their self-comparison.
Recall from
\eqref{eq: product of convolution kernel} that
\begin{equation*}
 \kappa^{\varepsilon,\delta,trans}(y,x,w,v,\eta,\xi,t)
 =\kappa_{2d}^\varepsilon(y-C_t^\eta-x,w-c_t^\eta-v)
  \kappa_1^\delta(\eta-\xi).
\end{equation*}
Here we integrate in $(y,w,\eta)$, with output variables $(x,v,\xi)$.
For fixed $\varepsilon,\delta,R$, set
\begin{align*}
 U^+(t)&:=h^+(t)*\kappa^{\varepsilon,\delta,trans}(t),
 &&0\leq t<T,\\
 U^-(t)&:=h^-(t)*\kappa^{\varepsilon,\delta,trans}(t),
 &&0\leq t\leq T,\\
 U(t)&:=\chi(t)*\kappa^{\varepsilon,\delta,trans}(t),
 &&\text{for almost every }t\in(0,T).
\end{align*}
The convolutions are in $(x,v,\xi)$, and $U^+=U^-=U$ almost
everywhere in time.
For $0\leq t<T$, consider
\begin{equation*}
 G_{\varepsilon,\psi_R,\delta}(t)
 =2\int_{\mathbb R^{2d+1}}\psi_R
 \bigl[(\operatorname{sgn}*\kappa_1^\delta)(\xi)U^+(t)-|U^+(t)|^2\bigr]
 \,dx\,dv\,d\xi.
\end{equation*}
This agrees almost everywhere in time with
\eqref{eq: G epsilon psi delta} for $\chi^1=\chi^2=\chi$.
It follows from the weak equation that $U$ is BV in time, with right and left traces
$U^+$ and $U^-$.  Let $dU$ denote its distributional time derivative
at fixed $(x,v,\xi)$.  By the finite-variation integration-by-parts formula
\cite[Chapter~0, Proposition~4.5]{RY99}, for $0\leq s<t<T$,
\begin{equation*}
 |U^+(t)|^2-|U^+(s)|^2
 =\int_{(s,t]}\bigl(U^+(r)+U^-(r)\bigr)\,dU(r).
\end{equation*}
Taking one factor equal to $1$ in this formula implies
\begin{equation*}
 U^+(t)-U^+(s)=\int_{(s,t]}dU(r).
\end{equation*}
Taking these two identities and the definition of
$G_{\varepsilon,\psi_R,\delta}$ into account, we obtain
\begin{align*}
 G_{\varepsilon,\psi_R,\delta}(t)-G_{\varepsilon,\psi_R,\delta}(s)=2\int_{\mathbb R^{2d+1}}\int_{(s,t]}
 \psi_R\Big[(\operatorname{sgn}*\kappa_1^\delta)(\xi)
 -U^+(r)-U^-(r)\Big]\,dU(r)\,dx\,dv\,d\xi.
\end{align*}
The derivative $\partial_\eta$ of the translated kernel acts on both
the mollifier and its shifts.  Substituting the regularized weak equation
\eqref{eq:pathwise-kinetic-weak-definition} for $dU$, we obtain
\begin{align*}
 G_{\varepsilon,\psi_R,\delta}(t)-G_{\varepsilon,\psi_R,\delta}(s)=&2\int_s^t\int_{\mathbb R^{4d+2}}
 \psi_R(x,v,\xi)
 \Big[(\operatorname{sgn}*\kappa_1^\delta)(\xi)-U^+(r)-U^-(r)\Big]\\
 &\times\chi(y,w,\eta,r)
 \Delta_w\kappa^{\varepsilon,\delta,trans}(y,x,w,v,\eta,\xi,r)
 \,dy\,dw\,d\eta\,dx\,dv\,d\xi\,dr\\
 &+2\int_s^t\int_{\mathbb R^{4d+2}}
 \psi_R(x,v,\xi)
 \Big[(\operatorname{sgn}*\kappa_1^\delta)(\xi)-U^+(r)-U^-(r)\Big]\\
 &\times\chi(y,w,\eta,r)(w-c_r^\eta)\cdot
 \nabla_y\kappa^{\varepsilon,\delta,trans}(y,x,w,v,\eta,\xi,r)
 \,dy\,dw\,d\eta\,dx\,dv\,d\xi\,dr\\
 &-2\int_{\mathbb R^{2d+1}}\int_{\mathbb R^{2d+1}\times(s,t]}
 \psi_R(x,v,\xi)
 \Big[(\operatorname{sgn}*\kappa_1^\delta)(\xi)-U^+(r)-U^-(r)\Big]\\
 &\qquad\times
 \partial_\eta\kappa^{\varepsilon,\delta,trans}(y,x,w,v,\eta,\xi,r)
 \,dq(y,w,\eta,r)\,dx\,dv\,d\xi.
\end{align*}
We estimate the three integrals with the help of the calculations in
Subsection~\ref{sec: rigorous proof of uniqueness}.
\begin{itemize}
 \item The diffusion integral is taken against $dr$.
 Since $U^+-U^-=0$ almost everywhere in time, we replace
 $U^++U^-$ by $2U$.  The identities
 $h^+=h^-=\chi$ and $\nu^+=\nu^-=\delta_{\xi=f}$ hold
 $dr$-almost everywhere, so the diffusion calculation reduces to
 the self-comparison $\chi^1=\chi^2=\chi$.
 Applying the integrations by parts following
 \eqref{eq: parabolic term in rigorous proof} produces a gradient
 cross term.  The lower bound \eqref{eq:q-lower-bound-limit} and
 Young's inequality allow us to absorb this term into the contribution of
 $\delta_{\xi=f}|\nabla_v f|^2\,dx\,dv\,d\xi\,dr$ from the measure
 integral.  The bounds
 \eqref{eq:linear-diffusion-localisation-bound} and
 \eqref{eq:parabolic-localisation-bound} control the linear diffusion
 term and the parabolic localisation terms, respectively.
 Integrating their absolute values over $(s,t)$, we obtain the bound
 \begin{equation*}
  \frac{C}{R^2}\int_s^t
  \|f(r)\|_{L^1(\mathbb R^{2d})}\,dr
  \longrightarrow0\qquad\text{as }R\to\infty,
 \end{equation*}
 uniformly in $\varepsilon,\delta$.

 \item The transport integral is also taken against $dr$.
 Since $U^+-U^-$ contributes zero, we again replace $U^++U^-$
 by $2U$ and use the change of variables and decomposition in
 \eqref{eq: first parabolic error term decomposition}.
 Integration by parts in the transport by the output velocity $v$
 leaves a cutoff term, which vanishes as $R\to\infty$.
 For the remaining commutator, we use
 \eqref{eq: commutator error}--\eqref{eq: inner integral commutator}
 and the subsequent translation estimate to obtain convergence to
 zero as $\varepsilon\to0$.

 \item In the measure integral, we retain $U^+$ and $U^-$
 separately, including at the time atoms of $q$.
 The identities $\partial_\xi h^\pm=\delta_0-\nu^\pm$ give
 \begin{equation*}
  \partial_\xi\bigl(\operatorname{sgn}(\xi)-h^+-h^-\bigr)
  =\nu^++\nu^-.
 \end{equation*}
 Applying the integrations by parts leading to
 \eqref{eq: parabolic term in rigorous proof} and
 \eqref{eq: first hyperbolic term rigorous computation}, with all
 regularization kernels retained, cancels the $\delta_0$ terms.
 On the parabolic part
 $\delta_{\xi=f}|\nabla_v f|^2\,dx\,dv\,d\xi\,dr$ of $q$,
 $\nu^+=\nu^-=\delta_{\xi=f}$ almost everywhere, giving the
 diffusion absorption above.  For the remaining part of $q$,
 including its time atoms, the nonnegativity of both
 $\nu^+,\nu^-$ and the kernels makes the contribution nonpositive.
 We drop this contribution in the upper bound.
 Using $|h^\pm|\leq1$ and finiteness of $q$, we apply the bounds
 following \eqref{eq: equation for commutator error corresponding to q1}
 separately to $h^+$ and $h^-$.
 The genuine commutator terms then vanish as $\delta\to0$ at fixed
 $\varepsilon,R$.  The localisation estimates for
 \eqref{eq: local error term} and \eqref{eq: local hyperbolic term q1},
 based on \eqref{eq: bound on gradient of psi R}, make the remaining
 measure cutoff terms vanish as $R\to\infty$.
\end{itemize}

With $U^-(0)=\chi_0*\kappa^{\varepsilon,\delta,trans}(0)$ as the
initial boundary value, the preceding calculation gives
\eqref{eq: equation for G epsilon psi delta in delta limit} for the
right and left traces, with kinetic-measure integrals over $[0,t]$
and $[0,t)$, respectively.
Letting $\delta\to0$, then $R\to\infty$, and finally $\varepsilon\to0$,
we use the error bounds, approximation of the identity, and
measure-preserving shift to obtain
\begin{equation}\label{eq:minimal-trace-comparison}
 0\leq
 2\int_{\mathbb R^{2d+1}}
 \bigl[\operatorname{sgn}(\xi)h^\pm(t)-|h^\pm(t)|^2\bigr]
 \,dx\,dv\,d\xi
 \leq
 2\int_{\mathbb R^{2d+1}}
 \bigl[\operatorname{sgn}(\xi)\chi_0-|\chi_0|^2\bigr]
 \,dx\,dv\,d\xi=0.
\end{equation}
Since $h^\pm=0$ on $\{\xi<0\}$ and $0\leq h^\pm\leq1$ on
$\{\xi>0\}$, the integrand is nonnegative.  Its vanishing implies that
$h^\pm(t)\in\{0,1\}$ almost everywhere.  Moreover,
\eqref{eq:minimal-generalized-traces} gives
$\partial_\xi h^\pm=-\nu^\pm\leq0$ on $\{\xi>0\}$.
Thus $h^\pm(t)=\mathbf 1_{\{0<\xi<u^\pm(t)\}}$ for some
nonnegative $u^\pm(t)\in L^1(\mathbb R^{2d})$.

\textbf{Absence of time atoms and strong continuity.}
Returning to the original variables with the shift fixed at time $t<T$,
the jump equation reads
\begin{equation*}
 h^+(t)-h^-(t)=\partial_\xi q(\,\cdot\,\times\{t\}).
\end{equation*}
Test with $\phi(x,v)\rho(\xi/L)$, where $\phi,\rho$ are smooth and
compactly supported and $\rho=1$ near zero, and let $L\to\infty$.
The right-hand side is bounded by
$C\|\phi\|_{L^\infty(\mathbb R^{2d})} q(\mathbb R^{2d+1}\times\{t\})/L$, hence $u^+=u^-$.
The two kinetic traces thus agree, and
$\partial_\xi q(\,\cdot\,\times\{t\})=0$.
Finiteness on the whole $\xi$-axis then gives $q(\,\cdot\,\times\{t\})=0$.
The same argument at zero identifies the right trace with $\chi_0$.
Together with the removal of the atom at $T$, this gives the
absence of time atoms required in Definition~\ref{def:pathwise-kinetic-solution}.
We now choose the representative
\begin{equation*}
 f(t):=
 \begin{cases}
  u^+(t),&0\leq t<T,\\
  u^-(T),&t=T.
 \end{cases}
\end{equation*}
Since $u^\pm(t)$ agree with the limit for almost every $t$,
this defines a representative of $f$.
For this representative,
\begin{gather*}
 \chi(f(t))=h^+(t)=h^-(t)\quad(0<t<T),\\
 \chi(f(0))=h^+(0)=\chi_0,\qquad
 \chi(f(T))=h^-(T).
\end{gather*}
Taking the right-continuity of $h^+$, left-continuity of $h^-$, and their
equality into account, we have, for every $\varphi\in C_c^\infty(\mathbb R^{2d+1})$,
\begin{equation*}
  \int_{\mathbb R^{2d+1}}\chi(f(\cdot))\varphi\,dx\,dv\,d\xi
 \in C([0,T]).
\end{equation*}

Recall the cutoff $\psi_R$ defined in
\eqref{eq: definition of rescaled cutoff function psi R}.
Testing the transformed equation with $\psi_R$ gives, for every $t\in[0,T]$,
\begin{align*}
 \int_{\mathbb R^{2d+1}}\psi_R\bar\chi(t)\,dx\,dv\,d\xi
 -\int_{\mathbb R^{2d+1}}\psi_R\chi_0\,dx\,dv\,d\xi=&\int_0^t\int_{\mathbb R^{2d+1}}
 \bar\chi(r)\bigl(\Delta_v\psi_R+v\cdot\nabla_x\psi_R\bigr)
 \,dx\,dv\,d\xi\,dr\\
 &-\int_{\mathbb R^{2d+1}\times(0,t]}
 \mathcal D_\xi^\Gamma\psi_R(x,v,\xi,r)\,d\bar q(x,v,\xi,r).
\end{align*}
By \eqref{eq: bound on gradient of psi R},
\begin{align*}
 \sup_{t\in[0,T]}
 \left|\int_{\mathbb R^{2d+1}}\psi_R
 \bigl(\bar\chi(t)-\chi_0\bigr)\,dx\,dv\,d\xi\right|\leq&\frac{C}{R^2}\int_0^T
 \|f(r)\|_{L^1(\mathbb R^{2d})}\,dr
 +\frac{C}{R}q(\mathbb R^{2d+1}\times[0,T])\\
 +&C\int_0^T
 \int_{\{(x,v,\xi)\in\mathbb R^{2d+1}:|(x,v,\xi)|>R\}}
 |\bar\chi(x,v,\xi,r)|\,dx\,dv\,d\xi\,dr
 \longrightarrow0,
\end{align*}
as $R\to\infty$. Since $\bar\chi(t)\geq0$ and the shift preserves measure, for every $t\in[0,T]$, 
\begin{equation*}
 \int_{\mathbb R^{2d+1}}\bar\chi(t)\,dx\,dv\,d\xi
 =\int_{\mathbb R^{2d+1}}\chi(f(t))\,dx\,dv\,d\xi
 =\|f(t)\|_{L^1(\mathbb R^{2d})}
 =\|f_0\|_{L^1(\mathbb R^{2d})}. 
\end{equation*}

Let $t_n\to t$ in $[0,T]$.  For any compactly supported
$\varphi\in L^1(\mathbb R^{2d+1})$, choose
$\varphi_j\in C_c^\infty(\mathbb R^{2d+1})$ with
$\|\varphi_j-\varphi\|_{L^1(\mathbb R^{2d+1})}\to0$.
Using weak continuity against $\varphi_j$ and $0\leq\chi(f)\leq1$, we obtain
\begin{equation*}
 \limsup_{n\to\infty}
 \left|\int_{\mathbb R^{2d+1}}
 [\chi(f(t_n))-\chi(f(t))]\varphi\,dx\,dv\,d\xi\right|
 \leq2\|\varphi-\varphi_j\|_{L^1(\mathbb R^{2d+1})}
 \longrightarrow0\qquad(j\to\infty).
\end{equation*}
Thus
\begin{equation*}
 \chi(f(t_n))\rightharpoonup\chi(f(t))
 \quad\text{in }L^1_{\mathrm{loc}}(\mathbb R^{2d+1}).
\end{equation*}
For every $R>0$, testing with
$\varphi=\mathbf 1_{B_R^{2d+1}}$ and
$\varphi=\mathbf 1_{B_R^{2d+1}}\chi(f(t))$ yields
\begin{equation*}
\begin{aligned}
 \int_{B_R^{2d+1}}|\chi(f(t_n))-\chi(f(t))|\,dx\,dv\,d\xi=&\int_{B_R^{2d+1}}
 \bigl[\chi(f(t_n))+\chi(f(t))
 -2\chi(f(t_n))\chi(f(t))\bigr]\,dx\,dv\,d\xi\\
\longrightarrow&
 2\int_{B_R^{2d+1}}
 \bigl[\chi(f(t))-\chi(f(t))^2\bigr]\,dx\,dv\,d\xi=0.
\end{aligned}
\end{equation*}
Taking mass conservation into account, we have that
\begin{align*}
 \|\chi(f(t_n))-\chi(f(t))\|_{L^1(\mathbb R^{2d+1})}=&2\|f_0\|_{L^1(\mathbb R^{2d})}
 -2\int_{\mathbb R^{2d+1}}
 \chi(f(t_n))\chi(f(t))\,dx\,dv\,d\xi,\\
 \limsup_{n\to\infty}
 \|\chi(f(t_n))-\chi(f(t))\|_{L^1(\mathbb R^{2d+1})}\leq&2\|f_0\|_{L^1(\mathbb R^{2d})}
 -2\int_{B_R^{2d+1}}\chi(f(t))\,dx\,dv\,d\xi\\
=&2\int_{\mathbb R^{2d+1}\setminus B_R^{2d+1}}
 \chi(f(t))\,dx\,dv\,d\xi
 \longrightarrow0, 
\end{align*}
as $R\to\infty$. Consequently,
\begin{gather*}
 \|f(t_n)-f(t)\|_{L^1(\mathbb R^{2d})}
 =\|\chi(f(t_n))-\chi(f(t))\|_{L^1(\mathbb R^{2d+1})}
 \longrightarrow0.
\end{gather*}
Thus
$f\in C([0,T];L^1(\mathbb R^{2d}))$ and $f(0)=f_0$.
 
For each $t\in[0,T]$, choose $s_j\to t$ from the full-measure
set where the limiting $L^2(\mathbb R^{2d})$ bound holds.  Along a subsequence,
\begin{gather*}
 f(s_j)\longrightarrow f(t)
 \quad\text{almost everywhere in }\mathbb R^{2d},\\
 \|f(t)\|_{L^2(\mathbb R^{2d})}^2
 \leq\liminf_{j\to\infty}\|f(s_j)\|_{L^2(\mathbb R^{2d})}^2
 \leq\|f_0\|_{L^2(\mathbb R^{2d})}^2.
\end{gather*}
Combining this with \eqref{eq:q-lower-bound-limit} and the limiting weak
formulation, we verify
Definition~\ref{def:pathwise-kinetic-solution}.
}
\end{proof}

{
\begin{corollary}[Besov regularity of the solution]\label{cor:solution-besov-regularity}
Under the assumptions of Theorem~\ref{thm:pathwise-existence},
the unique pathwise kinetic solution satisfies, for every $p,\kappa$
in the ranges specified in Lemma~\ref{lem-besov},
\begin{equation*}
 \|f\|_{L^p(0,T;\mathbf B^\kappa_{p;\theta}(\mathbb R^{2d}))}
 \leq C_{d,p,\kappa,\beta,T}
 \left(\|f_0\|_{L^1(\mathbb R^{2d})}
 +\|z\|_{C^\beta([0,T];\mathbb R^d)}\|A''\|_{L^\infty(\mathbb R)}\|f_0\|_{L^2(\mathbb R^{2d})}^2\right).
\end{equation*}
In particular, this proves Theorem~\ref{thm:intro-besov-regularity}.
\end{corollary}
\begin{proof}
Let $f_n=f_{\varepsilon_n,\delta_n}$ be the approximations from the proof
of Theorem~\ref{thm:pathwise-existence}.
For every $R>0$, the local strong convergence
\eqref{eq:existence-strong-local} gives
\begin{equation*}
 \int_0^T\int_{B_R^{2d}}|f_n-f|\,dx\,dv\,dt\longrightarrow0.
\end{equation*}
Since both $f_n$ and $f$ are nonnegative and conserve the initial mass,
\begin{align*}
 \int_0^T\int_{\mathbb R^{2d}\setminus B_R^{2d}}f_n\,dx\,dv\,dt
 =&T\|f_0\|_{L^1(\mathbb R^{2d})}
 -\int_0^T\int_{B_R^{2d}}f_n\,dx\,dv\,dt\\
 \rightarrow& T\|f_0\|_{L^1(\mathbb R^{2d})}
 -\int_0^T\int_{B_R^{2d}}f\,dx\,dv\,dt\\
 =&\int_0^T\int_{\mathbb R^{2d}\setminus B_R^{2d}}f\,dx\,dv\,dt.
\end{align*}
Splitting the integral into the ball and its complement, we have
\begin{align*}
 \|f_n-f\|_{L^1(0,T;L^1(\mathbb R^{2d}))}
 &\leq\int_0^T\int_{B_R^{2d}}|f_n-f|\,dx\,dv\,dt
 +\int_0^T\int_{\mathbb R^{2d}\setminus B_R^{2d}}(f_n+f)\,dx\,dv\,dt.
\end{align*}
Taking $n\to\infty$ and then $R\to\infty$, we obtain
\begin{equation*}
 \limsup_{n\to\infty}\|f_n-f\|_{L^1(0,T;L^1(\mathbb R^{2d}))}
 \leq2\int_0^T\int_{\mathbb R^{2d}\setminus B_R^{2d}}f\,dx\,dv\,dt
 \longrightarrow0.
\end{equation*}
For every fixed $j\geq-1$ and $1\leq p<\infty$, Young's inequality yields that
\begin{align*}
 &\|\mathcal R_j^\theta(f_n-f)\|_{L^p(0,T;L^p(\mathbb R^{2d}))}^{p}\\
\leq&
 \|\mathcal F^{-1}\phi_j^\theta\|_{L^p(\mathbb R^{2d})}^{p}
 \int_0^T\|f_n(t)-f(t)\|_{L^1(\mathbb R^{2d})}^{p}\,dt\\
\leq&
 \|\mathcal F^{-1}\phi_j^\theta\|_{L^p(\mathbb R^{2d})}^{p}
 \bigl(2\|f_0\|_{L^1(\mathbb R^{2d})}\bigr)^{p-1}
 \|f_n-f\|_{L^1(0,T;L^1(\mathbb R^{2d}))}
 \longrightarrow0.
\end{align*}
Combining \eqref{eq:dyadic-final-bound} with
\eqref{eq:weighted-q-estimate}, we obtain
\begin{align*}
 \|\mathcal R_j^\theta f\|_{L^p(0,T;L^p(\mathbb R^{2d}))}
 \leq& C_{d,p,\beta,T}\Bigl[
 2^{-\eta_pj}\|f_0\|_{L^1(\mathbb R^{2d})}\\
 &
 +2^{-(\eta_p-1+2\beta)j}
 \|z\|_{C^\beta([0,T];\mathbb R^d)}\|A''\|_{L^\infty(\mathbb R)}\|f_0\|_{L^2(\mathbb R^{2d})}^2\Bigr].
\end{align*}
Multiplying by $2^{\kappa j}$ and summing over integers $j=-1,0,1,\ldots$ proves the
estimate, since both $\eta_p-\kappa$ and
$\eta_p-1+2\beta-\kappa$ are positive and
\begin{equation*}
 \|f\|_{L^p(0,T;\mathbf B^\kappa_{p;\theta}(\mathbb R^{2d}))}
 \leq\sum_{j=-1}^{\infty}2^{\kappa j}
                  \|\mathcal R_j^\theta f\|_{L^p(0,T;L^p(\mathbb R^{2d}))}.
\end{equation*}
By pathwise uniqueness, every pathwise kinetic solution with this
initial datum agrees with the constructed solution and has the
same regularity.
\end{proof}
}

\section{Applications and generation of random dynamical systems}\label{sec:applications}
We apply the pathwise theory to show that solutions of \eqref{SPDE-0-intro} generate a dynamical system for Brownian and fractional Brownian drivers.
In Section \ref{sec: Generation of random dynamical systems for Brownian driving signals}, we give the Brownian setup and prove existence of the dynamical system.  The fractional Brownian case is treated in Section \ref{sec: Fractional Brownian driving signals}.

\subsection{Generation of random dynamical systems for Brownian driving signals}\label{sec: Generation of random dynamical systems for Brownian driving signals}
Let $(\mathcal X,d_{\mathcal X})$ be a Polish space and write
$\mathbb R_+=[0,\infty)$.

\begin{definition}\label{def:random-dynamical-system}
A metric dynamical system consists of a probability space
$(\Omega,\mathcal F,\mathbb P)$ and a family of maps
$\theta_t:\Omega\to\Omega$, $t\in\mathbb R$, such that
$(t,\omega)\mapsto\theta_t\omega$ is jointly measurable and
\begin{equation*}
 \theta_0=\operatorname{Id}_\Omega,\qquad
 \theta_{s+t}=\theta_t\circ\theta_s,\qquad
 \mathbb P\circ\theta_t^{-1}=\mathbb P
 \quad\text{for all }s,t\in\mathbb R.
\end{equation*}
A measurable random dynamical system on $\mathcal X$ over this metric
dynamical system is a jointly measurable map
$\varphi:\mathbb R_+\times\Omega\times\mathcal X\to\mathcal X$ satisfying
\begin{align}\label{RDS-identity-and-cocycle}
 \varphi(0,\omega)f_0 &= f_0,\notag\\
 \varphi(t+s,\omega)f_0
 &=\varphi(t,\theta_s\omega)\bigl(\varphi(s,\omega)f_0\bigr)
\end{align}
for every $\omega\in\Omega$, $f_0\in\mathcal X$, and $s,t\geq0$.
Here joint measurability refers to the product $\sigma$-algebras, with the
Borel $\sigma$-algebras on the time and state spaces. The second identity
is the cocycle property. If both identities hold for all $f_0$ and all
$s,t\geq0$ on a common measurable $\theta$-invariant set of probability
one, setting $\varphi(t,\omega)=\operatorname{Id}_{\mathcal X}$ on its
complement gives a perfect cocycle on $\Omega$.
\end{definition}

Let $\Omega_0=\{\omega\in C(\mathbb R;\mathbb R^d):\omega(0)=0\}$, equipped
with the topology of uniform convergence on compact intervals, its Borel
$\sigma$-algebra $\mathcal F_0$, and two-sided Wiener measure $\mathbb P_0$.
The canonical coordinate process
\begin{equation}\label{brownian-motion}
 B_t(\omega)=\omega(t),\qquad t\in\mathbb R,
\end{equation}
is a two-sided $d$-dimensional Brownian motion. The Wiener shifts
$(\theta_s\omega)(r)=\omega(r+s)-\omega(s)$, $r,s\in\mathbb R$, define a
metric dynamical system on $(\Omega_0,\mathcal F_0,\mathbb P_0)$ and satisfy
\begin{equation}\label{Brownian-path-shift-identity}
 B_t(\theta_s\omega)=B_{s+t}(\omega)-B_s(\omega),
 \qquad \omega\in\Omega_0,\ s\in\mathbb R,\ t\geq0.
\end{equation}

Fix $\beta\in(0,\tfrac12)$ and let $\Omega$ be the set of paths
$\omega\in\Omega_0$ such that
\begin{equation*}
 \sup_{-n\leq t_1<t_2\leq n}
 \frac{|\omega(t_1)-\omega(t_2)|}{|t_1-t_2|^\beta}<\infty
 \qquad\text{for every integer }n\geq1.
\end{equation*}
Taking each supremum over rational $u<v$, we see that this set is Borel.
It follows from Kolmogorov's continuity theorem that $\mathbb P(\Omega)=1$.
Moreover, $\theta_s\Omega=\Omega$ for every $s\in\mathbb R$,
since the increments of $\theta_s\omega$ on any compact interval are the
increments of $\omega$ on the translated interval. We equip $\Omega$
with the restrictions of $\mathcal F_0$ and $\mathbb P_0$, denoted by $\mathcal{F}$ and $\mathbb{P}$, respectively.  Then $(\Omega,\mathcal{F},\mathbb{P},\theta)$ is a metric dynamical system.

For $\omega\in\Omega$, consider the equation
\begin{equation}\label{eq:brownian-application}
 df=(\Delta_v f-v\cdot\nabla_x f)\,dt
 -\sum_{i=1}^d\partial_{v_i}A^i(f)\circ dB_t^i(\omega).
\end{equation}
Here $\circ\,dB_t^i$ denotes the Stratonovich convention given by smooth
approximation of the driving path, as in Definition~\ref{def:pathwise-kinetic-solution}.
Applying the well-posedness results of the previous two sections to \eqref{eq:brownian-application}, we obtain the following corollary.
\begin{corollary}\label{cor:brownian-stratonovich}
Suppose that Assumption~\ref{ass:A} and \ref{ass:holder-path} hold. For every nonnegative
$f_0\in L^1(\mathbb R^{2d})\cap L^2(\mathbb R^{2d})$ and every
$\omega\in\Omega$, equation~\eqref{eq:brownian-application} admits
a unique global pathwise kinetic solution $f$ with initial datum $f_0$, in the
sense of Definition~\ref{def:pathwise-kinetic-solution} on every finite
interval.
\end{corollary}

\begin{proof}
For every $\omega\in\Omega$ and $T>0$, the path $B(\omega)|_{[0,T]}$
satisfies Assumption~\ref{ass:holder-path}.  Theorem~\ref{thm:pathwise-existence}
therefore gives a solution on $[0,n]$ for every integer $n\geq1$.
By Theorem~\ref{thm:pathwise-wellposedness}, the solution on $[0,n+1]$ agrees with
the solution on $[0,n]$ when restricted to $[0,n]$.  These compatible
solutions thus define a unique global pathwise kinetic solution on
$[0,\infty)$.
\end{proof}

For every $\omega\in\Omega$, take the global solution from
Corollary~\ref{cor:brownian-stratonovich} with its canonical continuous
$L^1(\mathbb R^{2d})$ representative.  The energy bound at the end of
the existence proof places its values in
$L^1(\mathbb R^{2d})\cap L^2(\mathbb R^{2d})$ at every time.

From Definition~\ref{def:pathwise-kinetic-solution}, we derive the
time-shift property needed for the cocycle property.

\begin{lemma}
\label{lem:time-shift-pathwise-kinetic-solution}
Let $f$ be a pathwise kinetic solution on $[0,\infty)$ driven by a H\"older
path $z$, { with its continuous $L^1(\mathbb R^{2d})$ representative from Definition~\ref{def:pathwise-kinetic-solution}}.  Fix $s\geq0$ { with $f(s)\in L^2(\mathbb R^{2d})$} and set
\begin{align*}
 f^{(s)}(r):=f(s+r),
 \qquad
 z^{(s)}_r:=z_{s+r}-z_s,
 \qquad r\geq0.
\end{align*}
Then $f^{(s)}$ is a pathwise kinetic solution in the sense of
Definition~\ref{def:pathwise-kinetic-solution}, with initial datum $f(s)$ and
driver $z^{(s)}$.
\end{lemma}

\begin{proof}
Fix $T>0$.  We verify Definition~\ref{def:pathwise-kinetic-solution}
for $f^{(s)}$ on $[0,T]$, using the formulation for $f$ on $[0,s+T]$.
Let $q$ be the kinetic measure associated with $f$, and define its time translation by
\begin{align*}
 q^{(s)}(E\times I):=q\bigl(E\times\{s+r:r\in I,\ r\geq0\}\bigr)
\end{align*}
for Borel sets
$E\subset\mathbb R^{2d}\times\mathbb R$ and
$I\subset[0,\infty)$.  The measure $q^{(s)}$ is nonnegative.
For every nonnegative
$\psi\in C_c(\mathbb R^{2d+1}\times[0,T])$, its definition and
\eqref{eq: inequality for kinetic measure} give
\begin{align*}
 &\int_{\mathbb R^{2d+1}\times[0,T]}
 \psi(x,v,\xi,r)\,dq^{(s)}(x,v,\xi,r)\\
=&\int_{\mathbb R^{2d+1}\times[s,s+T]}
 \psi(x,v,\xi,t-s)\,dq(x,v,\xi,t)\\
\geq&\int_s^{s+T}\int_{\mathbb R^{2d}}
 \psi(x,v,f(x,v,t),t-s)|\nabla_v f(x,v,t)|^2\,dx\,dv\,dt\\
 =&\int_0^T\int_{\mathbb R^{2d}}
 \psi(x,v,f^{(s)}(x,v,r),r)
 |\nabla_v f^{(s)}(x,v,r)|^2\,dx\,dv\,dr.
\end{align*}
Since $\psi\geq0$ is arbitrary, we obtain
\begin{align*}
 q^{(s)}\geq
 \delta_{\xi=f^{(s)}}|\nabla_vf^{(s)}|^2
\end{align*}
in the sense of measures on $\mathbb R^{2d+1}\times[0,T]$.  The identity
$f^{(s)}(r)=f(s+r)$ gives
\begin{align*}
 \|f^{(s)}\|_{L^\infty([0,T];L^1(\mathbb R^{2d}))}
 &=\operatorname*{ess\,sup}_{t\in[s,s+T]}
 \|f(t)\|_{L^1(\mathbb R^{2d})}\leq\|f\|_{L^\infty([0,s+T];L^1(\mathbb R^{2d}))}<\infty,\\
 \int_0^T\|f^{(s)}(r)\|_{L^2(\mathbb R_x^d;H^1(\mathbb R_v^d))}^2\,dr
 &=\int_s^{s+T}\|f(t)\|_{L^2(\mathbb R_x^d;H^1(\mathbb R_v^d))}^2\,dt\leq\int_0^{s+T}\|f(t)\|_{L^2(\mathbb R_x^d;H^1(\mathbb R_v^d))}^2\,dt
 <\infty.
\end{align*}
Here we use the regularity of $f$ on $[0,s+T]$.
The property $f^{(s)}\in C([0,T];L^1(\mathbb R^{2d}))$ follows from the continuity of $f$,
and taking the value at zero gives $f^{(s)}(0)=f(s)$.

To verify the transformed kinetic identity, we use
\eqref{eq:c-holder-shift} and \eqref{eq:C-shift} to write the shifts associated with $z$ as
\begin{align*}
 c_t^\xi
 =\big(A^{1\,\prime}(\xi)z_t^1,\ldots,
          A^{d\,\prime}(\xi)z_t^d\big),\quad\quad C_t^\xi=\int_0^tc_a^\xi\,\dif a.
\end{align*}
For $z_r^{(s)}=z_{s+r}-z_s$, it follows that the shifts are
\begin{align}\label{shifted-c-C-identities-RDS}
 c_r^{\xi,(s)}
 &:=\big(A^{1\,\prime}(\xi)(z_r^{(s)})^1,\ldots,
          A^{d\,\prime}(\xi)(z_r^{(s)})^d\big)
 =c_{s+r}^\xi-c_s^\xi,\notag\\
 C_r^{\xi,(s)}
 &:=\int_0^r c_a^{\xi,(s)}\,\dif a
 =\int_0^r(c_{s+a}^\xi-c_s^\xi)\,\dif a=C_{s+r}^\xi-C_s^\xi-r c_s^\xi.
\end{align}
Their derivatives in the kinetic variable satisfy
\begin{align}\label{shifted-xi-derivatives-RDS}
 \partial_\xi c_r^{\xi,(s)}
 =\partial_\xi c_{s+r}^\xi-\partial_\xi c_s^\xi,\qquad \partial_\xi C_r^{\xi,(s)}
 =\partial_\xi C_{s+r}^\xi-\partial_\xi C_s^\xi
   -r\partial_\xi c_s^\xi.
\end{align}

We now check the kinetic formulation for
$(f^{(s)},q^{(s)},z^{(s)})$.  First, we write it for the
original solution $f$ on $[s,s+T]$.  Let $\chi$ be its kinetic function.
For every $\Phi\in C_c^\infty(\mathbb R^{2d}\times\mathbb R\times[s,s+T))$,
\eqref{eq:pathwise-kinetic-weak-definition} gives
\begin{multline}\label{localized-original-pathwise-formula-RDS}
 \int_{\mathbb R^{2d+1}}
 \chi(x,v,\xi,s)
 \Phi(x-C_s^\xi,v-c_s^\xi,\xi,s)
 \,\dif x\,\dif v\,\dif\xi\\
 +\int_s^{s+T}\int_{\mathbb R^{2d+1}}
 \chi(x,v,\xi,t)
 \left(\partial_t\Phi+\Delta_v\Phi\right)
 (x-C_t^\xi,v-c_t^\xi,\xi,t)
 \,\dif x\,\dif v\,\dif\xi\,\dif t\\
 +\int_s^{s+T}\int_{\mathbb R^{2d+1}}
 \chi(x,v,\xi,t)(v-c_t^\xi)\cdot\nabla_x\Phi
 (x-C_t^\xi,v-c_t^\xi,\xi,t)
 \,\dif x\,\dif v\,\dif\xi\,\dif t\\
 =\int_{\mathbb R^{2d+1}\times[s,s+T]}
 \left(\partial_\xi\Phi
 -\nabla_x\Phi\cdot\partial_\xi C_t^\xi
 -\nabla_v\Phi\cdot\partial_\xi c_t^\xi\right)
 (x-C_t^\xi,v-c_t^\xi,\xi,t)
 \,\dif q(x,v,\xi,t).
\end{multline}

Let $\chi^{(s)}(x,v,\xi,r):=\chi(x,v,\xi,s+r)$ be the kinetic function
of $f^{(s)}$.  We show that, for every
$\Psi\in C_c^\infty(\mathbb R^{2d}\times\mathbb R\times[0,T))$,
\begin{multline}\label{restarted-pathwise-kinetic-formula-RDS}
 \int_{\mathbb R^{2d+1}}
 \chi^{(s)}(x,v,\xi,0)\Psi(x,v,\xi,0)
 \,\dif x\,\dif v\,\dif\xi\\
 +\int_0^T\int_{\mathbb R^{2d+1}}
 \chi^{(s)}(x,v,\xi,r)
 \left(\partial_r\Psi+\Delta_v\Psi\right)
 (x-C_r^{\xi,(s)},v-c_r^{\xi,(s)},\xi,r)
 \,\dif x\,\dif v\,\dif\xi\,\dif r\\
 +\int_0^T\int_{\mathbb R^{2d+1}}
 \chi^{(s)}(x,v,\xi,r)(v-c_r^{\xi,(s)})\cdot\nabla_x\Psi
 (x-C_r^{\xi,(s)},v-c_r^{\xi,(s)},\xi,r)
 \,\dif x\,\dif v\,\dif\xi\,\dif r\\
 =\int_{\mathbb R^{2d+1}\times[0,T]}
 \left(\partial_\xi\Psi
 -\nabla_x\Psi\cdot\partial_\xi C_r^{\xi,(s)}
 -\nabla_v\Psi\cdot\partial_\xi c_r^{\xi,(s)}\right)
 (x-C_r^{\xi,(s)},v-c_r^{\xi,(s)},\xi,r)
 \,\dif q^{(s)}(x,v,\xi,r).
\end{multline}
We express each term through $\chi$ and $q$
to recover \eqref{localized-original-pathwise-formula-RDS}.
For the given $\Psi$, define
\begin{align}\label{absolute-test-from-shifted-test-RDS}
 \Phi(x,v,\xi,s+r)
 :=\Psi(x+C_s^\xi+r c_s^\xi,v+c_s^\xi,\xi,r),
 \qquad 0\leq r\leq T.
\end{align}
It follows from \eqref{shifted-c-C-identities-RDS} that
\begin{align*}
 \Psi(x-C_r^{\xi,(s)},v-c_r^{\xi,(s)},\xi,r)=&\Psi(x-C_{s+r}^\xi+C_s^\xi+r c_s^\xi,
              v-c_{s+r}^\xi+c_s^\xi,\xi,r)\\
=&\Phi(x-C_{s+r}^\xi,v-c_{s+r}^\xi,\xi,s+r).
\end{align*}
To apply \eqref{localized-original-pathwise-formula-RDS} to
this test $\Phi$, which is $C^1$ in $\xi$, we mollify in
$\xi$ and pass to the limit using local integrability of $\chi$ and finiteness of $q$.

For the initial term, using the definitions of $\chi^{(s)}$ and $\Phi$ gives that
\begin{align*}
 \int_{\mathbb R^{2d+1}}
 \chi^{(s)}(x,v,\xi,0)\Psi(x,v,\xi,0)
 \,\dif x\,\dif v\,\dif\xi=\int_{\mathbb R^{2d+1}}
 \chi(x,v,\xi,s)\Phi(x-C_s^\xi,v-c_s^\xi,\xi,s)
 \,\dif x\,\dif v\,\dif\xi.
\end{align*}

For the time and spatial integral terms, we first compute the derivatives.
In the identities below, derivatives
of $\Phi$ are evaluated at
$(x-C_{s+r}^\xi,v-c_{s+r}^\xi,\xi,s+r)$, and derivatives of $\Psi$ at
$(x-C_r^{\xi,(s)},v-c_r^{\xi,(s)},\xi,r)$.  The chain rule gives
\begin{align*}
 &(\partial_r\Psi)(x-C_r^{\xi,(s)},v-c_r^{\xi,(s)},\xi,r)\\
 &=(\partial_t\Phi)(x-C_{s+r}^\xi,v-c_{s+r}^\xi,\xi,s+r)
 -c_s^\xi\cdot(\nabla_x\Phi)(x-C_{s+r}^\xi,v-c_{s+r}^\xi,\xi,s+r),\\
 &(\nabla_x\Psi)(x-C_r^{\xi,(s)},v-c_r^{\xi,(s)},\xi,r)
 =(\nabla_x\Phi)(x-C_{s+r}^\xi,v-c_{s+r}^\xi,\xi,s+r),\\
 &(\nabla_v\Psi)(x-C_r^{\xi,(s)},v-c_r^{\xi,(s)},\xi,r)
 =(\nabla_v\Phi)(x-C_{s+r}^\xi,v-c_{s+r}^\xi,\xi,s+r),\\
 &(\Delta_v\Psi)(x-C_r^{\xi,(s)},v-c_r^{\xi,(s)},\xi,r)=(\Delta_v\Phi)(x-C_{s+r}^\xi,v-c_{s+r}^\xi,\xi,s+r),\\
 &(\partial_\xi\Psi)(x-C_r^{\xi,(s)},v-c_r^{\xi,(s)},\xi,r)=(\partial_\xi\Phi)(x-C_{s+r}^\xi,v-c_{s+r}^\xi,\xi,s+r)\\
 &-(\partial_\xi C_s^\xi+r\partial_\xi c_s^\xi)
 \cdot(\nabla_x\Phi)(x-C_{s+r}^\xi,v-c_{s+r}^\xi,\xi,s+r)\\
 &-\partial_\xi c_s^\xi
 \cdot(\nabla_v\Phi)(x-C_{s+r}^\xi,v-c_{s+r}^\xi,\xi,s+r).
\end{align*}
Consequently,
\begin{align*}
 \partial_r\Psi+\Delta_v\Psi+(v-c_r^{\xi,(s)})\cdot\nabla_x\Psi=&\partial_t\Phi+\Delta_v\Phi
 +(v-c_r^{\xi,(s)}-c_s^\xi)\cdot\nabla_x\Phi\\
=&\partial_t\Phi+\Delta_v\Phi
 +(v-c_{s+r}^\xi)\cdot\nabla_x\Phi.
\end{align*}
Using $\chi^{(s)}(x,v,\xi,r)=\chi(x,v,\xi,s+r)$ and setting $t=s+r$,
the sum of the two time integrals on the left-hand side of
\eqref{restarted-pathwise-kinetic-formula-RDS} equals
\begin{align*}
 &\int_s^{s+T}\int_{\mathbb R^{2d+1}}
 \chi(x,v,\xi,t)(\partial_t\Phi+\Delta_v\Phi)
 (x-C_t^\xi,v-c_t^\xi,\xi,t)
 \,\dif x\,\dif v\,\dif\xi\,\dif t\\
 &\quad+\int_s^{s+T}\int_{\mathbb R^{2d+1}}
 \chi(x,v,\xi,t)(v-c_t^\xi)\cdot\nabla_x\Phi
 (x-C_t^\xi,v-c_t^\xi,\xi,t)
 \,\dif x\,\dif v\,\dif\xi\,\dif t.
\end{align*}

For the measure term, we use \eqref{shifted-xi-derivatives-RDS} to obtain
\begin{align*}
 \partial_\xi\Psi
 -\nabla_x\Psi\cdot\partial_\xi C_r^{\xi,(s)}
 -\nabla_v\Psi\cdot\partial_\xi c_r^{\xi,(s)}=&\partial_\xi\Phi
 -(\partial_\xi C_r^{\xi,(s)}+\partial_\xi C_s^\xi
       +r\partial_\xi c_s^\xi)\cdot\nabla_x\Phi\\
 &
 -(\partial_\xi c_r^{\xi,(s)}+\partial_\xi c_s^\xi)\cdot\nabla_v\Phi\\
=&\partial_\xi\Phi
 -\nabla_x\Phi\cdot\partial_\xi C_{s+r}^\xi
 -\nabla_v\Phi\cdot\partial_\xi c_{s+r}^\xi.
\end{align*}
By the definition of $q^{(s)}$, the right-hand side of
\eqref{restarted-pathwise-kinetic-formula-RDS} is therefore
\begin{align*}
 &\int_{\mathbb R^{2d+1}\times[0,T]}
 \left(\partial_\xi\Psi
 -\nabla_x\Psi\cdot\partial_\xi C_r^{\xi,(s)}
 -\nabla_v\Psi\cdot\partial_\xi c_r^{\xi,(s)}\right)
 (x-C_r^{\xi,(s)},v-c_r^{\xi,(s)},\xi,r)
 \,\dif q^{(s)}(x,v,\xi,r)\\
 &\quad=\int_{\mathbb R^{2d+1}\times[s,s+T]}
 \left(\partial_\xi\Phi
 -\nabla_x\Phi\cdot\partial_\xi C_t^\xi
 -\nabla_v\Phi\cdot\partial_\xi c_t^\xi\right)
 (x-C_t^\xi,v-c_t^\xi,\xi,t)
 \,\dif q(x,v,\xi,t).
\end{align*}
It follows that the two sides of \eqref{restarted-pathwise-kinetic-formula-RDS}
reduce to the two sides of \eqref{localized-original-pathwise-formula-RDS},
which are equal.  Since $\Psi$ was arbitrary, this proves the kinetic
formulation for $f^{(s)}$, $q^{(s)}$, and $z^{(s)}$, with initial datum $f(s)$.
Since $T$ is arbitrary, the proof is complete.
\end{proof}

We equip the state space
\begin{align*}
 \mathcal X
 :=\{f\in L^1(\mathbb R^{2d})\cap L^2(\mathbb R^{2d}):f\geq0\},
 \qquad
 \|f\|_{\mathcal X}:=\|f\|_{L^1(\mathbb R^{2d})}+\|f\|_{L^2(\mathbb R^{2d})}
\end{align*}
with the metric induced by the sum norm.
We next prove measurability of the canonical solution map for the dynamical system construction.

\begin{lemma}
\label{lem:solution-map-measurability}
Let Assumption~\ref{ass:A} and \ref{ass:holder-path} hold.  The canonical solution map of \eqref{eq:brownian-application}
\begin{equation*}
 (t,\omega,f_0)\longmapsto f(t;f_0,B(\omega))
\end{equation*}
is measurable from
$([0,\infty)\times\Omega\times\mathcal X,
\mathcal B([0,\infty))\otimes\mathcal F\otimes\mathcal B(\mathcal X))$
into $(\mathcal X,\mathcal B(\mathcal X))$, where $\mathcal{B}$ denotes the Borel $\sigma$-algebra.
\end{lemma}

\begin{proof}
Fix $T>0$ and take $\varepsilon_n=\delta_n=2^{-n}$, independently of
$(\omega,f_0)$.  Fix a nonnegative $\rho\in C_c^\infty(\mathbb R)$
with $\int_{\mathbb R}\rho=1$ and set
$\rho_\delta(r)=\delta^{-1}\rho(r/\delta)$.
Extend $\omega$ constantly outside $[0,T+1]$ by
\begin{equation*}
 \widetilde\omega(r)=\omega(\min\{\max\{r,0\},T+1\}),
 \qquad r\in\mathbb R,
\end{equation*}
and define
\begin{equation*}
 B_{\delta_n}(\omega)(t)
 =\int_{\mathbb R}[\rho_{\delta_n}(t-r)-\rho_{\delta_n}(-r)]
 \widetilde\omega(r)\,dr,\qquad t\in[0,T+1].
\end{equation*}
This is the approximation used in \eqref{eq:smooth-approx-z-delta}.
On $[0,T+1]$, let
$f_n(\cdot;f_0,B_{\delta_n}(\omega))$ denote the solution of
\eqref{eq-approx} with $\varepsilon=\varepsilon_n$, initial datum $f_0$,
and smooth driving signal $B_{\delta_n}(\omega)$.
For fixed $n$, locally uniform convergence of $\omega_j$ to $\omega$
implies uniform convergence of both $B_{\delta_n}(\omega_j)$ and its
time derivative.  Thus
\begin{equation*}
 B_{\delta_n}(\omega_j)\to B_{\delta_n}(\omega)
 \quad\text{in }C^1([0,T+1];\mathbb R^d).
\end{equation*}
Thus $\omega\mapsto B_{\delta_n}(\omega)$ is continuous from $\Omega$
with the compact-open topology into $C^1([0,T+1];\mathbb R^d)$.

We first prove continuous dependence for the regularised equation.
Fix $\varepsilon,\delta>0$ and let $u,\widetilde u$ be its solutions
with initial data $f_0,g_0$ and smooth drivers
$z_\delta,\widetilde z_\delta$, respectively.
Since subtracting $A(0)$ leaves the equation unchanged, we write the flux
difference as
\begin{align*}
 &\dot z_\delta\odot(A(u)-A(0))
 -\dot{\widetilde z}_\delta\odot(A(\widetilde u)-A(0))\\
 =&\dot z_\delta\odot(A(u)-A(\widetilde u))
 +(\dot z_\delta-\dot{\widetilde z}_\delta)\odot(A(\widetilde u)-A(0)).
\end{align*}
Subtracting the equations and testing with $u-\widetilde u$, we use the
Lipschitz bound on $A$ and Young's inequality to obtain
\begin{align*}
 &\frac12\frac{d}{dr}\|u(r)-\widetilde u(r)\|_{L^2(\mathbb R^{2d})}^2+\frac12\|\nabla_v(u(r)-\widetilde u(r))\|_{L^2(\mathbb R^{2d})}^2
 +\varepsilon\|\nabla_x(u(r)-\widetilde u(r))\|_{L^2(\mathbb R^{2d})}^2\\
 \leq& C|\dot z_\delta(r)|^2\|u(r)-\widetilde u(r)\|_{L^2(\mathbb R^{2d})}^2
 +C|\dot z_\delta(r)-\dot{\widetilde z}_\delta(r)|^2\|\widetilde u(r)\|_{L^2(\mathbb R^{2d})}^2.
\end{align*}
Here $|\cdot|$ is the Euclidean norm.
Since $\|\widetilde u(r)\|_{L^2(\mathbb R^{2d})}\leq\|g_0\|_{L^2(\mathbb R^{2d})}$, Gr\"onwall's
lemma yields
\begin{align*}
 &\sup_{r\in[0,T+1]}
 \|u(r)-\widetilde u(r)\|_{L^2(\mathbb R^{2d})}^2\leq C\Bigl(
 \|f_0-g_0\|_{L^2(\mathbb R^{2d})}^2
 +\|\dot z_\delta-\dot{\widetilde z}_\delta\|_{L^\infty(0,T+1;\mathbb R^d)}^2
 \|g_0\|_{L^2(\mathbb R^{2d})}^2\Bigr).
\end{align*}
Here $C$ depends on $T$ and the Lipschitz constant of $A$ and is locally
bounded in $\|\dot z_\delta\|_{L^\infty(0,T+1;\mathbb{R}^{d})}$.
Thus, for fixed $n$, the map
$(\omega,f_0)\mapsto f_n(\cdot;f_0,B_{\delta_n}(\omega))$
is continuous from $\Omega\times\mathcal X$ into
$L^2([0,T+1];L^2(\mathbb R^{2d}))$.
Here $\Omega$ has the compact-open topology and $\mathcal X$ has the
sum norm, so convergence of the initial data includes both $L^1$ and
$L^2$ convergence.
Thanks to nonnegativity and mass conservation, we also obtain continuity into
$L^1([0,T+1];L^1(\mathbb R^{2d}))$ by the tail argument in
the proof of Corollary~\ref{cor:solution-besov-regularity}.
In particular, this map is measurable from
$(\Omega\times\mathcal X,\mathcal F\otimes\mathcal B(\mathcal X))$
into
$(L^1([0,T+1];L^1(\mathbb R^{2d})),
\mathcal B(L^1([0,T+1];L^1(\mathbb R^{2d}))))$.

For each fixed $(\omega,f_0)$, the compactness and limit arguments in
Theorem~\ref{thm:pathwise-existence} apply to every subsequence
of $(f_n)$.  Theorem~\ref{thm:pathwise-wellposedness} implies that all limits agree.
Hence the whole sequence converges locally in $L^1$ in velocity, space, and time.
Taking mass conservation into account, we obtain
\begin{equation*}
 f_n(\cdot;f_0,B_{\delta_n}(\omega))\longrightarrow f(\cdot;f_0,B(\omega))
 \quad\text{in }L^1([0,T+1];L^1(\mathbb R^{2d})).
\end{equation*}
Consequently, the map
\begin{equation*}
 (\omega,f_0)\mapsto f(\cdot;f_0,B(\omega))
\end{equation*}
is measurable from
$(\Omega\times\mathcal X,\mathcal F\otimes\mathcal B(\mathcal X))$
into
$(L^1([0,T+1];L^1(\mathbb R^{2d})),
\mathcal B(L^1([0,T+1];L^1(\mathbb R^{2d}))))$.

Using continuity in $L^1(\mathbb R^{2d})$, we recover the canonical value at every time,
\begin{equation*}
 f(t;f_0,B(\omega))
 =\lim_{k\to\infty}k\int_t^{t+1/k}f(r;f_0,B(\omega))\,dr
 \quad\text{in }L^1(\mathbb R^{2d}),\qquad 0\leq t\leq T.
\end{equation*}
For fixed $k$, the averaging map
$(t,g)\mapsto k\int_t^{t+1/k}g(r)\,dr$ is continuous from
$[0,T]\times L^1([0,T+1];L^1(\mathbb R^{2d}))$ into
$L^1(\mathbb R^{2d})$.
Thus the map
\begin{equation*}
 (t,\omega,f_0)\longmapsto f(t;f_0,B(\omega))
\end{equation*}
is measurable from
$([0,T]\times\Omega\times\mathcal X,
\mathcal B([0,T])\otimes\mathcal F\otimes\mathcal B(\mathcal X))$
into $(L^1(\mathbb R^{2d}),\mathcal B(L^1(\mathbb R^{2d})))$.

To obtain measurability with values in
$\mathcal X$, we use the maps
\begin{equation*}
 u\longmapsto\mathbf 1_{B_m^{2d}}\min\{u_+,m\},\qquad m\geq1,
\end{equation*}
are continuous from $L^1(\mathbb R^{2d})$ into $\mathcal X$.
Composing with the $L^1$-valued solution map, we see that
\begin{equation*}
 (t,\omega,f_0)\longmapsto
 \mathbf 1_{B_m^{2d}}\min\{f(t;f_0,B(\omega)),m\}
\end{equation*}
is measurable from
$([0,T]\times\Omega\times\mathcal X,
\mathcal B([0,T])\otimes\mathcal F\otimes\mathcal B(\mathcal X))$
into $(\mathcal X,\mathcal B(\mathcal X))$.
For each fixed $(t,\omega,f_0)$, dominated convergence gives
\begin{equation*}
 \mathbf 1_{B_m^{2d}}\min\{f(t;f_0,B(\omega)),m\}
 \longrightarrow f(t;f_0,B(\omega))
 \quad\text{in }\mathcal X.
\end{equation*}
Hence
\begin{equation*}
 (t,\omega,f_0)\longmapsto f(t;f_0,B(\omega))
\end{equation*}
is measurable from
$([0,T]\times\Omega\times\mathcal X,
\mathcal B([0,T])\otimes\mathcal F\otimes\mathcal B(\mathcal X))$
into $(\mathcal X,\mathcal B(\mathcal X))$.
Since $T$ is arbitrary, the proof is complete.
\end{proof}

We now use these results to construct a random dynamical system for \eqref{eq:brownian-application}.
\begin{theorem}
\label{thm:brownian-RDS-generation}
Let Assumption~\ref{ass:A} and \ref{ass:holder-path} hold, and take the canonical global solutions
from Corollary~\ref{cor:brownian-stratonovich} on the invariant sample
space $\Omega$ fixed above.  Then
\begin{align}\label{definition-Brownian-RDS-solution-map}
 \varphi(t,\omega)f_0
 :=f(t;f_0,B(\omega)),\qquad \omega\in\Omega,
\end{align}
defines a random dynamical system on $\mathcal X$ over the two-sided
Wiener shift on $(\Omega,\mathcal F,\mathbb P)$.
It extends to the original Wiener space $\Omega_0$ by setting
$\varphi(t,\omega)=\operatorname{Id}_{\mathcal X}$ for
$\omega\in\Omega_0\setminus\Omega$.
\end{theorem}

\begin{proof}
The space $\mathcal X$ is a closed cone in the separable Banach space
$L^1(\mathbb R^{2d})\cap L^2(\mathbb R^{2d})$ with the sum norm, so it is Polish.
It follows from Lemma~\ref{lem:solution-map-measurability} that
\eqref{definition-Brownian-RDS-solution-map} is jointly measurable.
The initial condition in
Definition~\ref{def:pathwise-kinetic-solution} gives
\begin{align*}
 \varphi(0,\omega)f_0=f_0.
\end{align*}

Fix $s,t\geq0$, $f_0\in\mathcal X$, and $\omega\in\Omega$, and set
\begin{align*}
 f(r):=f(r;f_0,B(\omega)).
\end{align*}
By Lemma~\ref{lem:time-shift-pathwise-kinetic-solution}, the path
$r\mapsto f(s+r)$ is a pathwise kinetic solution with initial value $f(s)$
and driver
\begin{align*}
 B^{(s)}_r(\omega)=B_{s+r}(\omega)-B_s(\omega).
\end{align*}
By \eqref{Brownian-path-shift-identity}, this driver equals
$B_r(\theta_s\omega)$.  Consequently,
\begin{align*}
 r\longmapsto f(s+r;f_0,B(\omega))
\end{align*}
and
\begin{align*}
 r\longmapsto
 f\big(r;f(s;f_0,B(\omega)),B(\theta_s\omega)\big)
\end{align*}
are two pathwise kinetic solutions in the sense of
Definition~\ref{def:pathwise-kinetic-solution}, driven by the same H\"older path
with the same initial datum.  Using pathwise uniqueness, we obtain, for
every $r\geq0$,
\begin{align*}
 f(s+r;f_0,B(\omega))
 =f\big(r;f(s;f_0,B(\omega)),
          B(\theta_s\omega)\big).
\end{align*}
Taking $r=t$ and using
\eqref{definition-Brownian-RDS-solution-map}, we obtain
\begin{align*}
 \varphi(t+s,\omega)f_0
 =\varphi(t,\theta_s\omega)\big(\varphi(s,\omega)f_0\big),
\end{align*}
which is the cocycle condition.

The set $\Omega$ is Borel and invariant under every Wiener shift.
On its invariant null complement $\Omega_0\setminus\Omega$, define
$\varphi(t,\omega)=\operatorname{Id}_{\mathcal X}$ for all $t\geq0$.
This modification preserves measurability and makes the identity and cocycle
conditions hold for every $\omega\in\Omega_0$.
\end{proof}

\begin{remark}
\label{rem:pathwise-versus-stochastic-RDS}
Existence and uniqueness hold for every fixed H\"older driving
path and every initial datum in $\mathcal X$.  This allows us to choose
an invariant full-measure set $\Omega$ independently of the initial
datum and the restarting time.  For each $\omega\in\Omega$, we use
Lemma~\ref{lem:time-shift-pathwise-kinetic-solution} to identify the
restarted equation deterministically.  Uniqueness then gives the cocycle
identity for all initial data and all $s,t\geq0$.
Joint measurability follows from
Lemma~\ref{lem:solution-map-measurability}.

In contrast, probabilistic pathwise uniqueness in the stochastic
renormalised kinetic framework of \cite{HWJ25} compares a given pair of solutions.
For regular coefficients, \cite{HWJ25} gives probabilistically strong
well-posedness and identifies the pair up to indistinguishability.
To construct a jointly measurable family with the cocycle property on one
invariant full-measure set for all initial data and restarting times,
further arguments may be needed to choose compatible versions and perfect
the cocycle.  For the present noise structure, the deterministic restart
argument gives this common set directly.
\end{remark}

\subsection{Fractional Brownian driving signals}\label{sec: Fractional Brownian driving signals}

\begin{definition}
\label{def:two-sided-fractional-brownian-motion}
Let $H\in(0,1)$.  A continuous centred $\mathbb R^d$-valued Gaussian
process $B^H=(B_t^H)_{t\in\mathbb R}$ with $B_0^H=0$ is a standard
two-sided fractional Brownian motion with Hurst parameter $H$ if
\begin{equation*}
 \mathbb E[B_t^{H,i}B_s^{H,j}]
 =\frac{\delta_{ij}}2
 \bigl(|t|^{2H}+|s|^{2H}-|t-s|^{2H}\bigr),
 \qquad t,s\in\mathbb R,\quad 1\leq i,j\leq d.
\end{equation*}
For $H=1/2$, this is standard two-sided Brownian motion.
\end{definition}

Let $\mathbb P_{H,0}$ be its law on the canonical path space $\Omega_0$
defined above, with coordinate process $B_t^H(\omega)=\omega(t)$ and
the Wiener shift $\theta_s\omega=\omega(s+\cdot)-\omega(s)$.
Fix $0<\beta<H$ and set
\begin{equation*}
 \Omega_H:=\{\omega\in\Omega_0:
 \omega|_{[-n,n]}\in C^\beta([-n,n];\mathbb R^d)
 \text{ for every integer }n\geq1\}.
\end{equation*}
Write $\mathcal F_H=\mathcal F_0|_{\Omega_H}$ and
$\mathbb P_H=\mathbb P_{H,0}|_{\Omega_H}$.
Thanks to stationary increments, the canonical law of fractional Brownian
motion is invariant under these shifts; see \cite[Lemma~3.1]{GLR11}.  We have
\begin{equation*}
 \mathbb P_{H,0}\circ\theta_s^{-1}=\mathbb P_{H,0},
 \qquad s\in\mathbb R.
\end{equation*}
Since $\Omega_H$ is a Borel, shift-invariant set of full
$\mathbb P_{H,0}$-measure, the restricted shifts also preserve
$\mathbb P_H$.  Thus
$(\Omega_H,\mathcal F_H,\mathbb P_H,(\theta_s)_{s\in\mathbb R})$
is a metric dynamical system.

\begin{corollary}
\label{cor:fractional-brownian-RDS}
Let Assumption~\ref{ass:A} hold and let $H\in(0,1)$.
Then $(\Omega_H,\mathcal F_H,\mathbb P_H,(\theta_s)_{s\in\mathbb R})$
is a metric dynamical system.  For every $\omega\in\Omega_H$ and
$f_0\in\mathcal X$, the equation
\begin{equation}\label{eq:fractional-brownian-application}
 df=(\Delta_vf-v\cdot\nabla_xf)\,dt
 -\sum_{i=1}^d\partial_{v_i}A^i(f)\circ dB_t^{H,i}(\omega)
\end{equation}
has a unique global pathwise kinetic solution with initial datum $f_0$,
in the sense of Definition~\ref{def:pathwise-kinetic-solution} on every
finite interval.  The solution map
\begin{equation*}
 \varphi_H(t,\omega)f_0:=f(t;f_0,B^H(\omega))
\end{equation*}
generates a measurable random dynamical system on $\mathcal X$ over
this metric dynamical system and satisfies, for every $t\geq0$,
$\omega\in\Omega_H$, and $f_0,g_0\in\mathcal X$,
\begin{equation*}
 \|\varphi_H(t,\omega)f_0-\varphi_H(t,\omega)g_0\|_{L^1(\mathbb R^{2d})}
 \leq\|f_0-g_0\|_{L^1(\mathbb R^{2d})}.
\end{equation*}
Here $\circ$ denotes only the smooth approximation convention of the
pathwise kinetic formulation. 
\end{corollary}

\begin{proof}
It follows from Theorem \ref{thm:pathwise-wellposedness} that the equation has a unique pathwise kinetic solution.
Since two-sided fractional Brownian motion has stationary increments
and locally $\beta$-H\"older paths almost surely for every $\beta<H$,
the pathwise arguments of Corollary~\ref{cor:brownian-stratonovich},
Lemma~\ref{lem:solution-map-measurability}, and
Theorem~\ref{thm:brownian-RDS-generation} apply and give the stated solution map and dynamical system.
\end{proof}

\noindent{\bf  Acknowledgements.}\quad The authors would like to thank Zimo Hao for helpful suggestions on Lemma \ref{lem-besov} and Zihui He for helpful discussions.

The first author was supported by the National Key R\&D Program of China (No. 2024YFA1013603, 2024YFA1013600) and the National Natural Science Foundation of China (No. 12501231). The second author was previously supported by the SDAIM project ANR-22-CE40-0015, funded by the French National Research Agency (ANR), and gratefully acknowledges the support of the Department of Statistics at the University of Warwick, where he was able to complete this work.

\subsection*{Declaration of AI-Assisted Technologies}
The authors used OpenAI's ChatGPT 6.1 Pro to improve the language and
presentation of the manuscript and to assist with iterative proof checking.
In particular, AI assistance helped fill some gaps in the proof that the kinetic measure has no atoms in time (specifically, some proof details of Theorem~\ref{thm:pathwise-existence} on pp.~43--46), although the underlying idea for
this proof originated with the authors. 
AI assistance also suggested the two substitutions employed in the analysis of the kinetic error term $\mathcal E_{\varepsilon,R,\delta}^{kin}(s,t)$ in the uniqueness proof (pp.~27--30).

The principal mathematical ideas and proof strategies were developed by the authors, who
take full responsibility for the content and correctness of the manuscript.

\bibliographystyle{alpha}
\bibliography{references}

\end{document}